\documentclass[11pt,a4paper]{article}

\usepackage[margin=2.5cm]{geometry}

\usepackage[T1]{fontenc}
\usepackage[utf8]{inputenc}
\usepackage[english]{babel}
\usepackage{lmodern}
\usepackage{titlesec}
\titleformat{\section}[block]{\normalfont\bfseries\scshape\centering}{\thesection.}{0.5em}{}
\titlespacing*{\section}{0pt}{2.5ex plus 1ex}{1.5ex}

\usepackage{amsmath,amssymb,amsthm,mathrsfs,amsfonts,amsxtra,amscd}
\usepackage{enumitem}
\usepackage{setspace}
\usepackage[hidelinks]{hyperref}
\usepackage[all,cmtip,2cell]{xy}
\UseAllTwocells
\usepackage{xcolor}

\DeclareFontFamily{OT1}{pzc}{}
\DeclareFontShape{OT1}{pzc}{m}{it}{ <-> s*[1.2] pzcmi7t }{}
\DeclareMathAlphabet{\mathpzc}{OT1}{pzc}{m}{it}

\newcommand{\Fl}{\underline{\mathrm{Fl}}}

\theoremstyle{plain}
\newtheorem{theorem}[subsection]{Theorem}
\newtheorem{proposition}[subsection]{Proposition}
\newtheorem{lemma}[subsection]{Lemma}
\newtheorem{corollary}[subsection]{Corollary}
\theoremstyle{definition}
\newtheorem{definition}[subsection]{Definition}
\newtheorem{aforisma}[subsection]{}
\newtheorem{example}[subsection]{Example}
\newtheorem{remark}[subsection]{Remark}
\newtheorem{construction}[subsection]{Construction}
\newtheorem{notation}[subsection]{Notation}
\newtheorem{terminology}[subsection]{Terminology}

\title{Extending derivators to pointful topoi}
\author{Thiago Alexandre}
\date{\today}

\begin{document}

\maketitle

\begin{abstract}
	In a letter to Thomason of 2 April 1991, Grothendieck conjectures that a derivator, which is principle defined on small categories, extends to topoi, always and in an essentially unique way. To study this conjecture, I introduce the notion of \emph{topological derivator}: a $2$-functor on a $2$-category of topoi which satisfies the geometric analogues of the axioms of a derivator. I prove the folklore Morita-invariance of derivators, with an elementary proof: two small categories have equivalent derivators precisely when their presheaf topoi are equivalent. For the domain of topoi with enough points, I prove uniqueness of the topological extension of a derivator under a pointwise conservativity principle, i.e., when isomorphisms are detected on stalks. I also prove existence for every locally presentable derivator, and I characterize when the extension is conservative along all geometric surjections; this is the case for the homotopy theory of simplicial sets.
	
\end{abstract}

\bigskip

\noindent\textbf{Introduction.}

On the 2nd of April 1991, writing from Les Aumettes, Grothendieck sent a letter to Thomason \cite{GrothThomason} in which he motivated his theory of derivators. This theory was also conceived independently by Heller  (under the name of ``homotopy theories'') in his paper \cite{Heller}. Let me recall the idea of derivators. Given an abelian category $\mathscr{A}$, its derived category $\mathrm{D}(\mathscr{A})$, that is, the category of complexes in $\mathscr{A}$ up to quasi-isomorphism, ``never comes alone'':  to a small category $I$ (a ``type of diagrams'') one considers the abelian category $\mathscr{A}(I)$ of presheaves on $I$ with values in $\mathscr{A}$, and one attaches to $I$ the derived category $\mathbb{D}(I)$ of $\mathscr{A}(I)$. The assignment 
   $$ I \longmapsto \mathbb{D}(I) $$
 is then organized as a $2$-functor
     $$ \mathbb{D}: \mathrm{Cat}^{o} \longrightarrow \mathrm{CAT} $$
 from the $2$-category of small categories to the one of locally small categories.
 A derivator is an arbitrary $2$-functor of the above type satisfying a list of
 axioms inspired from this example. The same idea also applies to the non-additive (or non-commutative) variants of derived categories, like those arising from a Quillen's model category. For instance, let $M$ be a model category. For a small category $I$, consider the category $M(I)$ of presheaves on $I$ with values in $M$ and localize it at the pointwise weak equivalences, obtaining the homotopy category $\mathbb{D}_{M}(I)$. As $I$ varies, this gives a $2$-functor $\mathbb{D}_{M}:\mathrm{Cat}^{o}\rightarrow\mathrm{CAT}$, with inverse images induced by restriction. A theorem of Cisinski \cite{C1} asserts that this is always a derivator.

In the letter to Thomason, Grothendieck makes three remarks, which are the starting point of this article.

\emph{First}, the category $\mathbb{D}(I)$, for a small category $I$, depends only, up to equivalence, on the topos $\widehat{I}$ of presheaves that $I$ defines. This is a Morita-invariance statement, and I prove it in Section~\ref{Morita}. It turns out to be the shadow, on derivators, of the fact that $\widehat{u}$ is an equivalence of topoi precisely when it is both a geometric immersion and a geometric surjection.

\emph{Second}, and this is the main conjecture: one should be able to extend $\mathbb{D}$ to a $2$-functor 
 $$\mathbf{D}: \mathrm{Top}^{o} \longrightarrow \mathrm{CAT}$$ 
 on the $2$-category of topoi. In his words, the idea is that this must always be possible, and in an essentially unique way.

\emph{Third}, a warning: the direct homological image $\varphi_{!}$ exists for a morphism of topoi only under draconian hypotheses on $\varphi$. This is the reason why, in the axioms below, only the inverse images and their right adjoints, the direct cohomological images, are required to exist; the topological derivators are, in the terminology of Section~\ref{Categorical derivators}, \emph{weak left} derivators.

There is a way to read Grothendieck's conjecture which explains why the problem is natural beyond derivators. For a small category $I$, the category $\mathbb{D}(I)$ is the \emph{internalization in the topos $\widehat{I}$ of the fundamental category} $\mathbb{D}(e)$: for a derivator $\mathbb{D}_{M}$ coming from a model category $M$, the objects of $\mathbb{D}(I)$ are the presheaves on $I$ with values in $M$, up to weak equivalence, and $\mathbb{D}(I)$ is the  localized category $\mathbb{D}(e)=\mathrm{Ho}(M)$ being internalized. A mathematical structure of concrete nature, such as a group or a ring, is internalized in any topos $X$ at no cost, as a group or a ring object of $X$. But a structure obtained by \emph{localization} along a class of arrows, such as a derived category or the homotopy category of a model category, cannot be internalized in this naive way, because localization does not commute with the operation of taking presheaves: the functor 
 $$\mathbb{D}(I)\longrightarrow\mathrm{Hom}(I^{o},\mathbb{D}(e)),$$ 
 which sends a ``homotopically coherent diagram'' to its underlying diagram of values, is conservative, but it is neither full nor faithful in general. A derivator is a ``hyperstructure'' over its fundamental category $\mathbb{D}(e)$, and Grothendieck's conjecture says that this is enough to internalize $\mathbb{D}(e)$ in \emph{every} topos $X$, with no dependence of a presentation of the $2$-functor $\mathbb{D}$. In that sense the extension of a derivator to topoi is a way of internalizing, in a topos, structures of homotopical and non-concrete nature.

As far as I can tell, the letter does not say which axioms the extended theory should satisfy, and this is a part of the problem: the extension is unique only if the axioms are strong enough to force it, and it exists only if they are weak enough to be satisfied by the examples. So the question has three parts: \emph{what are the axioms of a topological derivator} (Sections~\ref{Topological prederivators} and~\ref{Axioms of weak left top derivators}), \emph{is the extension unique} (Sections~\ref{Bilocalization} and~\ref{Uniqueness}), and \emph{does it exist} (Sections~\ref{Model categories section} to~\ref{Geometric section}). Let me say what I found, and where the difficulty lies.

\medskip

\noindent\emph{The axioms.} Three of the four axioms of a derivator have an evident topological counterpart: normalization (sums of categories become sums of topoi), the existence of right adjoints $\varphi_{\ast}$ to the inverse images, and the exactness of the comma squares, which become the \'etale squares. Besides (Der 3d), which concerns the existence of direct homological images and will not be discussed here, the other non-evident axiom  is conservativity (Der~2): for a small category $A$, the family of inverse images $a^{\ast}:\mathbb{D}(A)\rightarrow\mathbb{D}(e)$, $a\in\mathrm{Ob}(A)$, is conservative. It tests isomorphisms along the \emph{objects} of $A$, and the objects of $A$ are among the points of the topos $\widehat{A}$, but they are not all of them: the points of $\widehat{A}$ are the flat functors on $A$, and the objects are the representable ones. There are therefore three possible readings of Der~2 for topoi: conservativity along all the points, along all the geometric surjections, or along the points that behave like objects. The first two are too strong to be axioms: the examples satisfy them only under extra hypotheses (Section~\ref{Geometric section}). The third one is the right one, and the key is the Yoneda lemma. An object $a$ of $A$ is a functor $a: e\rightarrow A$---hence, a point $a: P\rightarrow\widehat{A}$ of the presheaf topos---and by Yoneda its inverse image is $a^{\ast}F = F(a) = \mathrm{Hom}(\mathrm{h}_{A}(a),F)$: \emph{it is representable, by an object of $\widehat{A}$}. A point with a representable inverse image is what I call a \emph{focal point}.  More generally I call \emph{focal} a geometric morphism $E\rightarrow X$ which is an \'etale morphism followed by a \emph{section} (a fully faithful geometric morphism admitting a left adjoint), and the axiom is: \emph{the inverse image along a focal geometric surjection is conservative}. This is exactly what is needed to recover (Der~2) on presheaf topoi, and the presheaf topoi are \emph{characterized} among all topoi by the fact that they have enough focal points (Proposition~\ref{Topcat}), so that the axiom is at once natural and sharp.

\medskip

\noindent\emph{Uniqueness.} The extension is not unique without a localization axiom for geometric immersions: the tautological prederivator $X\mapsto X$ and the prederivator which sends $X$ to the functors on its category of points commuting with filtered colimits are two inequivalent extensions of the presheaf derivator (Proposition~\ref{Counter-example for general uniqueness}). I prove (Theorem~\ref{Main Theorem}) that the topological extensions which satisfy the localization axiom for geometric immersions and which are conservative along the points of the topos, which I call \emph{pointwise-local}, are unique. The proof has two ingredients. The first is a formula for the stalks, which holds in any topological prederivator. The second ingredient is a $2$-localization theorem: the $2$-category of topoi is the $2$-localization of the $2$-category of standard small sites at the Morita-equivalences (Theorem~\ref{Julia}). This is the non-linear analogue of a theorem of Ram\'os Gonz\'alez on Grothendieck categories \cite{Julia}, and I only recall in Section~\ref{Bilocalization} how the argument goes, and why it transfers word by word; the necessary criterion for Morita-equivalences is a theorem of Caramello \cite{Caramello 2}. On categorical topoi, the conservativity axiom alone suffices.

\medskip

\noindent\emph{Existence.} Every locally presentable derivator is presented, by Dugger's theorem, as a left Bousfield localization of simplicial presheaves on a small category $A$ at a small set $\varSigma$. To extend it to a topos $X$, I consider simplicial $A$-objects of $X$, and I declare a map to be a weak equivalence when it is one on the stalks at all the points of $X$. This defines a Cisinski model structure, and its homotopy category $\mathbf{H}_{A,\varSigma}(X)$ is the extension (Theorem~\ref{H A Sigma satisfies the axioms}). The difficult axiom is, again, the conservativity along focal surjections, and it comes from a pleasant fact: the inverse image along a focal morphism is a \emph{tight} Quillen functor, i.e., it is at once a left and a right Quillen functor, and a tight Quillen functor along a surjection reflects the $\varSigma$-local equivalences, since they are the equivalences of a left localization of the Illusie--Joyal structure.

\medskip

\noindent\emph{Geometric conservativity, and $\mathrm{Hot}$}. In the last section, I characterize when $\mathbf{H}_{A,\varSigma}$ is conservative along \emph{all} geometric surjections: this holds exactly when the $\varSigma$-local equivalences are local for geometric coverings. For $\varSigma=\varnothing$ this is the case, because the local $\infty$-equivalences of Illusie and Joyal are defined by the invertibility of an arrow built from finite limits and arbitrary colimits, a \emph{geometric} condition. For $A=e$ this gives the extension of the homotopy theory $\mathrm{Hot}$ of simplicial sets to topoi, which has all the good properties one may ask.

\medskip

As noted above, extending a derivator to topoi means internalizing, in a canonical way, a homotopy/derived structure in a topos, without choosing a site or a model category presentation. The theory of topological derivators therefore provides a natural and general framework for the study of homotopy invariants of topoi, applicable to the classical topoi of algebraic and differential geometry.

\bigskip

\setcounter{section}{-1}
\section{Recollections on sites and topoi}

This preliminary section is a fascicle of results and notations on sites and topoi, to be used freely in the sequel. Everything is standard (see \cite{SGA4}, \cite{TT}, \cite{Elephant}, \cite{SGL}); the proofs are therefore omitted.

\subsubsection*{Topoi and geometric morphisms}

\begin{aforisma}\label{Conventions topoi}
	A \emph{topos} is a Grothendieck topos, and $P$ denotes the topos of small sets, the \emph{point topos}; $e$ is the terminal category, so that $\widehat{e} = P$. A \emph{geometric morphism} $\varphi: X \rightarrow Y$ is an adjunction $\varphi^{\ast} \dashv \varphi_{\ast}$, where $\varphi^{\ast}: Y \rightarrow X$ is the \emph{inverse image}, which commutes with inductive limits and with finite projective limits, and $\varphi_{\ast}: X \rightarrow Y$ is the \emph{direct image}. A \emph{geometric natural transformation} $\alpha: \varphi \Rightarrow \psi$ is, by definition, a natural transformation $\alpha^{\ast}: \psi^{\ast} \Rightarrow \varphi^{\ast}$ between the inverse images; by adjunction, it is the same thing as a natural transformation $\varphi_{\ast} \Rightarrow \psi_{\ast}$ between the direct images. Geometric morphisms and geometric natural transformations form the $2$-category $\mathrm{Top}$ of topoi, and I write $\mathrm{Homtop}(X,Y)$ for the category of geometric morphisms from $X$ to $Y$. A geometric morphism is an equivalence in $\mathrm{Top}$ precisely when its inverse image is an equivalence of categories.

\end{aforisma}

\begin{aforisma}\label{Gen sets of topoi}
	Every topos $X$ admits a small set of generators, and, if $C$ is the full subcategory of $X$ spanned by a small set of generators, the functor $U \mapsto (x \mapsto \mathrm{Hom}_{X}(x,U))$ is the direct image of a geometric morphism $X \rightarrow \widehat{C}$, which is a geometric immersion in the sense of (\ref{Geometric immersions}) below. Enlarging the set of generators, we can always assume that $C$ is closed under finite projective limits and, when $C$ is endowed with the topology induced by the canonical topology of $X$, we get an equivalence $X \simeq \mathrm{Sh}(C,J)$ for a \emph{standard small site} $(C,J)$: $C$ is a small finitely complete category, and $J$ is a sub-canonical topology on $C$. Conversely, $\mathrm{Sh}(C,J)$ is a topos for every small site, and $\tau_{_{J}}: \mathrm{Sh}(C,J) \rightarrow \widehat{C}$ denotes the canonical geometric morphism, whose direct image is the inclusion and whose inverse image is the sheafification functor. See \cite{SGA4} (Exposé II and IV) and \cite{Elephant} (Part~C, Section~2.1).

\end{aforisma}

\begin{aforisma}\label{Geometric immersions}
	A geometric morphism $\varphi: X \rightarrow Y$ is called a \emph{geometric immersion} when $\varphi_{\ast}$ is fully faithful, which means that the co-unit $\varphi^{\ast}\varphi_{\ast} \Rightarrow 1_{X}$ is an isomorphism; it is called a \emph{geometric surjection} when $\varphi^{\ast}$ is faithful (equivalently, conservative). The canonical morphisms $\tau_{_{J}}$ above are geometric immersions. If $\jmath: E' \rightarrow E$ is a geometric immersion and $S$ is the class of morphisms of $E$ inverted by $\jmath^{\ast}$, then, for every topos $T$, the functor $\phi \mapsto \jmath\phi$ is an equivalence from $\mathrm{Homtop}(T,E')$ onto the full subcategory of those $\psi \in \mathrm{Homtop}(T,E)$ whose inverse image inverts $S$. In words: \emph{a geometric morphism $T \rightarrow E$ factors, essentially uniquely, through $\jmath$ precisely when its inverse image inverts the elements of $S$}. See \cite{SGA4} (Exp.~II) and \cite{Elephant} (Part~C, Section~2.2).

\end{aforisma}

\begin{aforisma}\label{Geometric coverings and sums}
	A family of geometric morphisms $\rho_{i}: E_{i} \rightarrow X$, $i \in I$, is a \emph{geometric covering} when the inverse images $\rho_{i}^{\ast}$ are jointly conservative. The \emph{topological sum} $\bigoplus_{i \in I} X_{i}$ of a small family of topoi is represented by the product category $\prod_{i \in I} X_{i}$, with canonical geometric immersions $\sigma_{j}: X_{j} \rightarrow \bigoplus_{i} X_{i}$ whose inverse images are the projections; it is the $2$-coproduct of the $X_{i}$ in $\mathrm{Top}$. A family $(\rho_{i})$ is a geometric covering precisely when the induced morphism $\bigoplus_{i} E_{i} \rightarrow X$ is a geometric surjection. The topos $P^{I} = \bigoplus_{I} P$ is the topos of $I$-indexed families of sets.

\end{aforisma}

\subsubsection*{Points and pointful topoi}

\begin{definition}\label{Point}
	A \emph{point} of a topos $X$ is a geometric morphism $\xi: P \rightarrow X$, and I write $\mathrm{Point}(X) = \mathrm{Homtop}(P,X)$ and $\mathrm{Point}^{\vee}(X) = \mathrm{Point}(X)^{o}$; the latter is the category of the functors $\xi^{\ast}: X \rightarrow P$ commuting with inductive limits and finite projective limits, the arrows being the natural transformations. A topos $X$ is called \emph{pointful} when it satisfies the following condition: if $f$ is an arrow of $X$ such that $\xi^{\ast}(f)$ is an isomorphism for every point $\xi$ of $X$, then $f$ is an isomorphism. A \emph{conservative set of points} of $X$ is a small set $K$ of points such that the family $(\xi)_{\xi \in K}$ is a geometric covering.

\end{definition}

\begin{proposition}\label{Characterization pointful}
	A topos is pointful precisely when it admits a conservative set of points. Every categorical topos $\widehat{C}$ is pointful: the evaluations $x^{\ast}: U \mapsto U_{x}$, $x \in \mathrm{Ob}(C)$, form a conservative set of points of $\widehat{C}$. Pointfulness is invariant under equivalence of topoi.

\end{proposition}

\begin{proof}
	See \cite{TT} (Corollary 7.17, p.~229), where conservative sets of points are called \emph{sufficient} sets of points.

\end{proof}

\begin{example}\label{Examples pointful}
	Besides the categorical topoi, the topos $\mathrm{Sh}(T)$ of sheaves on a topological space $T$ is pointful (the stalks at the points of $T$ form a conservative set of points), and so are the \'etale topoi of schemes and, more generally, the topoi $\mathrm{Sh}(C,J)$ of sheaves on a coherent site (Deligne's theorem), and all the topoi that appear classically in algebraic and differential geometry. The pointless topoi, which are not considered in this article, are typically those of sheaves on locales without enough points.

\end{example}

\begin{aforisma}\label{Pointful stability}
	The class of pointful topoi is stable under topological sums: if $K_{i}$ is a conservative set of points of $X_{i}$, then $\{\sigma_{i}\xi \mid i \in I,\ \xi \in K_{i}\}$ is a conservative set of points of $\bigoplus_{i} X_{i}$. More generally, it is stable under \emph{geometric coverings}: if $(\rho_{i}: E_{i} \rightarrow X)_{i}$ is a geometric covering and every $E_{i}$ is pointful, then $X$ is pointful, a conservative set of points being $\{\rho_{i}\xi \mid i \in I,\ \xi \in K_{i}\}$. Pointful topoi are \emph{not} stable under arbitrary geometric immersions, nor, in general, under arbitrary pullbacks or products; this is the reason why only sums and \'etale slices appear in the axioms of Section~\ref{Axioms of weak left top derivators}.

\end{aforisma}

\begin{aforisma}\label{Notation points}
	For a morphism $f$ of $X$ and a point $\xi$ of $X$, I write $f_{\xi} =_{df} \xi^{\ast}(f)$, and similarly $U_{\xi} =_{df} \xi^{\ast}(U)$ for an object $U$. If $\varphi: X \rightarrow Y$ is a geometric morphism and $\xi$ a point of $X$, then $\varphi\xi$ is a point of $Y$ and $(\varphi^{\ast}f)_{\xi} \cong f_{\varphi\xi}$.

\end{aforisma}

\begin{theorem}\label{Johnstone generating points}
	For every topos $X$, $\mathrm{Point}^{\vee}(X)$ is an accessible category, and filtered inductive limits in $\mathrm{Point}^{\vee}(X)$ are computed termwise: if $\rho: I \rightarrow \mathrm{Point}^{\vee}(X)$ is a filtered diagram and $\xi = \varinjlim_{i}\rho_{i}$, then the canonical morphism $\varinjlim_{i}\rho_{i}^{\ast}(U) \rightarrow \xi^{\ast}(U)$ is an isomorphism, naturally in $U \in \mathrm{Ob}(X)$. Moreover, there exists a small set $K$ of points of $X$ such that every point of $X$ is a filtered colimit, in $\mathrm{Point}^{\vee}(X)$, of points in $K$.
	
\end{theorem}

\begin{proof}
	See \cite{TT} (Corollary 7.14, p.~227, and Theorem 7.16, p.~228) and \cite{Elephant} (D2.3.12).
	
\end{proof}

A set $K$ as in the second assertion will be called a \emph{generating set of points} of $X$. A generating set of points of a pointful topos is always a conservative one.

\subsubsection*{\'Etale morphisms and \'etale squares}

\begin{aforisma}\label{Etale morphisms}
	For an object $U$ of a topos $X$, the slice category $X_{/U}$ is a topos, and the forgetful functor $(j_{_{X,U}})_{!}: X_{/U} \rightarrow X$, $(V,p) \mapsto V$, is the left adjoint of the inverse image $(j_{_{X,U}})^{\ast}: V \mapsto (V \times U,\mathrm{pr}_{2})$ of a geometric morphism
	$$ j_{_{X,U}}: X_{/U} \longrightarrow X, $$
	called the \emph{\'etale geometric morphism} associated to $U$; thus $j_{_{X,U}}$ is essential, and $(j_{_{X,U}})_{\ast} = \Pi_{U}$ is the right adjoint of $(j_{_{X,U}})^{\ast}$. A geometric morphism is called \emph{\'etale} when it is equivalent to some $j_{_{X,U}}$ in $\mathrm{Top}_{/X}$. \'Etale morphisms are stable under composition, since $(X_{/U})_{/(V,p)} \simeq X_{/V}$.

\end{aforisma}

\begin{aforisma}\label{Etale squares}
	Let $\varphi: X \rightarrow Y$ be a geometric morphism and $U$ an object of $Y$. I denote by $X_{/U}$ the topos $X_{/\varphi^{\ast}U}$, and by $j_{_{X,U}}$ the \'etale morphism $j_{_{X,\varphi^{\ast}U}}$. Each such $U$ induces a geometric morphism $\varphi_{/U}: X_{/U} \rightarrow Y_{/U}$, with $(\varphi_{/U})^{\ast}: (U',p) \mapsto (\varphi^{\ast}U',\varphi^{\ast}(p))$ and $(\varphi_{/U})_{\ast}: (V,s) \mapsto (\varphi_{\ast}V,\varphi_{\ast}(s))$, and the commutative square
	\[
	\xymatrix{
		X_{/U} \ar[d]_{\varphi_{/U}} \ar[rr]^{j_{_{X,U}}} & & X \ar[d]^{\varphi} \\
		Y_{/U} \ar[rr]_{j_{_{Y,U}}} & & Y
	}
	\]
	is $2$-cartesian in $\mathrm{Top}$ \cite{SGA4} (Exp.~IV, 5.11). An \emph{\'etale square} is a $2$-cartesian square of topoi
	\[
	\xymatrix{
		X' \ar[r]^{\psi'} \ar[d]_{\varphi'} & X \ar[d]^{\varphi} \\
		Y' \ar[r]_{\psi} & Y
	}
	\]
	in which $\psi$ (and hence $\psi'$) is \'etale; by what precedes, it is, up to equivalence, of the form above. \'Etale squares are stable under horizontal and vertical composition.

\end{aforisma}

\begin{proposition}\label{Etale slices are pointful}
	Let $X$ be a pointful topos and $U$ an object of $X$. Then $X_{/U}$ is pointful. More precisely, if $K$ is a conservative set of points of $X$, then the points $\xi_{s}: P \rightarrow X_{/U}$, $\xi \in K$, $s \in \xi^{\ast}(U)$, with inverse images
	$$ \xi_{s}^{\ast}(V,p) =_{df} \text{the fibre of } \xi^{\ast}(p): \xi^{\ast}V \rightarrow \xi^{\ast}U \text{ over } s, $$
	form a conservative set of points of $X_{/U}$, and $\xi \cong j_{_{X,U}}\xi_{s}$ for every $s$.

\end{proposition}

\begin{proof}
	The functor $\xi_{s}^{\ast}$ commutes with inductive limits and finite projective limits, because inductive limits and finite projective limits in $P$ are stable under base change along $\{s\} \rightarrow \xi^{\ast}U$. If $f$ is an arrow of $X_{/U}$ such that $\xi_{s}^{\ast}(f)$ is an isomorphism for every $\xi \in K$ and $s \in \xi^{\ast}U$, then, since $\xi^{\ast}V = \coprod_{s \in \xi^{\ast}U} \xi_{s}^{\ast}(V,p)$ naturally in $(V,p)$, $\xi^{\ast}((j_{_{X,U}})_{!}f)$ is an isomorphism for every $\xi \in K$. Thus $(j_{_{X,U}})_{!}f$ is an isomorphism in $X$, and $f$ is an isomorphism in $X_{/U}$, since $(j_{_{X,U}})_{!}$ is conservative.

\end{proof}

\begin{notation}\label{Notation S}
	I denote by $\mathrm{Top}_{\mathrm{p}}$ the full sub-$2$-category of $\mathrm{Top}$ formed by the pointful topoi, and by $\mathrm{Top}_{\mathrm{cat}}$ the full sub-$2$-category formed by the \emph{categorical} topoi, i.e., those equivalent to $\widehat{C}$ for some small category $C$. By (\ref{Characterization pointful}), $\mathrm{Top}_{\mathrm{cat}} \subset \mathrm{Top}_{\mathrm{p}}$.

	A \emph{domain} is a full sub-$2$-category $\mathscr{S}$ of $\mathrm{Top}$ which is closed under equivalence of topoi, closed under small topological sums, and contains $\mathrm{Top}_{\mathrm{cat}}$. Examples are $\mathrm{Top}_{\mathrm{cat}}$ itself ($\bigoplus_{i}\widehat{C_{i}} \simeq \widehat{\coprod_{i}C_{i}}$), $\mathrm{Top}_{\mathrm{p}}$ (\ref{Pointful stability}), and $\mathrm{Top}$. From now on, $\mathscr{S}$ denotes a domain. In particular $P \in \mathscr{S}$, and every topos of $\mathscr{S}$ is equivalent to $\mathrm{Sh}(C,J)$ for a standard small site (\ref{Gen sets of topoi}). A geometric immersion (resp. surjection, \'etale morphism) of $\mathscr{S}$ is a geometric immersion (resp. surjection, \'etale morphism) of $\mathrm{Top}$ between topoi of $\mathscr{S}$; an \'etale square of $\mathscr{S}$ is an \'etale square (\ref{Etale squares}) all of whose vertices lie in $\mathscr{S}$. No stability under \'etale slices is assumed. The class of pointful topoi will be needed only in Section~\ref{Existence}, where $\mathscr{S}$ is moreover contained in $\mathrm{Top}_{\mathrm{p}}$.
\end{notation}

\subsubsection*{Functors, flat functors and sites}

\begin{aforisma}\label{Flat functors}
	Let $u: A \rightarrow B$ be a functor between small categories. It induces a geometric morphism $\widehat{u}: \widehat{A} \rightarrow \widehat{B}$ whose inverse image is the restriction $u^{\ast}$ along $u$, and whose direct image is the right Kan extension $u_{\ast}$; the functor $u^{\ast}$ has always a left adjoint $u_{!}$, the left Kan extension, with $u_{!}\mathrm{h}_{A} \cong \mathrm{h}_{B}u$, so $\widehat{u}$ is essential. A functor $u$ is \emph{flat} when $u_{!}$ commutes with finite projective limits; in this case $u_{!}$ is the inverse image of a geometric morphism $u^{\natural}: \widehat{B} \rightarrow \widehat{A}$, and $u^{\natural} \dashv \widehat{u}$ in $\mathrm{Top}$, i.e.,
	\[
	\xymatrix@C+3pc{
		\widehat{B} \ar@<1ex>[r]^-{u^{\natural}} \ar@{}[r]|-{\perp} & \widehat{A} \ar@<1ex>[l]^-{\widehat{u}}
	}
	\qquad (u^{\natural})^{\ast} = u_{!}, \quad (u^{\natural})_{\ast} = u^{\ast}.
	\]
	Conversely, if $\widehat{u}$ has a left adjoint $\phi$ in $\mathrm{Top}$, then $u$ is flat and $\phi \cong u^{\natural}$. Every point $\xi$ of $\widehat{C}$ is of the form $\xi^{\ast} = (F_{\xi})_{!}$ for a flat functor $F_{\xi} = \xi^{\ast}\mathrm{h}_{C}: C \rightarrow P$, and every flat functor arises in this way; flat functors $C \rightarrow \mathrm{Set}$ are the functors whose category of elements has filtered opposite. Finally, a functor between finitely complete categories is flat precisely when it commutes with finite projective limits. See \cite{SGA4} (Exp.~I, 5.4 and Exp.~IV, 3).

\end{aforisma}

\begin{aforisma}\label{Sites}
	A \emph{morphism of standard small sites} $u: (C',J') \rightarrow (C,J)$ is a functor $u: C' \rightarrow C$ which is flat (i.e., exact) and continuous (i.e., $u^{\ast}$ sends sheaves to sheaves); it induces a geometric morphism $\mathrm{Sh}(u): \mathrm{Sh}(C,J) \rightarrow \mathrm{Sh}(C',J')$ whose inverse image is induced by $u_{!}$. Standard small sites, their morphisms, and the natural transformations between them form a $2$-category $\mathrm{Site}_{\mathrm{std}}$, and $\mathrm{Sh}$ is a $2$-functor $\mathrm{Site}_{\mathrm{std}} \rightarrow \mathrm{Top}^{o}$. If $\top_{C}$ denotes the coarsest topology on $C$, then $\mathrm{Sh}(C,\top_{C}) = \widehat{C}$, and the $2$-functor $\mathrm{PSh}: (C,J) \mapsto \widehat{C}$ sends $u$ to $u^{\natural}$. The identity functor of $C$ is a morphism of sites $t_{J}: (C,\top_{C}) \rightarrow (C,J)$ and $\mathrm{Sh}(t_{J}) = \tau_{J}$.

\end{aforisma}

\begin{definition}\label{Morita equivalence}
	A morphism of standard small sites $w: (C',J') \rightarrow (C,J)$ is a \emph{Morita-equivalence} when $\mathrm{Sh}(w): \mathrm{Sh}(C,J) \rightarrow \mathrm{Sh}(C',J')$ is an equivalence of topoi.

\end{definition}

\begin{aforisma}\label{Site pt}
	Let $\mathscr{S}$ be a full sub-$2$-category of $\mathrm{Top}$ closed under equivalence of topoi (for instance a domain). I denote by $\mathrm{Site}_{\mathscr{S}}$ the full sub-$2$-category of $\mathrm{Site}_{\mathrm{std}}$ formed by the standard small sites $(C,J)$ such that $\mathrm{Sh}(C,J)$ lies in $\mathscr{S}$. By (\ref{Gen sets of topoi}), every topos of $\mathscr{S}$ is equivalent to $\mathrm{Sh}(C,J)$ for some $(C,J)$ in $\mathrm{Site}_{\mathscr{S}}$, so the $2$-functor
	$$ \mathrm{Sh}: \mathrm{Site}_{\mathscr{S}} \longrightarrow \mathscr{S}^{o} $$
	is well defined, and essentially surjective on objects; if $\mathscr{S}$ contains the categorical topoi, as every domain does, then $\mathrm{PSh}: (C,J) \mapsto \widehat{C}$ is defined on $\mathrm{Site}_{\mathscr{S}}$ as well. Here $\mathscr{S}^{o}$ is the \emph{conjugate opposite} of $\mathscr{S}$, see (\ref{Opposite 2-category}).
\end{aforisma}

\section{Language of prederivators}\label{Language of prederivators}

In this section, I present the general language of prederivators, in which the main notions and results, meaningful for both categorical and topological prederivators, are expressed. 

\subsubsection*{Prederivators}

\begin{aforisma}\label{Opposite 2-category}
	For a $2$-category $\mathscr{S}$, I denote by $\mathscr{S}^{o}$ its \emph{conjugate opposite}: it has the same objects, $\mathscr{S}^{o}(X,Y) =_{df} \mathscr{S}(Y,X)^{o}$; in other words, \emph{both} the $1$-morphisms and the $2$-morphisms are reversed. This is the convention under which, for $\mathscr{S} = \mathrm{Top}$, geometric natural transformations $\alpha: \varphi \Rightarrow \psi$ are sent by inverse images to natural transformations $\alpha^{\ast}: \psi^{\ast} \Rightarrow \varphi^{\ast}$.
\end{aforisma}

\begin{definition}\label{Prederivator}
	Let $\mathscr{S}$ be a $2$-category. A \emph{prederivator of domain} $\mathscr{S}$ (or an $\mathscr{S}$-\emph{prederivator}) is a $2$-functor of type
	$$ \mathrm{D}: \mathscr{S}^{o} \longrightarrow \mathrm{CAT}. $$
	By definition, a prederivator as above consists of the following data:

	---for every object $X$ in $\mathscr{S}$, a category $\mathrm{D}(X)$;

	---for every $1$-morphism $\varphi: X \rightarrow Y$ in $\mathscr{S}$, an \emph{inverse image functor}
	$$ \varphi^{\ast}: \mathrm{D}(Y) \longrightarrow \mathrm{D}(X); $$

	---for every $2$-morphism in $\mathscr{S}$ of the form
	\[
	\xymatrix@C+2pc{
		X \rtwocell<6>^{\varphi}_{\psi}{\;\;\;\alpha} & Y}
	\]
	an \emph{inverse natural transformation}
	\[
	\xymatrix@C+2pc{
		\mathrm{D}(Y) \rtwocell<6>^{\psi^{\ast}}_{\varphi^{\ast}}{\;\;\;\alpha^{\ast}} & \mathrm{D}(X).}
	\]
	Moreover, these data are subject to the following conditions:

	(PD1) For each triplet of consecutive $1$-morphisms $X \xrightarrow{\varphi} Y \xrightarrow{\psi} Z$ there is an assigned natural isomorphism
	$$ \mathsf{c}_{\varphi,\psi}: (\psi \varphi)^{\ast} \cong \varphi^{\ast}\psi^{\ast}, $$
	and, for each object $X$, $(1_{X})^{\ast} = 1_{\mathrm{D}(X)}$.

	(PD2) For any two vertically consecutive $2$-morphisms
	\[
	\xymatrix@C+2pc{
		X \ruppertwocell^{\varphi}{\alpha}
		\rlowertwocell_{\chi}{\beta}
		\ar[r]_(.35){\psi} & Y}
	\]
	the equality $(\beta\alpha)^{\ast} = \alpha^{\ast}\beta^{\ast}$ holds, and, for any $1$-morphism $\varphi$, $(1_{\varphi})^{\ast} = 1_{\varphi^{\ast}}$.

	(PD3) (\emph{Naturality axiom}). For any concatenation of $2$-cells in $\mathscr{S}$ of the form
	\[
	\xymatrix@C+2pc{
		X \rtwocell<6>^{\varphi}_{\varphi'}{\;\;\;\alpha} & Y \rtwocell<6>^{\psi}_{\psi'}{\;\;\;\beta} & Z}
	\]
	the square
	\[
	\xymatrix{
		(\psi'\varphi')^{\ast} \ar@{=>}[r]^-{\mathsf{c}_{\varphi',\psi'}} \ar@{=>}[d]_-{(\beta \star \alpha)^{\ast}} & (\varphi')^{\ast}(\psi')^{\ast} \ar@{=>}[d]^-{\alpha^{\ast} \star \beta^{\ast}} \\
		(\psi\varphi)^{\ast} \ar@{=>}[r]_-{\mathsf{c}_{\varphi,\psi}} & \varphi^{\ast}\psi^{\ast}
	}
	\]
	commutes.

	(PD4) (\emph{Composition axiom}). For any three consecutive $1$-morphisms $X \xrightarrow{\varphi} Y \xrightarrow{\psi} Z \xrightarrow{\chi} T$ the square
	\[
	\xymatrix{
		(\chi\psi\varphi)^{\ast} \ar@{=>}[rr]^-{\mathsf{c}_{\psi\varphi,\chi}} \ar@{=>}[d]_-{\mathsf{c}_{\varphi,\chi\psi}} & & (\psi\varphi)^{\ast}\chi^{\ast} \ar@{=>}[d]^-{\mathsf{c}_{\varphi,\psi} \star \chi^{\ast}} \\
		\varphi^{\ast}(\chi\psi)^{\ast} \ar@{=>}[rr]_-{\varphi^{\ast} \star \mathsf{c}_{\psi,\chi}} & & \varphi^{\ast}\psi^{\ast}\chi^{\ast}
	}
	\]
	commutes.

	(PD5) (\emph{Unity axiom}). For any $1$-morphism $\varphi: X \rightarrow Y$: $\mathsf{c}_{1_{X},\varphi} = 1_{\varphi^{\ast}} = \mathsf{c}_{\varphi,1_{Y}}$.
\end{definition}

\begin{aforisma}\label{Strict prederivators}
	A prederivator is called \emph{strict} when its composition constraints are identities, i.e., $(\psi\varphi)^{\ast} = \varphi^{\ast}\psi^{\ast}$; then (PD4) and (PD5) are automatic, and (PD3) says that $(\beta\star\alpha)^{\ast} = \alpha^{\ast}\star\beta^{\ast}$. Prederivators over topoi are usually non-strict (the inverse image of a composite is only canonically isomorphic to the composite of the inverse images); this is why prederivators are defined above as general, \emph{non-strict} $2$-functors, as in \cite{Ayoub} (Definition 2.1.44).\footnote{Some authors also relax the identities; since this never happens below, I do not consider that variant.}
\end{aforisma}

\begin{aforisma}\label{Co-prederivators}
	A \emph{co-prederivator} of domain $\mathscr{S}$ is a prederivator of domain $\mathscr{S}^{o}$, i.e., a $2$-functor $\mathrm{D}: \mathscr{S} \rightarrow \mathrm{CAT}$; it assigns to $\varphi: X \rightarrow Y$ a functor $\mathrm{D}(\varphi): \mathrm{D}(X) \rightarrow \mathrm{D}(Y)$, and to $\alpha: \varphi \Rightarrow \psi$ a natural transformation $\mathrm{D}(\alpha): \mathrm{D}(\varphi) \Rightarrow \mathrm{D}(\psi)$, subject to the dual conditions.
\end{aforisma}

\begin{aforisma}\label{Adj in a 2-cat}
	Recall that a $1$-morphism $\varphi: X \rightarrow Y$ of a $2$-category is a \emph{left adjoint} of $\psi: Y \rightarrow X$ (written $\varphi \dashv \psi$) when there are $2$-morphisms
	$$ \varepsilon: \varphi\psi \Longrightarrow 1_{Y}, \qquad \eta: 1_{X} \Longrightarrow \psi\varphi $$
	satisfying the triangular identities
	\[
	\xymatrix{
		\varphi\psi\varphi \ar@{=>}[r]^-{\varepsilon \star \varphi} & \varphi & & \psi\varphi\psi \ar@{=>}[r]^-{\psi \star \varepsilon} & \psi \\
		\varphi \ar@{=>}[u]^-{\varphi \star \eta} \ar@{=>}[ur]_-{1_{\varphi}} & & & \psi \ar@{=>}[u]^-{\eta \star \psi} \ar@{=>}[ur]_-{1_{\psi}} &
	}
	\]
	i.e., $1_{\varphi} = (\varepsilon\star\varphi)(\varphi\star\eta)$ and $1_{\psi} = (\psi\star\varepsilon)(\eta\star\psi)$.
\end{aforisma}

\begin{proposition}\label{Adj proposition prederivators}
	Let $\mathrm{D}$ be a prederivator of domain $\mathscr{S}$. If $\varphi \dashv \psi$ in $\mathscr{S}$, then $\varphi^{\ast} \dashv \psi^{\ast}$ in $\mathrm{CAT}$.
\end{proposition}

\begin{proof}
	The proof is conceptual: \emph{an adjunction is a notion defined by equations between $2$-cells, hence it is preserved by every $2$-functor.} Indeed, if $\varphi \dashv \psi$ in $\mathscr{S}$, with unit $\eta$ and co-unit $\varepsilon$ as in (\ref{Adj in a 2-cat}), then $\varphi^{o} \dashv \psi^{o}$ in $\mathscr{S}^{o}$, with co-unit $\eta^{o}: \varphi^{o}\psi^{o} \Rightarrow 1_{X}$ and unit $\varepsilon^{o}: 1_{Y} \Rightarrow \psi^{o}\varphi^{o}$, because the passage to the conjugate opposite reverses simultaneously the order of composition of $1$-morphisms and the direction of $2$-morphisms, which leaves the shape of the triangular identities unchanged. Now $\mathrm{D}: \mathscr{S}^{o} \rightarrow \mathrm{CAT}$ is a $2$-functor which, even if non-strict, is equivalent to a strict one (coherence theorem for pseudo-functors \cite{GPS}); a strict $2$-functor sends the triangular identities to the triangular identities, so $\varphi^{\ast} \dashv \psi^{\ast}$, and the property is transported back, adjunctions being stable under isomorphisms of functors.
	
	For the record, the unit and the co-unit of $\varphi^{\ast} \dashv \psi^{\ast}$ are obtained by transporting $\varepsilon^{o}$ and $\eta^{o}$ along the constraints:
	\[
	\xymatrix@C+1pc{
		\varepsilon' : \varphi^{\ast}\psi^{\ast} \ar@{=>}[r]^-{\mathsf{c}_{\varphi,\psi}^{-1}} & (\psi\varphi)^{\ast} \ar@{=>}[r]^-{\eta^{\ast}} & 1_{\mathrm{D}(X)},
	}
	\qquad
	\xymatrix@C+1pc{
		\eta' : 1_{\mathrm{D}(Y)} \ar@{=>}[r]^-{\varepsilon^{\ast}} & (\varphi\psi)^{\ast} \ar@{=>}[r]^-{\mathsf{c}_{\psi,\varphi}} & \psi^{\ast}\varphi^{\ast},
	}
	\]
	and the triangular identities $1_{\varphi^{\ast}} = (\varepsilon'\star\varphi^{\ast})(\varphi^{\ast}\star\eta')$ and $1_{\psi^{\ast}} = (\psi^{\ast}\star\varepsilon')(\eta'\star\psi^{\ast})$ follow by pasting the images by $\mathrm{D}$ of the triangular identities of $\varphi \dashv \psi$ with the naturality squares (PD3) of $\varepsilon\star\varphi$ and $\varphi\star\eta$ and the hexagon (PD4) for the triple $X \xrightarrow{\varphi} Y \xrightarrow{\psi} X \xrightarrow{\varphi} Y$; I leave the details to the reader.
\end{proof}

\subsubsection*{Direct (co)homological images}

\begin{definition}\label{Direct images}
	Let $\mathrm{D}$ be a prederivator of domain $\mathscr{S}$. A $1$-morphism $\varphi: X \rightarrow Y$ of $\mathscr{S}$ admits a \emph{direct cohomological} (resp. \emph{homological}) \emph{image} relative to $\mathrm{D}$ when the functor $\varphi^{\ast}: \mathrm{D}(Y) \rightarrow \mathrm{D}(X)$ admits a right (resp. left) adjoint, denoted by
	$$ \varphi_{\ast}: \mathrm{D}(X) \longrightarrow \mathrm{D}(Y) \qquad (\text{resp. } \varphi_{!}: \mathrm{D}(X) \longrightarrow \mathrm{D}(Y)). $$
\end{definition}

\begin{aforisma}\label{Direct images of 2-cells}
	Let $\varphi,\psi: X \rightarrow Y$ be $1$-morphisms admitting direct homological images, and let $\alpha: \varphi \Rightarrow \psi$ be a $2$-morphism. From the adjunctions $\varphi_{!} \dashv \varphi^{\ast}$ and $\psi_{!} \dashv \psi^{\ast}$ we get a canonical natural transformation $\alpha_{!}: \varphi_{!} \Rightarrow \psi_{!}$, given by the composition
	\[
	\xymatrix{
		\varphi_{!} \ar@{=>}[rr]^-{\varphi_{!}\star\eta_{\psi}} & & \varphi_{!}\psi^{\ast}\psi_{!} \ar@{=>}[rr]^-{\varphi_{!}\star\alpha^{\ast}\star\psi_{!}} & & \varphi_{!}\varphi^{\ast}\psi_{!} \ar@{=>}[rr]^-{\varepsilon_{\varphi}\star\psi_{!}} & & \psi_{!},
	}
	\]
	where $\eta_{\psi}$ is the unit of $\psi_{!} \dashv \psi^{\ast}$ and $\varepsilon_{\varphi}$ the co-unit of $\varphi_{!} \dashv \varphi^{\ast}$. Dually, if $\varphi$ and $\psi$ admit direct cohomological images, one gets $\alpha_{\ast}: \varphi_{\ast} \Rightarrow \psi_{\ast}$. Whenever they exist, $\alpha_{!}$ and $\alpha_{\ast}$ are called the \emph{direct homological} and \emph{cohomological images} of $\alpha$.
\end{aforisma}

\begin{proposition}\label{Adj propo direct images}
	Let $\mathrm{D}$ be a prederivator of domain $\mathscr{S}$ and $\varphi: X \rightarrow Y$ a $1$-morphism of $\mathscr{S}$. If $\varphi$ admits a right adjoint $\rho$, then $\varphi$ admits a direct cohomological image, which can be represented by $\varphi_{\ast} = \rho^{\ast}$. If $\varphi$ admits a left adjoint $\ell$, then $\varphi$ admits a direct homological image, and $\varphi_{!} = \ell^{\ast}$.
\end{proposition}

\begin{proof}
	By (\ref{Adj proposition prederivators}), $\varphi \dashv \rho$ gives $\varphi^{\ast} \dashv \rho^{\ast}$, and $\ell \dashv \varphi$ gives $\ell^{\ast} \dashv \varphi^{\ast}$.
\end{proof}

\subsubsection*{Exact squares}

\begin{aforisma}\label{2-squares}
	A $2$-\emph{square} in $\mathscr{S}$ is a $2$-diagram of type
	\[
	\xymatrix{
		X' \ar[r]^{f'} \ar[d]_{g'} & X \ar[d]^{g} \\
		Y' \ar[r]_{f} & Y \ar@{}[ul]|{\alpha}
	}
	\]
	where the \emph{linking transformation} is a $2$-morphism $\alpha: gf' \Rightarrow fg'$. The $2$-square is \emph{essentially commutative} when $\alpha$ is an isomorphism, and \emph{commutative} when $\alpha$ is an identity.
\end{aforisma}

\begin{aforisma}\label{Vertical and Horizontl compositions}
	In any $2$-category $\mathscr{S}$, $2$-squares can be composed horizontally and vertically.

	(1) (\emph{Horizontal composition}). Given
	\[
	\xymatrix{
		X'' \ar[r]^{h'} \ar[d]_{f''} & X' \ar[r]^{f'} \ar[d]^{g'} & X \ar[d]^{g} \\
		Y'' \ar[r]_{h} & Y' \ar[r]_{f} \ar@{}[ul]|{\beta} & Y \ar@{}[ul]|{\alpha}
	}
	\]
	the composite square has linking transformation $\alpha \circ_{\mathsf{h}} \beta =_{df} (f \star \beta)(\alpha \star h')$.

	(2) (\emph{Vertical composition}). Given
	\[
	\xymatrix{
		X' \ar[r]^{f''} \ar[d]_{h'} & X \ar[d]^{h} \\
		Y' \ar[r]^{f'} \ar[d]_{g'} \ar@{}[ur]|{\alpha}& Y \ar[d]^{g} \\
		Z' \ar[r]_{f} \ar@{}[ur]|{\beta} & Z
	}
	\]
	the composite square (outer rectangle) has linking transformation $\beta \circ_{\mathsf{v}} \alpha =_{df} (\beta \star h')(g \star \alpha)$.
\end{aforisma}

\begin{aforisma}\label{Exchange 2-squares}
	Let $\alpha: gf' \Rightarrow fg'$ be a $2$-square as in (\ref{2-squares}). If $g$ admits a right adjoint $r$ and $g'$ a right adjoint $r'$, with co-units $\varepsilon,\varepsilon'$ and units $\eta,\eta'$, we get a canonical $2$-arrow $f'r' \Rightarrow rf$, given by the composite
	\[
	\xymatrix{
		f'r' \ar@{=>}[rr]^-{\eta \star f'r'} & & rgf'r' \ar@{=>}[rr]^-{r \star \alpha \star r'} & & rfg'r' \ar@{=>}[rr]^-{rf \star \varepsilon'} & & rf.
	}
	\]
	If, on the other hand, $f$ has a left adjoint $l$ and $f'$ a left adjoint $l'$, we get a canonical $2$-arrow $lg \Rightarrow g'l'$, given by
	\[
	\xymatrix{
		lg \ar@{=>}[rr]^-{lg \star \eta'} & & lgf'l' \ar@{=>}[rr]^-{l \star \alpha \star l'} & & lfg'l' \ar@{=>}[rr]^-{\varepsilon \star g'l'} & & g'l'.
	}
	\]
\end{aforisma}

\begin{aforisma}\label{Exchange transformations preder}
	(\emph{Exchange transformations}). Let $\mathrm{D}$ be a prederivator of domain $\mathscr{S}$. A $2$-square of $\mathscr{S}$
	\[
	\xymatrix{
		X' \ar[r]^{\psi'} \ar[d]_{\varphi'} & X \ar[d]^{\varphi} \\
		Y' \ar[r]_{\psi} & Y \ar@{}[ul]|{\alpha}
	}
	\]
	with $\alpha: \varphi\psi' \Rightarrow \psi\varphi'$, induces a canonical natural transformation
	$$ \tilde{\alpha} =_{df} \mathsf{c}_{\varphi',\psi}\,\alpha^{\ast}\,(\mathsf{c}_{\varphi,\psi'})^{-1}: (\varphi')^{\ast}\psi^{\ast} \Longrightarrow (\psi')^{\ast}\varphi^{\ast},
	$$
	i.e., a \emph{derived $2$-square}
	\[
	\xymatrix{
		\mathrm{D}(Y) \ar[rr]^{\psi^{\ast}} \ar[d]_{\varphi^{\ast}} & & \mathrm{D}(Y') \ar[d]^{(\varphi')^{\ast}} \\
		\mathrm{D}(X) \ar[rr]_{(\psi')^{\ast}} & & \mathrm{D}(X') \ar@{}[ul]|{\tilde{\alpha}}
	}
	\]
	(the orientation of $\tilde\alpha$ is that of the linking transformation $(\varphi')^{\ast}\psi^{\ast} \Rightarrow (\psi')^{\ast}\varphi^{\ast}$, whose source is the composite through $\mathrm{D}(Y')$). If $\varphi$ and $\varphi'$ admit direct cohomological images, (\ref{Exchange 2-squares}) yields a canonical \emph{exchange transformation}
	$$ \mathrm{Ex}(\alpha): \psi^{\ast}\varphi_{\ast} \Longrightarrow (\varphi')_{\ast}(\psi')^{\ast}. $$
	If $\psi$ and $\psi'$ admit direct homological images, we get a \emph{co-exchange transformation}
	$$ \mathrm{Co}(\alpha): \psi_{!}\varphi^{\ast} \Longrightarrow (\varphi')^{\ast}(\psi')_{!}$$
	(with the obvious meaning: $\varphi^{\ast}$ is applied on the side of $\mathrm{D}(Y)$ and so on).
\end{aforisma}

\begin{definition}\label{D-exact squares}
	Let $\mathrm{D}$ be a prederivator of domain $\mathscr{S}$. A $2$-square of $\mathscr{S}$ as in (\ref{Exchange transformations preder}) is called $\mathrm{D}$-\emph{exact} when $\varphi$ and $\varphi'$ admit direct cohomological images with respect to $\mathrm{D}$ and the exchange transformation $\mathrm{Ex}(\alpha)$ is an isomorphism. Dually, it is called $\mathrm{D}$-\emph{co-exact} when $\psi$ and $\psi'$ admit direct homological images and $\mathrm{Co}(\alpha)$ is an isomorphism.
\end{definition}

\begin{remark}\label{Composition of exact squares}
	Horizontal composites of $\mathrm{D}$-exact squares are $\mathrm{D}$-exact, and likewise for vertical composites, because exchange transformations are compatible with pasting of $2$-squares; this is routine and left to the reader. In the context of topoi, the $\mathrm{D}$-exact squares that matter below are the \'etale squares of (\ref{Etale squares}), and the squares induced by sums.
\end{remark}

\subsubsection*{Morphisms of prederivators}

\begin{definition}\label{Morphism of prederivators}
	Let $\mathrm{D}$ and $\mathrm{D}'$ be prederivators of domain $\mathscr{S}$. A \emph{morphism of prederivators} $\mathpzc{F}: \mathrm{D} \rightarrow \mathrm{D}'$ is just a morphism (pseudo-natural transformation) of $2$-functors. It consists of the following data:

	(i) for every object $X$ in $\mathscr{S}$, a functor $\mathpzc{F}_{X}: \mathrm{D}(X) \rightarrow \mathrm{D}'(X)$;

	(ii) for every $1$-morphism $\varphi: X \rightarrow Y$ in $\mathscr{S}$, a natural isomorphism $\gamma_{\mathpzc{F},\varphi}: \varphi^{\ast}\mathpzc{F}_{Y} \Rightarrow \mathpzc{F}_{X}\varphi^{\ast}$, i.e., an essentially commutative $2$-square
	\[
	\xymatrix{
		\mathrm{D}(Y) \ar[d]_{\varphi^{\ast}} \ar[r]^{\mathpzc{F}_{Y}} & \mathrm{D}'(Y) \ar[d]^{\varphi^{\ast}} \\
		\mathrm{D}(X) \ar[r]_{\mathpzc{F}_{X}} & \mathrm{D}'(X). \ar@{}[ul]|{\gamma_{\mathpzc{F},\varphi}}
	}
	\]
	These data are subject to the following \emph{coherence conditions}.

	(a) (\emph{Identity coherence}). For any object $X$, $\gamma_{\mathpzc{F},1_{X}} = 1_{\mathpzc{F}_{X}}$.

	(b) (\emph{Compositional coherence}). Let $X \xrightarrow{\varphi} Y \xrightarrow{\psi} Z$ be consecutive $1$-morphisms of $\mathscr{S}$. The two squares $\gamma_{\mathpzc{F},\psi}$ and $\gamma_{\mathpzc{F},\varphi}$ can be composed vertically, giving the $2$-diagram
	\[
	\xymatrix{
		\mathrm{D}(Z) \ar[r]^{\mathpzc{F}_{Z}} \ar[d]_{\psi^{\ast}} & \mathrm{D}'(Z) \ar[d]^{\psi^{\ast}} \\
		\mathrm{D}(Y) \ar[d]_{\varphi^{\ast}} \ar[r]^{\mathpzc{F}_{Y}} \ar@{}[ur]|{\gamma_{\mathpzc{F},\psi}} & \mathrm{D}'(Y) \ar[d]^{\varphi^{\ast}} \\
		\mathrm{D}(X) \ar[r]_{\mathpzc{F}_{X}} \ar@{}[ur]|{\gamma_{\mathpzc{F},\varphi}} & \mathrm{D}'(X)
	}
	\]
	whose linking transformation is, by (\ref{Vertical and Horizontl compositions}), $\gamma_{\mathpzc{F},\varphi}\circ_{\mathsf{v}}\gamma_{\mathpzc{F},\psi} = (\gamma_{\mathpzc{F},\varphi}\star\psi^{\ast})(\varphi^{\ast}\star\gamma_{\mathpzc{F},\psi})$. The condition is that this vertical composite is the square $\gamma_{\mathpzc{F},\psi\varphi}$ transported by the composition constraints: the diagram
	\[
	\xymatrix{
		(\psi\varphi)^{\ast}\mathpzc{F}_{Z} \ar@{=>}[rr]^-{\gamma_{\mathpzc{F},\psi\varphi}} \ar@{=>}[d]_-{\mathsf{c}_{\varphi,\psi}\star\mathpzc{F}_{Z}} & & \mathpzc{F}_{X}(\psi\varphi)^{\ast} \ar@{=>}[d]^-{\mathpzc{F}_{X}\star\mathsf{c}'_{\varphi,\psi}} \\
		\varphi^{\ast}\psi^{\ast}\mathpzc{F}_{Z} \ar@{=>}[rr]_-{\gamma_{\mathpzc{F},\varphi}\circ_{\mathsf{v}}\gamma_{\mathpzc{F},\psi}} & & \mathpzc{F}_{X}\varphi^{\ast}\psi^{\ast}
	}
	\]
	commutes, where $\mathsf{c}'$ denotes the composition constraint of $\mathrm{D}'$ (and $\mathsf{c}$ that of $\mathrm{D}$). Equationally:
	$$ (\mathpzc{F}_{X}\star\mathsf{c}'_{\varphi,\psi})\,\gamma_{\mathpzc{F},\psi\varphi} = (\gamma_{\mathpzc{F},\varphi}\star\psi^{\ast})(\varphi^{\ast}\star\gamma_{\mathpzc{F},\psi})\,(\mathsf{c}_{\varphi,\psi}\star\mathpzc{F}_{Z}). $$

	(c) (\emph{Natural coherence}). For any $2$-morphism $\alpha: \varphi \Rightarrow \psi$ of $\mathscr{S}$, with $\varphi,\psi: X \rightarrow Y$, the square
	\[
	\xymatrix{
		\psi^{\ast}\mathpzc{F}_{Y} \ar@{=>}[rr]^-{\gamma_{\mathpzc{F},\psi}} \ar@{=>}[d]_-{\alpha^{\ast}\star\mathpzc{F}_{Y}} & & \mathpzc{F}_{X}\psi^{\ast} \ar@{=>}[d]^-{\mathpzc{F}_{X}\star\alpha^{\ast}} \\
		\varphi^{\ast}\mathpzc{F}_{Y} \ar@{=>}[rr]_-{\gamma_{\mathpzc{F},\varphi}} & & \mathpzc{F}_{X}\varphi^{\ast}
	}
	\]
	commutes, i.e., $(\mathpzc{F}_{X}\star\alpha^{\ast})\gamma_{\mathpzc{F},\psi} = \gamma_{\mathpzc{F},\varphi}(\alpha^{\ast}\star\mathpzc{F}_{Y})$.
\end{definition}

\begin{aforisma}\label{Strict morphism of prederivators}
	A morphism $\mathpzc{F}: \mathrm{D} \rightarrow \mathrm{D}'$ is \emph{strict} when all the $\gamma_{\mathpzc{F},\varphi}$ are identities, i.e., $\varphi^{\ast}\mathpzc{F}_{Y} = \mathpzc{F}_{X}\varphi^{\ast}$. Then (a) is automatic, and (b) and (c) become $\mathsf{c}'_{\varphi,\psi}\star\mathpzc{F}_{Z} = \mathpzc{F}_{X}\star\mathsf{c}_{\varphi,\psi}$ and $\alpha^{\ast}\star\mathpzc{F}_{Y} = \mathpzc{F}_{X}\star\alpha^{\ast}$.
\end{aforisma}

\begin{definition}\label{Modifications}
	Let $\mathpzc{F},\mathpzc{G}: \mathrm{D} \rightarrow \mathrm{D}'$ be two morphisms of prederivators. A \emph{modification} $\mu: \mathpzc{F} \Rightarrow \mathpzc{G}$ is a family of natural transformations $\mu_{X}: \mathpzc{F}_{X} \Rightarrow \mathpzc{G}_{X}$, $X \in \mathrm{Ob}(\mathscr{S})$, such that, for every $1$-morphism $\varphi: X \rightarrow Y$, the square
	\[
	\xymatrix{
		\varphi^{\ast}\mathpzc{F}_{Y} \ar@{=>}[d]_-{\varphi^{\ast}\star\mu_{Y}} \ar@{=>}[rr]^-{\gamma_{\mathpzc{F},\varphi}} & & \mathpzc{F}_{X}\varphi^{\ast} \ar@{=>}[d]^-{\mu_{X}\star\varphi^{\ast}} \\
		\varphi^{\ast}\mathpzc{G}_{Y} \ar@{=>}[rr]_-{\gamma_{\mathpzc{G},\varphi}} & & \mathpzc{G}_{X}\varphi^{\ast}
	}
	\]
	commutes.
\end{definition}

\begin{aforisma}\label{2-category of S-prederivators}
	Prederivators of domain $\mathscr{S}$, morphisms of prederivators and modifications form a $2$-category $\mathrm{Pr}(\mathscr{S})$ ($=[\mathscr{S}^{o},\mathrm{CAT}]$). The composite of $\mathpzc{F}: \mathrm{D} \rightarrow \mathrm{D}'$ and $\mathpzc{G}: \mathrm{D}' \rightarrow \mathrm{D}''$ is given by $(\mathpzc{G}\mathpzc{F})_{X} = \mathpzc{G}_{X}\mathpzc{F}_{X}$ and, for $\varphi: X \rightarrow Y$, by the horizontal composite of the squares
	\[
	\xymatrix{
		\mathrm{D}(Y) \ar[r]^{\mathpzc{F}_{Y}} \ar[d]_{\varphi^{\ast}} & \mathrm{D}'(Y) \ar[r]^{\mathpzc{G}_{Y}} \ar[d]^{\varphi^{\ast}} & \mathrm{D}''(Y) \ar[d]^{\varphi^{\ast}} \\
		\mathrm{D}(X) \ar[r]_{\mathpzc{F}_{X}} & \mathrm{D}'(X) \ar[r]_{\mathpzc{G}_{X}} \ar@{}[ul]|{\gamma_{\mathpzc{F},\varphi}} & \mathrm{D}''(X) \ar@{}[ul]|{\gamma_{\mathpzc{G},\varphi}}
	}
	\]
	i.e., $\gamma_{\mathpzc{G}\mathpzc{F},\varphi} = (\mathpzc{G}_{X}\star\gamma_{\mathpzc{F},\varphi})(\gamma_{\mathpzc{G},\varphi}\star\mathpzc{F}_{Y})$. Modifications compose argument by argument. Since $\mathrm{Pr}(\mathscr{S})$ is a $2$-category, the notions of adjunction, equivalence, etc., make sense for morphisms of prederivators, and a morphism $\mathpzc{F}$ is an equivalence (resp. fully faithful) precisely when every $\mathpzc{F}_{X}$ is an equivalence (resp. fully faithful). A morphism of co-prederivators is a morphism of prederivators of domain $\mathscr{S}^{o}$; it comes with isomorphisms $\lambda_{\mathpzc{F},\varphi}: \mathrm{D}'(\varphi)\mathpzc{F}_{X} \Rightarrow \mathpzc{F}_{Y}\mathrm{D}(\varphi)$, subject to the dual coherence conditions.
\end{aforisma}

\begin{aforisma}\label{Direct images of gammas}
	Let $\mathpzc{F}: \mathrm{D} \rightarrow \mathrm{D}'$ be a morphism of prederivators, and $\varphi: X \rightarrow Y$ a $1$-morphism. If $\varphi$ admits a direct cohomological image with respect to both $\mathrm{D}$ and $\mathrm{D}'$, then the square $\gamma_{\mathpzc{F},\varphi}$, \emph{read in the vertical direction} (the isomorphism $\gamma_{\mathpzc{F},\varphi}^{-1}$ is the linking transformation of the square whose horizontal arrows are the $\varphi^{\ast}$ and the vertical ones the $\mathpzc{F}$),
	\[
	\xymatrix{
		\mathrm{D}(Y) \ar[d]_{\mathpzc{F}_{Y}} \ar[r]^{\varphi^{\ast}} & \mathrm{D}(X) \ar[d]^{\mathpzc{F}_{X}} \\
		\mathrm{D}'(Y) \ar[r]_{\varphi^{\ast}} & \mathrm{D}'(X) \ar@{}[ul]|{\gamma_{\mathpzc{F},\varphi}^{-1}}
	}
	\]
	has an exchange transformation, by (\ref{Exchange 2-squares}): a canonical natural transformation
	$$ \rho_{\mathpzc{F},\varphi}: \mathpzc{F}_{Y}\varphi_{\ast} \Longrightarrow \varphi_{\ast}\mathpzc{F}_{X}. $$
	If $\varphi$ admits direct homological images with respect to both, one gets in the same way
	$$ \lambda_{\mathpzc{F},\varphi}: \varphi_{!}\mathpzc{F}_{X} \Longrightarrow \mathpzc{F}_{Y}\varphi_{!}. $$
\end{aforisma}

\begin{definition}\label{Exact morph of preder}
	A morphism of prederivators $\mathpzc{F}: \mathrm{D} \rightarrow \mathrm{D}'$ is called \emph{exact} (resp. \emph{co-exact}) when, for every $1$-morphism $\varphi$ admitting a direct cohomological (resp. homological) image with respect to both $\mathrm{D}$ and $\mathrm{D}'$, the natural transformation $\rho_{\mathpzc{F},\varphi}$ (resp. $\lambda_{\mathpzc{F},\varphi}$) is an isomorphism. It is \emph{bi-exact} when it is at once exact and co-exact.
\end{definition}

\begin{proposition}\label{Left adj coexact, Right adj exact, Equiv bi-exact}
	A morphism of prederivators admitting a left (resp. right) adjoint in $\mathrm{Pr}(\mathscr{S})$ is exact (resp. co-exact). In particular, every equivalence of prederivators is bi-exact.
\end{proposition}

\begin{proof}
	Formal consequence of the definitions; I leave it to the reader.
\end{proof}

\subsubsection*{Localization of prederivators}

\begin{definition}\label{Localization functors}
	A class $\mathrm{W}$ of arrows of a category $\mathrm{C}$ is called a \emph{class of weak equivalences} when it contains the isomorphisms and has the $2$ out of $3$ property (it is then closed under isomorphisms of arrows). A functor $\mathrm{L}: \mathrm{C} \rightarrow \mathrm{C}'$ is called a \emph{localization} when, for every category $\mathrm{E}$, the functor $-\circ \mathrm{L}: \underline{\mathrm{Hom}}(\mathrm{C}',\mathrm{E}) \rightarrow \underline{\mathrm{Hom}}(\mathrm{C},\mathrm{E})$ is fully faithful with essential image the functors inverting all the arrows inverted by $\mathrm{L}$. Equivalently, if $\mathrm{W}_{\mathrm{L}}$ denotes the class of arrows inverted by $\mathrm{L}$, the induced functor $(\mathrm{W}_{\mathrm{L}})^{-1}\mathrm{C} \rightarrow \mathrm{C}'$ is an equivalence of categories. Every reflection, i.e., every functor having a fully faithful right adjoint, is a localization \cite{GZ} (I.1.3); conversely, a localization having a right adjoint is a reflection.
\end{definition}

\begin{definition}\label{Localizer prederivator}
	A \emph{localizer prederivator} $(\mathrm{D},\mathrm{W})$ of domain $\mathscr{S}$ is a prederivator $\mathrm{D}$ together with a class $\mathrm{W}_{X}$ of arrows of $\mathrm{D}(X)$ for each object $X$, such that $\varphi^{\ast}(\mathrm{W}_{Y}) \subset \mathrm{W}_{X}$ for every $1$-morphism $\varphi: X \rightarrow Y$.
\end{definition}

\begin{aforisma}\label{Localization of a localizer prederivator}
	Let $(\mathrm{D},\mathrm{W})$ be a localizer prederivator. By the universal property of localizations of categories, there is a prederivator $\mathrm{W}^{-1}\mathrm{D}: \mathscr{S}^{o} \rightarrow \mathrm{CAT}$ defined as follows: $\mathrm{W}^{-1}\mathrm{D}(X) =_{df} (\mathrm{W}_{X})^{-1}\mathrm{D}(X)$, with the localizing functors $\ell_{X}: \mathrm{D}(X) \rightarrow \mathrm{W}^{-1}\mathrm{D}(X)$; for each $\varphi: X \rightarrow Y$, $\overline{\varphi}^{\ast}$ is the unique functor making the square
	\[
	\xymatrix{
		\mathrm{D}(Y) \ar[rr]^{\varphi^{\ast}} \ar[d]_{\ell_{Y}} & & \mathrm{D}(X) \ar[d]^{\ell_{X}} \\
		\mathrm{W}^{-1}\mathrm{D}(Y) \ar[rr]_{\overline{\varphi}^{\ast}} & & \mathrm{W}^{-1}\mathrm{D}(X)
	}
	\]
	commute; the transformations $\overline{\alpha}^{\ast}$ and the constraints $\overline{\mathsf{c}}_{\varphi,\psi}$ are the unique ones such that $\ell_{X}\star\alpha^{\ast} = \overline{\alpha}^{\ast}\star\ell_{Y}$ and $\ell_{X}\star\mathsf{c}_{\varphi,\psi} = \overline{\mathsf{c}}_{\varphi,\psi}\star\ell_{Z}$. The axioms (PD1)--(PD5) follow from those of $\mathrm{D}$, by the uniqueness part of the universal property. By construction, the $\ell_{X}$ form a strict morphism of prederivators $\ell: \mathrm{D} \rightarrow \mathrm{W}^{-1}\mathrm{D}$. The same construction applies to localizer co-prederivators.
\end{aforisma}

\begin{proposition}\label{Univ property localized preder}
	Let $(\mathrm{D},\mathrm{W})$ be a localizer prederivator and $\mathpzc{F}: \mathrm{D} \rightarrow \mathrm{D}'$ a morphism of prederivators such that every $\mathpzc{F}_{X}$ inverts all the elements of $\mathrm{W}_{X}$. Then there is a unique morphism of prederivators $\overline{\mathpzc{F}}: \mathrm{W}^{-1}\mathrm{D} \rightarrow \mathrm{D}'$ with $\mathpzc{F} = \overline{\mathpzc{F}}\circ\ell$.
\end{proposition}

\begin{proof}
	Let $\overline{\mathpzc{F}}_{X}$ be the unique functor with $\mathpzc{F}_{X} = \overline{\mathpzc{F}}_{X}\ell_{X}$. For $\varphi: X \rightarrow Y$, the isomorphism $\gamma_{\mathpzc{F},\varphi}: \varphi^{\ast}\mathpzc{F}_{Y} \Rightarrow \mathpzc{F}_{X}\varphi^{\ast}$ is a natural isomorphism between two functors $\mathrm{D}(Y) \rightarrow \mathrm{D}'(X)$ inverting $\mathrm{W}_{Y}$, so it descends uniquely to a natural isomorphism $\overline{\gamma}_{\mathpzc{F},\varphi}: \varphi^{\ast}\overline{\mathpzc{F}}_{Y} \Rightarrow \overline{\mathpzc{F}}_{X}\overline{\varphi}^{\ast}$ in the square
	\[
	\xymatrix{
		\mathrm{W}^{-1}\mathrm{D}(Y) \ar[r]^{\overline{\mathpzc{F}}_{Y}} \ar[d]_{\overline{\varphi}^{\ast}} & \mathrm{D}'(Y) \ar[d]^{\varphi^{\ast}} \\
		\mathrm{W}^{-1}\mathrm{D}(X) \ar[r]_{\overline{\mathpzc{F}}_{X}} & \mathrm{D}'(X), \ar@{}[ul]|{\overline{\gamma}_{\mathpzc{F},\varphi}}
	}
	\qquad \gamma_{\mathpzc{F},\varphi} = \overline{\gamma}_{\mathpzc{F},\varphi}\star\ell_{Y}.
	\]
	The coherence conditions of (\ref{Morphism of prederivators}) for $\overline{\mathpzc{F}}$ are inherited from those of $\mathpzc{F}$, again by the uniqueness part of the universal property, since $\ell_{Z}$, being a localization, is ``epimorphic'' for natural transformations. The uniqueness of $\overline{\mathpzc{F}}$ is proved the same way.
\end{proof}

\begin{definition}\label{Morphism of localizer prederivators}
	A \emph{morphism of localizer prederivators} $\mathpzc{F}: (\mathrm{D},\mathrm{W}) \rightarrow (\mathrm{D}',\mathrm{W}')$ is a morphism of prederivators $\mathpzc{F}: \mathrm{D} \rightarrow \mathrm{D}'$ with $\mathpzc{F}_{X}(\mathrm{W}_{X}) \subset \mathrm{W}'_{X}$ for every $X$.
\end{definition}

\begin{proposition}\label{Locazied morphism of prederivators}
	A morphism of localizer prederivators $\mathpzc{F}: (\mathrm{D},\mathrm{W}) \rightarrow (\mathrm{D}',\mathrm{W}')$ induces a unique morphism of prederivators $\overline{\mathpzc{F}}: \mathrm{W}^{-1}\mathrm{D} \rightarrow (\mathrm{W}')^{-1}\mathrm{D}'$ such that the square
	\[
	\xymatrix{
		\mathrm{D} \ar[rr]^{\mathpzc{F}} \ar[d]_{\ell} & & \mathrm{D}' \ar[d]^{\ell'} \\
		\mathrm{W}^{-1}\mathrm{D} \ar[rr]_{\overline{\mathpzc{F}}} & & (\mathrm{W}')^{-1}\mathrm{D}'
	}
	\]
	commutes.
\end{proposition}

\begin{proof}
	Apply (\ref{Univ property localized preder}) to $\ell'\mathpzc{F}$.
\end{proof}

\begin{corollary}\label{Equiv of localizer preder --> Equiv localized preder}
	In the situation of (\ref{Locazied morphism of prederivators}), suppose that: (1) $\mathpzc{F}$ is an equivalence of prederivators; (2) the classes $\mathrm{W}_{X}$ and $\mathrm{W}'_{X}$ are classes of weak equivalences, for every $X$; (3) for every $X$ and every arrow $f$ of $\mathrm{D}(X)$, if $\mathpzc{F}_{X}(f) \in \mathrm{W}'_{X}$, then $f \in \mathrm{W}_{X}$. Then $\overline{\mathpzc{F}}$ is an equivalence of prederivators.
\end{corollary}

\begin{proof}
	It suffices to see that each $\overline{\mathpzc{F}}_{X}$ is an equivalence. Let $\mathpzc{G}_{X}$ be a quasi-inverse of $\mathpzc{F}_{X}$, with isomorphisms $\eta: 1 \cong \mathpzc{G}_{X}\mathpzc{F}_{X}$ and $\varepsilon: \mathpzc{F}_{X}\mathpzc{G}_{X} \cong 1$. If $f' \in \mathrm{W}'_{X}$, then $\mathpzc{F}_{X}\mathpzc{G}_{X}(f') \cong f'$ lies in $\mathrm{W}'_{X}$ (weak equivalences are closed under isomorphisms of arrows), so $\mathpzc{G}_{X}(f') \in \mathrm{W}_{X}$ by (3); hence $\mathpzc{G}_{X}$ induces a functor on the localizations, and $\eta,\varepsilon$ descend, by the universal property, to isomorphisms exhibiting it as a quasi-inverse of $\overline{\mathpzc{F}}_{X}$.
\end{proof}

\begin{remark}\label{Remark localizer co-prederivators}
	All the above notions and results have evident dual counterparts for co-prederivators; they will be used in Section~\ref{Uniqueness} without further comment.
\end{remark}

\section{Categorical derivators}\label{Categorical derivators}

In this section, $\mathrm{Cat}$ denotes the $2$-category of small categories, functors and natural transformations. The inverse image functors of a prederivator $\mathbb{D}: \mathrm{Cat}^{o} \rightarrow \mathrm{CAT}$ are denoted as in Section~\ref{Language of prederivators}; as usual, an object $a$ of a small category $A$ is identified with the functor $a: e \rightarrow A$, and an arrow $f: a' \rightarrow a$ with a natural transformation $f: a' \Rightarrow a$ between these functors, so that $f^{\ast}: a^{\ast} \Rightarrow (a')^{\ast}$. Recall that a categorical prederivator is a prederivator of domain $\mathrm{Cat}$.

\begin{aforisma}\label{Comma 2-squares}
	Let $u: A \rightarrow B$ be a functor between small categories and $b$ an object of $B$. The category $A/b$ has objects the pairs $(a,s)$, with $a \in \mathrm{Ob}(A)$ and $s: u(a) \rightarrow b$ an arrow of $B$, and arrows $f: (a',s') \rightarrow (a,s)$ the arrows $f: a' \rightarrow a$ of $A$ such that $s\,u(f) = s'$. The projection $j_{A,b}: A/b \rightarrow A$, $(a,s) \mapsto a$, and the natural transformation $uj_{A,b} \Rightarrow b\,p_{A/b}$ given by $s$ at $(a,s)$, form the usual \emph{comma $2$-square}
	\[
	\xymatrix{
		A/b \ar[rr]^{j_{A,b}} \ar[d]_{p_{A/b}} & & A \ar[d]^{u} \\
		e \ar[rr]_{b} \ar@{}[urr]|{\Downarrow} & & B.
	}
	\]
	Dually, $b/A =_{df} (A^{o}/b)^{o}$ gives a comma $2$-square
	\[
	\xymatrix{
		b/A \ar[d]_{j_{b,A}} \ar[rr]^{p_{b/A}} & & e \ar[d]^{b} \\
		A \ar[rr]_{u} \ar@{}[urr]|{\Downarrow} & & B.
	}
	\]
\end{aforisma}

\begin{definition}\label{Derivator}
	A categorical prederivator $\mathbb{D}$ is called a \emph{categorical derivator} when it satisfies the following conditions.

	(Der 1) (\emph{Normalization}). For any small family $(A_{i})_{i \in I}$ of small categories, the universal functor
	$$ \mathbb{D}(\textstyle\coprod_{i \in I} A_{i}) \longrightarrow \prod_{i \in I}\mathbb{D}(A_{i}), $$
	induced by the inverse images of the canonical inclusions $A_{j} \rightarrow \coprod_{i}A_{i}$, is an equivalence of categories.

	(Der 2) (\emph{Conservativeness}). For any small category $A$, the family of inverse images $a^{\ast}: \mathbb{D}(A) \rightarrow \mathbb{D}(e)$, $a \in \mathrm{Ob}(A)$, reflects the isomorphisms.

	(Der 3g) (\emph{Existence of right direct images}). For any functor $u: A \rightarrow B$ between small categories, $u^{\ast}: \mathbb{D}(B) \rightarrow \mathbb{D}(A)$ admits a right adjoint $u_{\ast}$.

	(Der 3d) (\emph{Existence of left direct images}). For any functor $u: A \rightarrow B$, $u^{\ast}$ admits a left adjoint $u_{!}$.

	(Der 4g) (\emph{Left exactness}). For any functor $u: A \rightarrow B$ and any object $b$ of $B$, the comma $2$-square
	\[
	\xymatrix{
		A/b \ar[rr]^{j_{A,b}} \ar[d]_{p_{A/b}} & & A \ar[d]^{u} \\
		e \ar[rr]_{b} \ar@{}[urr]|{\Downarrow} & & B
	}
	\]
	is $\mathbb{D}$-exact, i.e., the exchange transformation $b^{\ast}u_{\ast} \Rightarrow (p_{A/b})_{\ast}(j_{A,b})^{\ast}$ is an isomorphism.

	(Der 4d) (\emph{Right exactness}). For any functor $u: A \rightarrow B$ and any object $b$ of $B$, the comma $2$-square
	\[
	\xymatrix{
		b/A \ar[d]_{j_{b,A}} \ar[rr]^{p_{b/A}} & & e \ar[d]^{b} \\
		A \ar[rr]_{u} \ar@{}[urr]|{\Downarrow} & & B
	}
	\]
	is $\mathbb{D}$-co-exact, i.e., the co-exchange transformation $(p_{b/A})_{!}(j_{b,A})^{\ast} \Rightarrow b^{\ast}u_{!}$ is an isomorphism.
\end{definition}

\begin{terminology}\label{Terminology derivators}
	A categorical prederivator is called \emph{normal} when it satisfies (Der 1), \emph{conservative} when it satisfies (Der 2), and a \emph{semi-derivator} when it is normal and conservative. It is called \emph{complete} when it satisfies (Der 3g) and (Der 4g), \emph{co-complete} when it satisfies (Der 3d) and (Der 4d), and \emph{bi-complete} when it is both. A categorical prederivator is called a \emph{weak left} (resp. \emph{weak right}) \emph{derivator} when it is a complete (resp. co-complete) semi-derivator, and a \emph{derivator} when it satisfies all the axioms. These axioms are clearly invariant under equivalence of prederivators.
\end{terminology}

\begin{remark}\label{Remark Der 1}
	The axiom (Der 1) is usually restricted to \emph{finite} families. The version above is satisfied by practically all the examples of interest, notably by the derivators of model categories, and it is the one that fits in the topological context of the next sections, where sums of topoi are not restricted to finite ones.
\end{remark}

\begin{aforisma}\label{Dual prederivator}
	Every categorical prederivator $\mathbb{D}$ has a \emph{dual} $\mathbb{D}^{o}$: $\mathbb{D}^{o}(A) =_{df} \mathbb{D}(A^{o})^{o}$, with $u^{\ast} =_{df} ((u^{o})^{\ast})^{o}$ and similarly for natural transformations. One has $(\mathbb{D}^{o})^{o} = \mathbb{D}$, and $\mathbb{D}$ is a weak left derivator precisely when $\mathbb{D}^{o}$ is a weak right derivator. In particular, $\mathbb{D}$ is a derivator precisely when $\mathbb{D}$ and $\mathbb{D}^{o}$ are weak left derivators. The $2$-category of categorical prederivators is $\mathrm{Pr}(\mathrm{Cat})$, and I denote by $\mathrm{Der}$ its full sub-$2$-category of derivators.
\end{aforisma}

\begin{example}\label{Presheaf derivator}
	(\emph{Derivator of presheaves}). The categorical prederivator $\mathbb{P}$ defined by $\mathbb{P}(A) =_{df} \widehat{A} = \underline{\mathrm{Hom}}(A^{o},P)$, with the inverse image $u^{\ast}$ the restriction along $u^{o}$, is a derivator: $u_{\ast}$ and $u_{!}$ are the right and left Kan extensions, and the exactness of the comma squares is the pointwise computation of Kan extensions. Since $u^{\ast}$ is the inverse image of the geometric morphism $\widehat{u}: \widehat{A} \rightarrow \widehat{B}$, the inverse and direct cohomological images of $u$ relative to $\mathbb{P}$ are precisely the inverse and direct images of $\widehat{u}$:
	$$ u^{\ast} = (\widehat{u})^{\ast}, \qquad u_{\ast} = (\widehat{u})_{\ast}. $$
	This derivator is the shadow, over $\mathrm{Cat}$, of the topos-theoretic structure.
\end{example}

\begin{example}\label{Derivator of a model category}
	(\emph{Derivators of model categories}). Let $(M,W,\mathrm{Fib},\mathrm{Cof})$ be a model category with small limits and small colimits, and, for a small category $A$, let $\mathbb{D}_{M}(A) =_{df} W_{A}^{-1}\underline{\mathrm{Hom}}(A^{o},M)$ be the localization of the category of $M$-valued presheaves at the levelwise weak equivalences. Then $\mathbb{D}_{M}$ is a derivator, with $u^{\ast}$ induced by the restriction along $u^{o}$ and $u_{\ast}$, $u_{!}$ the right and left derived functors of the right and left Kan extensions. This is the main theorem of \cite{C1} (Th\'eor\`eme 6.11 and its dual: when $M$ has small limits, $\mathbb{D}_{M}$ is a weak left derivator, and, dually, when $M$ has small colimits, it is a weak right derivator; see also \cite{Malts}, \cite{Groth}). The proof is not reproduced here; see Theorem~\ref{Every closed model category yields a derivator} and Section~\ref{Model categories section}.
\end{example}

\section{Morita-invariance of derivators}\label{Morita}

This section proves Grothendieck's first remark: derivators ``see'' the Karoubi envelope of a small category, and nothing more. Two small categories have equivalent categories of diagrams with values in every derivator precisely when they have equivalent presheaf topoi. The proof goes through two characterizations, which are of independent interest and which will guide the choice of the axioms of Section~\ref{Axioms of weak left top derivators}: a functor $u$ is fully faithful if, and only if, $u_{\ast}$ is fully faithful for every derivator, if, and only if, $\widehat{u}$ is a geometric immersion (Proposition~\ref{Der char geom imm}); and $u$ is surjective up to retracts if, and only if, $u^{\ast}$ is conservative for every conservative prederivator, if, and only if, $\widehat{u}$ is a geometric surjection (Proposition~\ref{Der char geom surj}). In the notation of (\ref{Classes K and L}) below, the second statement says that \emph{the class of functors $u$ such that $u^{\ast}$ is conservative for every derivator is the class of functors such that $\widehat{u}$ is a geometric surjection}. This is a strong statement: conservativity along a functor, for all derivators at once, is a geometric property of the induced morphism of topoi. It is the reason why geometric surjections, and not only the objects of a category, will have to be taken into account when extending derivators to topoi. Throughout this section, $\mathbb{D}$ is a categorical prederivator.

\subsubsection*{Two lemmas on adjunctions}

\begin{lemma}\label{Adj criterion equivalence}
	Let $F: C \rightarrow C'$ and $G: C' \rightarrow C$ be functors such that $F \dashv G$, $G$ is fully faithful, and $F$ reflects the isomorphisms. Then $F$ and $G$ are equivalences of categories, quasi-inverse one to another.
\end{lemma}

\begin{proof}
	Let $\eta: 1_{C} \Rightarrow GF$ and $\varepsilon: FG \Rightarrow 1_{C'}$ be the unit and the co-unit. Since $G$ is fully faithful, $\varepsilon$ is an isomorphism. Since $F$ reflects the isomorphisms, it suffices to show that $F \star \eta: F \Rightarrow FGF$ is an isomorphism. Now $\varepsilon \star F: FGF \Rightarrow F$ is an isomorphism, and the triangular identity
	\[
	\xymatrix{
		FGF \ar@{=>}[rr]^{\varepsilon\star F} & & F \\
		F \ar@{=>}[u]^{F\star\eta} \ar@{=>}[urr]_{1_{F}} & &
	}
	\]
	shows that $F\star\eta$ is its inverse.
\end{proof}

\begin{corollary}\label{Char equiv topoi}
	A geometric morphism of topoi is an equivalence if, and only if, it is both a geometric immersion and a geometric surjection. \qed
\end{corollary}

\begin{lemma}\label{Isomorphisms are closed under retracts}
	In a category, consider a commutative diagram
	\[
	\xymatrix{
		x \ar[d]_{f} \ar[r]^{p} & x' \ar[d]^{f'} \ar[r]^{i} & x \ar[d]^{f} \\
		y \ar[r]_{q} & y' \ar[r]_{j} & y
	}
	\]
	with $ip = 1_{x}$ and $jq = 1_{y}$. If $f'$ is an isomorphism, then so is $f$.
\end{lemma}

\begin{proof}
	Let $g'$ be the inverse of $f'$ and $g =_{df} ig'q: y \rightarrow x$. Then $gf = ig'qf = ig'f'p = ip = 1_{x}$ and $fg = fig'q = jf'g'q = jq = 1_{y}$.
\end{proof}

\subsubsection*{Fully faithful functors and geometric immersions}

\begin{lemma}\label{Lemma ff}
	Let $\mathbb{D}$ be a categorical prederivator satisfying (Der 3g) and (Der 4g), and let $u: A \rightarrow B$ be a fully faithful functor between small categories. For every object $a$ of $A$, the natural transformation
	$$ u(a)^{\ast}u_{\ast} \Longrightarrow a^{\ast}, $$
	composite of $\mathsf{c}_{a,u}\star u_{\ast}: u(a)^{\ast}u_{\ast} \Rightarrow a^{\ast}u^{\ast}u_{\ast}$ and $a^{\ast}\star\varepsilon: a^{\ast}u^{\ast}u_{\ast} \Rightarrow a^{\ast}$, where $\varepsilon: u^{\ast}u_{\ast} \Rightarrow 1$ is the co-unit, is an isomorphism.
\end{lemma}

\begin{proof}
	Since $u$ is fully faithful, the functor $q_{a}: A/a \rightarrow A/u(a)$, $(a',s) \mapsto (a',u(s))$, is an isomorphism of categories, with $j_{A,a} = j_{A,u(a)}q_{a}$. The object $(a,1_{u(a)}) = q_{a}(a,1_{a})$ is terminal in $A/u(a)$, so the functor $(a,1_{u(a)}): e \rightarrow A/u(a)$ is right adjoint to $p_{A/u(a)}$ and, by (\ref{Adj propo direct images}), $(p_{A/u(a)})_{\ast} \cong (a,1_{u(a)})^{\ast}$. On the other hand, (Der 4g) for the comma square of $u$ at $u(a)$ gives $u(a)^{\ast}u_{\ast} \cong (p_{A/u(a)})_{\ast}(j_{A,u(a)})^{\ast}$. Composing, we get canonical isomorphisms
	\begin{align*}
		u(a)^{\ast}u_{\ast} & \cong (p_{A/u(a)})_{\ast}(j_{A,u(a)})^{\ast} \cong (a,1_{u(a)})^{\ast}(j_{A,u(a)})^{\ast} \cong (a,1_{a})^{\ast}q_{a}^{\ast}(j_{A,u(a)})^{\ast} \\
		& \cong (a,1_{a})^{\ast}(j_{A,a})^{\ast} \cong a^{\ast},
	\end{align*}
	using $a = j_{A,a}(a,1_{a})$ at the end. A direct inspection of the exchange transformation, which is built from the co-unit $\varepsilon$, shows that this composite isomorphism is the natural transformation of the statement.
\end{proof}

\begin{proposition}\label{Der char geom imm}
	For a functor $u: A \rightarrow B$ between small categories, the following conditions are equivalent:
	\begin{enumerate}
		\item $u$ is fully faithful;
		\item $\widehat{u}: \widehat{A} \rightarrow \widehat{B}$ is a geometric immersion;
		\item for every categorical prederivator $\mathbb{D}$ satisfying (Der 2), (Der 3g) and (Der 4g), the functor $u_{\ast}: \mathbb{D}(A) \rightarrow \mathbb{D}(B)$ is fully faithful.
	\end{enumerate}
\end{proposition}

\begin{proof}
	(1) $\Rightarrow$ (3): By (\ref{Lemma ff}), $a^{\ast}(\varepsilon_{F})$ is an isomorphism for every $a$ and every $F$, up to the isomorphisms $u(a)^{\ast}u_{\ast} \cong a^{\ast}$ and $a^{\ast}u^{\ast} \cong u(a)^{\ast}$; by (Der 2), $\varepsilon: u^{\ast}u_{\ast} \Rightarrow 1$ is an isomorphism, which means that $u_{\ast}$ is fully faithful (see also \cite{Groth}, Prop.~1.30). (3) $\Rightarrow$ (2): apply (3) to the presheaf derivator $\mathbb{P}$ of (\ref{Presheaf derivator}), for which $u_{\ast}$ is the direct image of $\widehat{u}$. (2) $\Rightarrow$ (1): see \cite{SGL} (Ch.~VII, pp.~377--378).
\end{proof}

\begin{corollary}\label{u fully faithful --> u* localization}
	Let $\mathbb{D}$ be a conservative, complete categorical prederivator. For every functor $u: A \rightarrow B$ such that $\widehat{u}$ is a geometric immersion, the functor $u^{\ast}: \mathbb{D}(B) \rightarrow \mathbb{D}(A)$ is a localization in the sense of (\ref{Localization functors}). \qed
\end{corollary}

\subsubsection*{Surjective functors and geometric surjections}

\begin{definition}\label{Surj up to retract}
	A functor $u: A \rightarrow B$ is \emph{surjective up to retracts} when, for every object $b$ of $B$, there are an object $a$ of $A$ and arrows $r: u(a) \rightarrow b$, $i: b \rightarrow u(a)$ of $B$ with $ri = 1_{b}$.
\end{definition}

\begin{proposition}\label{Der char geom surj}
	For a functor $u: A \rightarrow B$ between small categories, the following conditions are equivalent:
	\begin{enumerate}
		\item $u$ is surjective up to retracts;
		\item $\widehat{u}: \widehat{A} \rightarrow \widehat{B}$ is a geometric surjection;
		\item for every conservative categorical prederivator $\mathbb{D}$, the functor $u^{\ast}: \mathbb{D}(B) \rightarrow \mathbb{D}(A)$ reflects the isomorphisms.
	\end{enumerate}
	
\end{proposition}

\begin{proof}
	(1) $\Rightarrow$ (3): Let $f: F \rightarrow G$ be an arrow of $\mathbb{D}(B)$ such that $u^{\ast}(f)$ is an isomorphism. By (Der 2) it suffices to prove that $b^{\ast}(f)$ is an isomorphism for every object $b$ of $B$. Choose $a$, $r$, $i$ as in (\ref{Surj up to retract}). The arrows $r$ and $i$ are natural transformations $r: u(a) \Rightarrow b$ and $i: b \Rightarrow u(a)$ between functors $e \rightarrow B$, so that the prederivator gives natural transformations $r^{\ast}: b^{\ast} \Rightarrow u(a)^{\ast}$ and $i^{\ast}: u(a)^{\ast} \Rightarrow b^{\ast}$, with $i^{\ast}r^{\ast} = (ri)^{\ast} = 1_{b^{\ast}}$ by (PD2). Moreover $u(a)^{\ast}(f) \cong a^{\ast}u^{\ast}(f)$ is an isomorphism. By the naturality of $r^{\ast}$ and $i^{\ast}$, we get a commutative diagram
	\[
	\xymatrix{
		b^{\ast}F \ar[rr]^{r^{\ast}_{F}} \ar[d]_{b^{\ast}(f)} & & u(a)^{\ast}F \ar[rr]^{i^{\ast}_{F}} \ar[d]^{u(a)^{\ast}(f)} & & b^{\ast}F \ar[d]^{b^{\ast}(f)} \\
		b^{\ast}G \ar[rr]_{r^{\ast}_{G}} & & u(a)^{\ast}G \ar[rr]_{i^{\ast}_{G}} & & b^{\ast}G
	}
	\]
	with $i^{\ast}_{F}r^{\ast}_{F} = 1$, $i^{\ast}_{G}r^{\ast}_{G} = 1$ and $u(a)^{\ast}(f)$ an isomorphism. By (\ref{Isomorphisms are closed under retracts}), $b^{\ast}(f)$ is an isomorphism. (3) $\Rightarrow$ (2): apply (3) to $\mathbb{P}$. (2) $\Rightarrow$ (1): see \cite{Elephant} (A4.2.7 (b)).
\end{proof}

\begin{remark}\label{Remark K surj}
	In the notation of (\ref{Classes K and L}) below: \emph{a functor $u$ is such that $u^{\ast}$ is conservative for every conservative prederivator if, and only if, $\widehat{u}$ is a geometric surjection.} Thus the class of functors along which all the derivators are conservative is detected by the topos-theoretic class $\mathcal{K}_{\mathrm{geo}}$, and not only by the evaluations at the objects; this is the origin of the \emph{geometric} conservativity condition of Section~\ref{Axioms of weak left top derivators}.
\end{remark}

\begin{corollary}\label{Equiv (Der 2)}
	For a normal categorical prederivator $\mathbb{D}$, the following conditions are equivalent:
	\begin{enumerate}
		\item $\mathbb{D}$ satisfies (Der 2);
		\item for every functor $u: A \rightarrow B$ surjective up to retracts (equivalently, such that $\widehat{u}$ is a geometric surjection), $u^{\ast}$ reflects the isomorphisms;
		\item for every family of functors $(u_{i}: A_{i} \rightarrow B)_{i \in I}$ such that $\coprod_{i}A_{i} \rightarrow B$ is surjective up to retracts, the family $(u_{i}^{\ast})_{i}$ reflects the isomorphisms.
	\end{enumerate}
\end{corollary}

\begin{proof}
	(1) $\Rightarrow$ (2) is (\ref{Der char geom surj}); (3) $\Rightarrow$ (1) is clear, applying (3) to the family $a: e \rightarrow A$, $a \in \mathrm{Ob}(A)$. For (2) $\Rightarrow$ (3), let $p: \coprod_{i}A_{i} \rightarrow B$ be the universal functor: $p^{\ast}$ is conservative by (2), and the functor $\mathbb{D}(\coprod_{i}A_{i}) \rightarrow \prod_{i}\mathbb{D}(A_{i})$ is an equivalence by (Der 1); their composite is isomorphic to $F \mapsto (u_{i}^{\ast}F)_{i}$, which is therefore conservative. \end{proof}

\subsubsection*{Morita-equivalences of small categories}

\begin{definition}\label{Karoubi equivalence, Morita-equivalence}
	A functor $u: A \rightarrow B$ between small categories is called a \emph{Karoubi-equivalence} when $\widehat{u}: \widehat{A} \rightarrow \widehat{B}$ is an equivalence of topoi. Two small categories $A$ and $B$ are called \emph{Morita-equivalent} when $\widehat{A} \simeq \widehat{B}$.
\end{definition}

\begin{proposition}\label{Karoubi-equiv via derivators}
	A functor $u: A \rightarrow B$ between small categories is a Karoubi-equivalence if, and only if, $u^{\ast}: \mathbb{D}(B) \rightarrow \mathbb{D}(A)$ is an equivalence of categories for every categorical derivator $\mathbb{D}$.
\end{proposition}

\begin{proof}
	If all the $u^{\ast}$ are equivalences, this holds in particular for $\mathbb{P}$, i.e., $\widehat{u}$ is an equivalence of topoi. Conversely, let $\widehat{u}$ be an equivalence of topoi; by (\ref{Char equiv topoi}) it is a geometric immersion and a geometric surjection. By (\ref{Der char geom imm}), $u_{\ast}: \mathbb{D}(A) \rightarrow \mathbb{D}(B)$ is fully faithful; by (\ref{Der char geom surj}), $u^{\ast}$ reflects the isomorphisms; since $u^{\ast} \dashv u_{\ast}$, (\ref{Adj criterion equivalence}) shows that $u^{\ast}$ and $u_{\ast}$ are equivalences.
\end{proof}

\begin{construction}\label{Karoubi envelope}
	(\emph{Karoubi envelope}). For a small category $A$, its \emph{Karoubi envelope} $\bar{A}$ has as objects the pairs $(a,i)$, with $i: a \rightarrow a$ an idempotent arrow of $A$, and as arrows $f: (a,i) \rightarrow (a',i')$ the arrows $f: a \rightarrow a'$ of $A$ such that the square
	\[
	\xymatrix{
		a \ar[r]^{f} \ar[d]_{i} & a' \ar[d]^{i'} \\
		a \ar[r]_{f} & a'
	}
	\]
	commutes (so that $f = i'fi$), the identity of $(a,i)$ being $i$. The functor $\mathfrak{i}_{A}: A \rightarrow \bar{A}$, $a \mapsto (a,1_{a})$, is fully faithful and surjective up to retracts, and $\bar{A}$ is \emph{Karoubi-complete}: all its idempotents split. Moreover, for every Karoubi-complete category $C$, $-\circ\mathfrak{i}_{A}: \underline{\mathrm{Hom}}(\bar{A},C) \rightarrow \underline{\mathrm{Hom}}(A,C)$ is an equivalence; in particular, $A \mapsto \bar{A}$ is a $2$-functor.
\end{construction}

\begin{lemma}\label{Kar ext is a Kar-equiv}
	For every small category $A$, $\mathfrak{i}_{A}: A \rightarrow \bar{A}$ is a Karoubi-equivalence.
\end{lemma}

\begin{proof}
	$\mathfrak{i}_{A}$ is fully faithful and surjective up to retracts, so $\widehat{\mathfrak{i}_{A}}$ is a geometric immersion by (\ref{Der char geom imm}) and a geometric surjection by (\ref{Der char geom surj}); conclude by (\ref{Char equiv topoi}).
\end{proof}

\begin{theorem}\label{Morita-equiv via derivators}
	For two small categories $A$ and $B$, the following conditions are equivalent:
	\begin{enumerate}
		\item $A$ and $B$ are Morita-equivalent, i.e., $\widehat{A} \simeq \widehat{B}$;
		\item the Karoubi envelopes of $A$ and $B$ are equivalent: $\bar{A} \simeq \bar{B}$;
		\item $\mathbb{D}(A) \simeq \mathbb{D}(B)$ for every categorical derivator $\mathbb{D}$.
	\end{enumerate}
	In particular, a topos is categorical precisely when it is equivalent to $\widehat{A}$ for a Karoubi-complete small category $A$, and the latter is then unique up to equivalence.
\end{theorem}

\begin{proof}
	(1) $\Rightarrow$ (2): the Karoubi envelope $\bar{A}$ is equivalent to the full subcategory of $\widehat{A}$ spanned by the \emph{tiny} objects, i.e., those $X$ such that $\mathrm{Hom}(X,-)$ commutes with all small inductive limits (these are the retracts of representables), which is intrinsic to the topos; see \cite{HC3} (Theorem 6.5.11, p.~277). (2) $\Rightarrow$ (3): by (\ref{Kar ext is a Kar-equiv}) and (\ref{Karoubi-equiv via derivators}), the inverse images $(\mathfrak{i}_{A})^{\ast}: \mathbb{D}(\bar{A}) \rightarrow \mathbb{D}(A)$ and $(\mathfrak{i}_{B})^{\ast}: \mathbb{D}(\bar{B}) \rightarrow \mathbb{D}(B)$ are equivalences. If $v: \bar{A} \rightarrow \bar{B}$ is an equivalence of categories, then $v^{\ast}: \mathbb{D}(\bar{B}) \rightarrow \mathbb{D}(\bar{A})$ is an equivalence of categories (since $\mathbb{D}$ is a $2$-functor), and the composite $(\mathfrak{i}_{A})^{\ast}v^{\ast}q_{B}$, where $q_{B}$ is a quasi-inverse of $(\mathfrak{i}_{B})^{\ast}$, is an equivalence $\mathbb{D}(B) \rightarrow \mathbb{D}(A)$:
	\[
	\xymatrix{
		\mathbb{D}(A) & & \mathbb{D}(B) \\
		\mathbb{D}(\bar{A}) \ar[u]^{(\mathfrak{i}_{A})^{\ast}} & & \mathbb{D}(\bar{B}) \ar[u]_{(\mathfrak{i}_{B})^{\ast}} \ar[ll]^{v^{\ast}}
	}
	\]
	(3) $\Rightarrow$ (1): apply (3) to $\mathbb{P}$.
	
\end{proof}

\section{Topological prederivators}\label{Topological prederivators}

From now on, $\mathscr{S}$ denotes a domain (\ref{Notation S}). The \emph{topological} prederivators are the prederivators of domain $\mathscr{S}$; their categorical restriction is the categorical prederivator obtained by evaluating at the categorical topoi. The aim of this section is to show that, without further conditions, a categorical derivator may admit several non-equivalent topological extensions.

\begin{definition}\label{Topological prederivator}
	A \emph{topological prederivator} is a prederivator of domain $\mathscr{S}$, i.e., a $2$-functor
	$$ \mathbf{D}: \mathscr{S}^{o} \longrightarrow \mathrm{CAT}, $$
   where $\mathscr{S}$ is a domain (\ref{Notation S}).

\end{definition}

For an $\mathscr{S}$-topos $X$, the objects of $\mathbf{D}(X)$ are called $\mathbf{D}$-\emph{coefficients} of $X$, and the objects of $\mathbf{D}(P)$ are called the \emph{fundamental coefficients}. The functor $\varphi^{\ast}: \mathbf{D}(Y) \rightarrow \mathbf{D}(X)$ associated to a geometric morphism $\varphi$ is its \emph{inverse image} with respect to $\mathbf{D}$.

\begin{notation}\label{Sheaf-like notations for top preder}
	For a topological prederivator $\mathbf{D}$, I adopt the following suggestive notations.
	\begin{enumerate}
		\item For a topos $X$ of $\mathscr{S}$, an object $U$ of $X$ such that $X_{/U}$ lies in $\mathscr{S}$, and a coefficient $F$ (resp. a morphism $f$) of $\mathbf{D}(X)$, I write $F|_{U} =_{df} (j_{X,U})^{\ast}F$ (resp. $f|_{U} =_{df} (j_{X,U})^{\ast}(f)$) in $\mathbf{D}(X_{/U})$.
		\item For a fundamental coefficient $K$ (resp. morphism $f$) of $\mathbf{D}(P)$, I write $K_{X} =_{df} (p_{X})^{\ast}K$ (resp. $f_{X} =_{df} (p_{X})^{\ast}(f)$) in $\mathbf{D}(X)$, where $p_{X}: X \rightarrow P$ is the unique geometric morphism to the point topos.
		\item For a point $\xi$ of $X$ and a coefficient $F$ (resp. morphism $f$) of $\mathbf{D}(X)$, I write $F_{\xi} =_{df} \xi^{\ast}F$ (resp. $f_{\xi} =_{df} \xi^{\ast}(f)$), in $\mathbf{D}(P)$.
	\end{enumerate}
\end{notation}

\begin{aforisma}\label{Categorical restrictions}
	By (\ref{Notation S}), every categorical topos belongs to $\mathscr{S}$, and there is an evident $2$-functor
	$$ \widehat{?}: \mathrm{Cat} \longrightarrow \mathscr{S}, \qquad A \mapsto \widehat{A}, \quad u \mapsto \widehat{u}, \quad \alpha \mapsto \widehat{\alpha}. $$
	The \emph{categorical restriction} of a topological prederivator $\mathbf{D}$ is the categorical prederivator
	$$ \mathbf{D}_{\mathrm{Cat}} =_{df} \mathbf{D}\circ\widehat{?}: \mathrm{Cat}^{o} \longrightarrow \mathrm{CAT}: $$
	$\mathbf{D}_{\mathrm{Cat}}(A) = \mathbf{D}(\widehat{A})$, with the inverse images $u^{\ast} = (\widehat{u})^{\ast}$ and $\alpha^{\ast} = (\widehat{\alpha})^{\ast}$.
\end{aforisma}

By the Morita-invariance of Section~\ref{Morita}, derivators depend only on the presheaf topoi, up to equivalence. It is therefore natural to regard them as inherently geometric objects, and to try to extend their domain from small categories to topoi.

\begin{definition}\label{Topological extensions}
	Let $\mathbb{D}$ be a categorical prederivator.
	\begin{enumerate}
		\item A \emph{topological extension} of $\mathbb{D}$ is a topological prederivator $\mathbf{D}$ whose categorical restriction is equivalent to $\mathbb{D}$: $\mathbf{D}_{\mathrm{Cat}} \simeq \mathbb{D}$ in $\mathrm{Pr}(\mathrm{Cat})$. It is called \emph{strict} when $\mathbf{D}_{\mathrm{Cat}} = \mathbb{D}$.
		\item $\mathbb{D}$ is called \emph{(strictly) extended} when it admits at least one (strict) topological extension, and \emph{uniquely (strictly) extended} when, moreover, any two (strict) topological extensions are canonically equivalent (equal).
	\end{enumerate}
\end{definition}

The expected statement would be that every categorical derivator is uniquely extended. I show now that, without suitable conditions on the extensions, the uniqueness part of this statement is false, even for the most elementary derivator.

\begin{example}\label{Tautological topological prederivator}
	(\emph{The tautological prederivator}). The \emph{tautological} topological prederivator $\mathbf{O}: \mathscr{S}^{o} \rightarrow \mathrm{CAT}$ is defined by $\mathbf{O}(X) = X$, $\varphi^{\ast}$ = the inverse image component of $\varphi$, and, for a geometric natural transformation $\alpha: \varphi \Rightarrow \psi$, $\mathbf{O}(\alpha) = \alpha^{\ast}: \psi^{\ast} \Rightarrow \varphi^{\ast}$ itself (strictly: $\mathbf{O}$ is the inclusion $\mathscr{S} \subset \mathrm{Top}$ followed by the forgetful $2$-functor $\mathrm{Top}^{o} \rightarrow \mathrm{CAT}$, $X \mapsto X$, $\varphi \mapsto \varphi^{\ast}$). Its categorical restriction is the derivator $\mathbb{P}$ of presheaves of (\ref{Presheaf derivator}): $\mathbf{O}_{\mathrm{Cat}} = \mathbb{P}$.
\end{example}

\begin{example}\label{D omega for D filt colim}
	Recall from (\ref{Johnstone generating points}) that, for every topos $X$, the category $\mathrm{Point}^{\vee}(X) = \mathrm{Homtop}(P,X)^{o}$ is accessible and admits filtered inductive limits. Every geometric morphism $\varphi: X \rightarrow Y$ induces a functor
	$$ \mathrm{Point}^{\vee}(\varphi): \mathrm{Point}^{\vee}(X) \longrightarrow \mathrm{Point}^{\vee}(Y), \qquad \xi \mapsto \varphi\xi, \quad \alpha \mapsto \varphi\star\alpha, $$
	commuting with filtered inductive limits; this is strictly functorial in $\varphi$ and, for a geometric natural transformation $\alpha: \varphi \Rightarrow \psi$, whiskering gives a natural transformation $\mathrm{Point}^{\vee}(\alpha): \mathrm{Point}^{\vee}(\psi) \Rightarrow \mathrm{Point}^{\vee}(\varphi)$ (the sense is reversed because the categories of points are dualized). Let $D$ be a locally small category admitting filtered inductive limits. The \emph{strict} topological prederivator $\mathbf{A}_{D}$ is defined by
	$$ \mathbf{A}_{D}(X) =_{df} \underline{\mathrm{Hom}}_{\omega}(\mathrm{Point}^{\vee}(X),D), $$
	the category of the functors commuting with filtered inductive limits (it is locally small, since $\mathrm{Point}^{\vee}(X)$ is accessible), with $\varphi^{\ast}(F) = F\circ\mathrm{Point}^{\vee}(\varphi)$ and $\alpha^{\ast}$ = whiskering on the right by $\mathrm{Point}^{\vee}(\alpha)$.
\end{example}

\begin{proposition}\label{Counter-example for general uniqueness}
	$\mathbf{O}$ and $\mathbf{A}_{P}$ are topological extensions of the derivator $\mathbb{P}$ of presheaves, which are not equivalent.
\end{proposition}

\begin{proof}
	We have $\mathbf{O}_{\mathrm{Cat}} = \mathbb{P}$. On the other hand, for a small category $I$, $\mathrm{Point}^{\vee}(\widehat{I}) \simeq \mathrm{Ind}(I^{o})$ (the points of $\widehat{I}$ are the flat functors, see (\ref{Flat functors})), and, by the universal property of $\mathrm{Ind}$, we have the following chain of canonical equivalences:
	\begin{align*}
		\mathbf{A}_{P}(\widehat{I}) & = \underline{\mathrm{Hom}}_{\omega}(\mathrm{Point}^{\vee}(\widehat{I}),P) && \text{(definition)} \\
		& \simeq \underline{\mathrm{Hom}}_{\omega}(\mathrm{Ind}(I^{o}),P) && \text{(points of presheaf topoi)} \\
		& \simeq \underline{\mathrm{Hom}}(I^{o},P) && \text{(universal property of $\mathrm{Ind}$)} \\
		& = \widehat{I} = \mathbf{O}(\widehat{I}).
	\end{align*}
	These equivalences are natural in $I$, and they give an equivalence $(\mathbf{A}_{P})_{\mathrm{Cat}} \simeq \mathbf{O}_{\mathrm{Cat}} = \mathbb{P}$. Now, $\mathbf{O}$ and $\mathbf{A}_{P}$ are not equivalent on any domain $\mathscr{S}$ containing the topos of sheaves on the Euclidean line, e.g. $\mathrm{Top}_{\mathrm{p}}$ (on $\mathrm{Top}_{\mathrm{cat}}$ such a statement is false for the local extensions, by (\ref{Uniqueness of top der ext})). Indeed, let $X = \mathrm{Sh}(E)$ be the topos of sheaves on a Hausdorff space $E$, e.g., the Euclidean line. The points of $X$ are the points of $E$, and the specialization order being trivial, $\mathrm{Point}^{\vee}(X)$ is the underlying set of $E$ viewed as a discrete category, so that
	$$ \mathbf{A}_{P}(X) = \underline{\mathrm{Hom}}_{\omega}(E,P) = P^{E} $$
	is a discrete topos, i.e., the topos of the families of sets indexed by $E$, which is Boolean, while $\mathbf{O}(X) = \mathrm{Sh}(E)$ is not Boolean as soon as $E$ has a non-trivial open subset which is not closed. Hence $\mathbf{A}_{P}(X) \not\simeq \mathbf{O}(X)$, and $\mathbf{A}_{P}$, $\mathbf{O}$ are two non-equivalent topological extensions of $\mathbb{P}$. \end{proof}

\begin{remark}\label{Remark counterexample}
	Both $\mathbf{O}$ and $\mathbf{A}_{P}$ are extensions of the same categorical derivator, but they do not have the same properties: for $\mathbf{A}_{P}$ the stalk of a coefficient at a point $\xi$ is the value $F(\xi)$ and the points detect isomorphisms, but the functors $\varphi^{\ast}$ along geometric immersions are not localizations in general (see (\ref{Remark A_P})). The counterexample shows that the uniqueness part of the expected statement is reasonable only under suitable hypotheses on the extensions; the formulation of these hypotheses is the object of the next section, and their effect (uniqueness) is the object of Section~\ref{Uniqueness}.
\end{remark}

\section{The axioms of a topological derivator}\label{Axioms of weak left top derivators}

In this section $\mathscr{S}$ is a domain (\ref{Notation S}). I now try to guess the axioms of a topological derivator by reading those of a categorical derivator (\ref{Derivator}) through the presheaf topoi, and asking, for each of them, what survives and in which form. Three of them have a canonical transposition, and I only need to motivate them; the fourth, the conservativity axiom (Der~2), requires a choice, and I discuss it at length, because it is where the theory is decided.

\subsubsection*{Normalization}

(Der~1) says that $\mathbb{D}(\coprod_{i}A_{i})\simeq\prod_{i}\mathbb{D}(A_{i})$. Since $\widehat{\coprod_{i}A_{i}}\simeq\bigoplus_{i}\widehat{A_{i}}$ is the topological sum of (\ref{Geometric coverings and sums}), the topological transposition is clear: for every small family $(X_{i})_{i}$ of topoi of $\mathscr{S}$, the functor $\mathbf{D}(\bigoplus_{i}X_{i})\rightarrow\prod_{i}\mathbf{D}(X_{i})$ is an equivalence (Dertop~1). Nothing else is needed, and nothing less would be natural, since $\mathscr{S}$ is closed under sums.

\subsubsection*{Immersions are localizations}

The categorical derivators know about fully faithful functors: if $u: A\rightarrow B$ is fully faithful, then $u_{\ast}$ is fully faithful, hence $u^{\ast}$ is a localization (\ref{Der char geom imm}, \ref{u fully faithful --> u* localization}), and this holds for \emph{every} derivator. Moreover, $u$ is fully faithful precisely when $\widehat{u}$ is a geometric immersion, i.e., when $\widehat{u}_{\ast}$ is fully faithful. So the transposition is again canonical: for every geometric immersion $\varphi$, $\varphi^{\ast}$ is a localization. The reader should keep in mind the case that matters: for a standard site $(C,J)$, the canonical morphism $\tau_{J}:\mathrm{Sh}(C,J)\rightarrow\widehat{C}$ is a geometric immersion, so that \emph{$\mathbf{D}(\mathrm{Sh}(C,J))$ is the localization of $\mathbf{D}(\widehat{C})$ at the class of the arrows inverted by $\tau_{J}^{\ast}$}. This is the way the coefficients on a sheaf topos are computed from those on a presheaf topos, and this is what makes uniqueness possible (Section~\ref{Uniqueness}). Without this requirement, uniqueness fails (\ref{Counter-example for general uniqueness}).

\subsubsection*{Surjections: objects, points, and the Yoneda lemma}

(Der~2) says that the family of functors $a^{\ast}:\mathbb{D}(A)\rightarrow\mathbb{D}(e)$, $a\in\mathrm{Ob}(A)$, is conservative; Grothendieck calls $a^{\ast}(F)$ the \emph{value} of the diagram $F$ at $a$, and the axiom says that a morphism of diagrams is invertible when it is so at every value. What should this become for a topos $X$? The objects of $A$ are not canonical in $\widehat{A}$, but there are two canonical classes of morphisms which are tested: the \emph{points} of $X$, i.e., the geometric morphisms $P\rightarrow X$, and the \emph{geometric surjections} $E\rightarrow X$, which are the morphisms $\varphi$ such that $\varphi^{\ast}$ is conservative on the topoi themselves. Both are natural, and they give two candidate axioms:

\begin{itemize}
	\item[(pt)] a morphism of $\mathbf{D}(X)$ is invertible as soon as its stalks $\xi^{\ast}f$ are, at all the points $\xi$ of $X$;
	\item[(geo)] $\varphi^{\ast}$ is conservative for every geometric surjection $\varphi$.
\end{itemize}

By the Morita-invariance, (geo) is what categorical derivators satisfy, for the functors $u$ with $\widehat{u}$ a geometric surjection (\ref{Der char geom surj}): the transposition of (Der~2) \emph{along functors} is (geo) on presheaf topoi. But, and this is the point, (geo) and (pt) are \emph{not} what (Der~2) says, and they are too strong to be axioms. As I show in Section~\ref{Geometric section}, the topological extensions of the standard derivators satisfy (geo) only under a geometricity condition on the weak equivalences, which is not automatic, so that (geo) cannot be required; and (pt) is not what (Der~2) says either: the points of $\widehat{A}$ are the flat functors $A\rightarrow P$, and the objects of $A$ are only the \emph{representable} flat functors. The axiom must therefore single out, among the points, the ones that behave like the objects of a category. What distinguishes them?

Here is the Yoneda lemma. Let $A$ be a small category and $a$ an object of $A$, seen as a functor $a: e\rightarrow A$. The induced geometric morphism $a: P\rightarrow\widehat{A}$ is a point of $\widehat{A}$, whose inverse image is the evaluation $a^{\ast}F=F(a)$, and, by the Lemma of Yoneda,
$$ a^{\ast}F \;=\; F(a)\;\cong\;\mathrm{Hom}_{\widehat{A}}(\mathrm{h}_{A}(a),F), $$
naturally in $F$: \emph{the inverse image of the point $a$ is representable, by an object of the topos.} Conversely, if the inverse image of a point $\xi$, 
  $$ \xi^{\ast}: X \longrightarrow P $$
 is representable by an object $U$, then $\xi$ is the composite of the \'etale morphism $X_{/U}\rightarrow X$ with a point $\delta: P \rightarrow X_{/U}$ of the topos $X_{/U}$, and $\delta$ has a left adjoint in $\mathrm{Top}$, namely the structural morphism $\gamma: X_{/U}\rightarrow P$, with $\gamma\delta\cong 1_{P}$ (\ref{Focal points}): the point $P$ is a retract of the topos $X_{/U}$, and I say that \emph{$P$ is a focus in $X$}. This leads to the notion of \emph{focal morphism}, which generalizes that of focal point and is stable under sums, and which I now introduce. It is the notion on which the axiom of conservativity will be based.

\subsubsection*{Focal morphisms and categorical topoi}

\begin{definition}\label{Focal morphism}
	A geometric morphism $\xi: E \rightarrow X$ is called \emph{focal} when it factors, up to a geometric natural isomorphism, as
	$$ \xi \cong \pi\delta, \qquad E \overset{\delta}{\longrightarrow} X' \overset{\pi}{\longrightarrow} X, $$
	where $\pi$ is an \'etale morphism (\ref{Etale morphisms}), and $\delta$ is fully faithful and admits a left adjoint in $\mathrm{Top}$: there is a geometric morphism $\gamma: X' \rightarrow E$ such that $\gamma \dashv \delta$, i.e., $\gamma^{\ast} \dashv \delta^{\ast}$, and the co-unit $\gamma\delta \Rightarrow 1_{E}$ is invertible (equivalently, the unit $1 \Rightarrow \delta^{\ast}\gamma^{\ast}$ is invertible, equivalently $\gamma^{\ast}$ is fully faithful). A \emph{focal geometric surjection} is a focal morphism which is a geometric surjection, and a \emph{focal geometric covering} is a family of focal morphisms $\rho_{i}: E_{i} \rightarrow X$, $i \in I$, which is a geometric covering (\ref{Geometric coverings and sums}). A \emph{focal point} is a point $\xi: P \rightarrow X$ which is a focal morphism.
\end{definition}

\begin{remark}
	Every \'etale morphism is focal (take $\delta = 1$). A focal morphism is a composite of an \'etale morphism and of a ``retract'' $\delta$ of an \'etale morphism, whence the intuition: a focal morphism $E \rightarrow X$ is an inclusion of a ``focus'' $E$ into a virtual open set $X'$ of $X$, to which $X'$ retracts. For a point, this means that the point has a virtual open neighbourhood $X'$ onto which it is a retract in a precise sense, the point being then the ``focus'' of $X'$ (\ref{Focal points}). Whenever $\xi: E\rightarrow X$ is focal, I say that \emph{$E$ is a focus in $X$}.\footnote{The name is
		mine; I felt I needed a word that said “a point that is the focus of a neighbourhood”, and not
		“retract”, which is overloaded.}
		
\end{remark}

\begin{lemma}\label{Focal families}
	Let $\rho_{i}: E_{i} \rightarrow X$, $i \in I$, be a small family of focal morphisms, and $\rho: \bigoplus_{i \in I}E_{i} \rightarrow X$ the induced morphism, so that $\rho\sigma_{i} \cong \rho_{i}$ for every $i \in I$. Then $\rho$ is a focal morphism. In particular, $(\rho_{i})_{i \in I}$ is a focal geometric covering if, and only if, $\rho$ is a focal geometric surjection.
	
\end{lemma}

\begin{proof}
	Write $\rho_{i} \cong \pi_{i}\delta_{i}$ with $\pi_{i} = j_{_{X,U_{i}}}$ \'etale, $\delta_{i}: E_{i} \rightarrow X_{/U_{i}}$, $\gamma_{i} \dashv \delta_{i}$ and $\gamma_{i}\delta_{i} \cong 1$. Let $U = \coprod_{i \in I}U_{i}$. Since $X_{/\coprod_{i\in I}U_{i}} \simeq \prod_{i \in I}X_{/U_{i}}$, we have $X_{/U} \simeq \bigoplus_{i \in I}X_{/U_{i}}$, and, under this identification, $\pi = j_{_{X,U}}$ satisfies $\pi\tau_{i} \cong \pi_{i}$, where $\tau_{i}: X_{/U_{i}} \rightarrow X_{/U}$ is the canonical immersion. The topological sum is the $2$-coproduct, hence it is functorial in families of morphisms, preserves adjunctions and invertible $2$-cells: $\delta = \bigoplus_{i}\delta_{i}: \bigoplus_{i}E_{i} \rightarrow X_{/U}$ has the left adjoint $\gamma = \bigoplus_{i}\gamma_{i}$, with invertible co-unit, and $\delta\sigma_{i} \cong \tau_{i}\delta_{i}$. Therefore $\rho' = \pi\delta$ is focal, and $\rho'\sigma_{i} \cong \pi\tau_{i}\delta_{i} \cong \pi_{i}\delta_{i} \cong \rho_{i}$; by the universal property of the sum, $\rho' \cong \rho$. The last assertion follows from (\ref{Geometric coverings and sums}).
\end{proof}

\begin{lemma}\label{Focal points}
	Let $X$ be a topos and $\xi: P \rightarrow X$ a point. The following conditions are equivalent:
	\begin{enumerate}
		\item $\xi$ is focal;
		\item the inverse image $\xi^{\ast}$ is representable: there is an object $U$ of $X$ and a natural isomorphism $\xi^{\ast} \cong \mathrm{Hom}_{X}(U,-)$.
	\end{enumerate}
	Moreover, in that case $U$ is a \emph{tiny} object ($\mathrm{Hom}_{X}(U,-)$ commutes with inductive limits), and one can take $\pi = j_{_{X,U}}$ in (\ref{Focal morphism}).
\end{lemma}

\begin{proof}
	Recall that, for an object $U$ of $X$, the points of $X_{/U}$ above $\xi$ correspond to the elements $s \in \xi^{\ast}U$: the point $\xi_{s}$ of (\ref{Etale slices are pointful}) satisfies $j_{_{X,U}}\xi_{s} \cong \xi$, and $\xi_{s}^{\ast}(V,p)$ is the fibre of $\xi^{\ast}(p)$ over $s$. Recall also that $P$ is a terminal object of $\mathrm{Top}$, so that for every topos $T$ the unique geometric morphism $T \rightarrow P$ is the global sections one, with direct image $\Gamma = \mathrm{Hom}_{T}(1,-)$; in particular $\gamma\delta \cong 1_{P}$ for any $\delta: P \rightarrow T$ and $\gamma: T \rightarrow P$.

	(1)$\Rightarrow$(2). Let $\xi \cong \pi\delta$ with $\pi = j_{_{X,U}}$ and $\gamma \dashv \delta$; since $\delta$ is a point of $X_{/U}$ above $\xi$, it is isomorphic to $\xi_{s}$ for some $s \in \xi^{\ast}U$. From $\gamma^{\ast} \dashv \delta^{\ast}$ and $\gamma^{\ast} \dashv \gamma_{\ast} = \Gamma$ we get $\delta^{\ast} \cong \Gamma$. For $F$ in $X$, apply this to $\pi^{\ast}F = (F \times U,\mathrm{pr}_{2})$: on the one hand $\delta^{\ast}(F \times U,\mathrm{pr}_{2})$ is the fibre over $s$ of $\xi^{\ast}F \times \xi^{\ast}U \rightarrow \xi^{\ast}U$, which is $\xi^{\ast}F$; on the other hand $\Gamma(F \times U,\mathrm{pr}_{2})$ is the set of sections of $F \times U \rightarrow U$, i.e., $\mathrm{Hom}_{X}(U,F)$. Thus $\xi^{\ast}F \cong \mathrm{Hom}_{X}(U,F)$, naturally in $F$.

	(2)$\Rightarrow$(1). Let $U$ be as in (2). The element $s = 1_{U} \in \mathrm{Hom}_{X}(U,U) \cong \xi^{\ast}U$ defines the point $\delta = \xi_{s}$ of $X_{/U}$, with $\pi\delta \cong \xi$ for $\pi = j_{_{X,U}}$. For an object $(V,p)$ of $X_{/U}$, $\delta^{\ast}(V,p)$ is the fibre over $1_{U}$ of $\mathrm{Hom}_{X}(U,V) \rightarrow \mathrm{Hom}_{X}(U,U)$, which is $\mathrm{Hom}_{X_{/U}}((U,1_{U}),(V,p)) = \Gamma(V,p)$. Thus $\delta^{\ast} \cong \Gamma = \gamma_{\ast}$, where $\gamma: X_{/U} \rightarrow P$ is the structural morphism, and hence $\gamma^{\ast} \dashv \delta^{\ast}$, i.e., $\gamma \dashv \delta$; the co-unit $\gamma\delta \Rightarrow 1_{P}$ is invertible because $\gamma\delta \cong 1_{P}$. Hence $\xi$ is focal.

	Finally, $\mathrm{Hom}_{X}(U,-) \cong \xi^{\ast}$ commutes with inductive limits.
\end{proof}

\begin{example}\label{Ob(A) to A}
	Let $A$ be a small category and $a$ an object of $A$. By Yoneda, the evaluation point $a^{\ast}: \widehat{A} \rightarrow P$, $F \mapsto F(a)$, is $\mathrm{Hom}(\mathrm{h}_{A}(a),-)$, hence it is a \emph{focal point} of $\widehat{A}$, by (\ref{Focal points}). Let $\mathrm{Ob}(A)$ denote the discrete category on the objects of $A$, and $\iota_{A}: \widehat{\mathrm{Ob}(A)} = \bigoplus_{a \in \mathrm{Ob}(A)}P \rightarrow \widehat{A}$ the geometric morphism associated with the evident functor $\mathrm{Ob}(A) \rightarrow A$, so that $\iota_{A}^{\ast}F = (F(a))_{a}$. Then $\iota_{A}\sigma_{a} \cong a$ for every $a$, and $\iota_{A}$ is a \emph{focal geometric surjection} by (\ref{Focal families}), since the evaluations form a geometric covering of $\widehat{A}$ (\ref{Characterization pointful}). The morphism $\iota_{A}$, which is the sum of the evaluation points of $\widehat{A}$, is the topos-theoretic form of the functor $\mathrm{Ob}(A) \rightarrow A$ along which the derivators of Grothendieck are required to be conservative: this is the motivation of the notion of focal covering.
\end{example}

\begin{proposition}\label{Topcat}
	For a topos $X$, the following conditions are equivalent:
	\begin{enumerate}
		\item $X$ is categorical, i.e., equivalent to $\widehat{C}$ for some small category $C$;
		\item $X$ has a conservative set of focal points.
	\end{enumerate}
	Consequently, $\mathrm{Top}_{\mathrm{cat}}$ is the full sub-$2$-category of $\mathrm{Top}$ formed by the topoi having a conservative set of focal points.
\end{proposition}

\begin{proof}
	(1)$\Rightarrow$(2). The evaluation points of $\widehat{C}$ are focal by (\ref{Ob(A) to A}) and form a conservative set by (\ref{Characterization pointful}); the property is invariant under equivalence.

	(2)$\Rightarrow$(1). Let $K$ be a conservative set of focal points of $X$; for $\xi \in K$ choose, by (\ref{Focal points}), an object $U_{\xi}$ with $\xi^{\ast} \cong \mathrm{Hom}_{X}(U_{\xi},-)$, and let $T$ be the (small) full subcategory of $X$ spanned by the objects $U_{\xi}$. Consider
	$$ N: X \longrightarrow \widehat{T}, \qquad N(F)(t) = \mathrm{Hom}_{X}(t,F). $$
	Since the $U_{\xi}$ are tiny and inductive limits in $\widehat{T}$ are computed termwise, $N$ commutes with inductive limits. Moreover $N$ is conservative: $N(F)(U_{\xi}) \cong \xi^{\ast}F$, and $K$ is conservative. Let $L: \widehat{T} \rightarrow X$ be the left Kan extension of the inclusion $T \subset X$ along the Yoneda embedding, so that $L \dashv N$, with unit $\eta: 1 \Rightarrow NL$ and co-unit $\varepsilon: LN \Rightarrow 1$. Both $1$ and $NL$ commute with inductive limits, and $\eta_{\mathrm{h}_{t}}: \mathrm{h}_{t} \rightarrow NL(\mathrm{h}_{t}) = N(t) = \mathrm{h}_{t}$ is an isomorphism for every $t \in T$, because $T$ is full in $X$; since every presheaf on $T$ is an inductive limit of representables, $\eta$ is an isomorphism. By the triangle identity $N(\varepsilon_{F})\eta_{N(F)} = 1_{N(F)}$, the arrow $N(\varepsilon_{F})$ is invertible, hence so is $\varepsilon_{F}$ because $N$ is conservative. Therefore $L$ is an equivalence $\widehat{T} \simeq X$.
\end{proof}

\begin{remark}
	The proposition characterizes the categorical topoi \emph{intrinsically}, as objects of the $2$-category $\mathrm{Top}$: they are the topoi that are ``locally retractile'' in the sense of having enough focal points; no site, and no category $C$, is needed to state this. It is a variation on the classical characterization of the presheaf categories by a generating set of tiny objects (see \cite{Elephant}, Part~C), the only novelty being that conservativity of the family of tiny objects is enough. The pointful topoi that are not categorical, for instance $\mathrm{Sh}(\mathbb{R})$, have enough points, but, by the proposition, they do not have a conservative set of focal points.
\end{remark}

\subsubsection*{Direct images}

(Der~3g) asks for a right adjoint $u_{\ast}$ of $u^{\ast}$, for every functor $u$. Since the inverse image of a geometric morphism $\varphi$ is the topological counterpart of $u^{\ast}$, the transposition is evident (Dertop~3g): every $\varphi^{\ast}$ has a right adjoint $\varphi_{\ast}$. For the \emph{left} adjoint, (Der~3d), I follow Grothendieck's warning: the homological image $\varphi_{!}$ exists, when $\varphi$ is essential, but this is a draconian condition and I do not impose anything. This is why my topological derivators are \emph{weak left} ones. Note that, for a morphism which has a left adjoint $\ell$ in $\mathrm{Top}$, $\ell^{\ast}\dashv\varphi^{\ast}$ is automatic (\ref{Adj propo direct images}), so that the homological images of the flat functors will be available when needed (\ref{Lemma flat homological image}).

\subsubsection*{Exact squares}

(Der~4g) asks that the comma squares of $u: A\rightarrow B$ at an object $b$ be exact. A comma square $A/b\rightarrow A$ is the square of categories of elements of the presheaf $\mathrm{h}_{B}(b)$, and, on presheaf topoi, it is the square which relates $u$ and the \'etale morphism $\widehat{B}_{/\mathrm{h}_{B}(b)}\rightarrow\widehat{B}$: that is an \emph{\'etale square}, i.e., a $2$-cartesian square one of whose sides is \'etale (\ref{Etale squares}). An \'etale square makes sense for every topos, and it is the correct generalization (Dertop~4); that it is enough is the content of (\ref{Categorical restriction of top derivators}), which uses a theorem of Maltsiniotis: the exactness of the squares of categories of elements implies (Der~4g) as soon as (Der~2) and (Der~3g) hold.

\subsubsection*{Classes of morphisms}

It is convenient to have a language for the conservativity conditions that I have discussed. For a topological prederivator $\mathbf{D}$, let
\begin{aforisma}\label{Classes K and L}
	$\mathcal{K}(\mathbf{D})$ \emph{be the class of geometric morphisms $\varphi$ of $\mathscr{S}$ such that $\varphi^{\ast}$ is conservative, and $\mathcal{L}(\mathbf{D})$ the class of those such that $\varphi^{\ast}$ is a localization.}
\end{aforisma}
On the other side, there are classes of geometric morphisms which do not depend on $\mathbf{D}$: $\mathcal{K}_{\mathrm{geo}}$, the geometric surjections; $\mathcal{K}_{\mathrm{foc}}$, the focal surjections; $\mathcal{K}_{\mathrm{\acute et}}$, the \'etale surjections; and $\mathcal{K}_{\mathrm{pt}}$, the geometric morphisms which are surjective on points (\ref{Surjective on points}). They are related as follows (the last two inclusions are (\ref{Surjective on points}) and the definitions),
\[
\xymatrix@R=1.2pc@C=3pc{
	& \mathcal{K}_{\mathrm{foc}} \ar@{^{(}->}[dr] & \\
	\mathcal{K}_{\mathrm{\acute et}} \ar@{^{(}->}[ur] \ar@{^{(}->}[dr] & & \mathcal{K}_{\mathrm{geo}} \\
	& \mathcal{K}_{\mathrm{pt}} \ar@{^{(}->}[ur] &
}
\]
and I do not claim any other inclusion; in particular, $\iota_{A}:\mathrm{Ob}(A)^{\wedge}\rightarrow\widehat{A}$ belongs to $\mathcal{K}_{\mathrm{foc}}$ but not to $\mathcal{K}_{\mathrm{pt}}$ (\ref{Ob(A) not surjective on points}). The conditions of conservativity that I have considered are inclusions of such a class in $\mathcal{K}(\mathbf{D})$: (geo) is $\mathcal{K}_{\mathrm{geo}}\subset\mathcal{K}(\mathbf{D})$; the axiom of focal conservativity is $\mathcal{K}_{\mathrm{foc}}\subset\mathcal{K}(\mathbf{D})$; and the localization axiom for immersions is that every geometric immersion lies in $\mathcal{L}(\mathbf{D})$. The pointwise conservativity (pt) implies $\mathcal{K}_{\mathrm{pt}}\subset\mathcal{K}(\mathbf{D})$ (\ref{Surjective on points}).

\subsubsection*{Definition of weak left topological derivators}

I can now state the axioms together. The only departure from a naive transposition is, as announced, the conservativity part of (Dertop~2).

\begin{definition}\label{Weak left topological derivator}
	A topological prederivator $\mathbf{D}$ of domain $\mathscr{S}$ is called a \emph{weak left topological derivator} when it satisfies the following conditions.

	(Dertop 1) (\emph{Normalization}). For every small family $(X_{i})_{i \in I}$ of topoi of $\mathscr{S}$, the universal functor
	$$ \mathbf{D}(\textstyle\bigoplus_{i \in I}X_{i}) \longrightarrow \prod_{i \in I}\mathbf{D}(X_{i}), $$
	induced by the inverse images of the canonical geometric morphisms $\sigma_{j}: X_{j} \rightarrow \bigoplus_{i}X_{i}$, is an equivalence of categories.

	(Dertop 2) (\emph{Localization}). For any geometric immersion (resp. focal geometric surjection) $\varphi: X \rightarrow Y$ in $\mathscr{S}$, the inverse image functor
	  $$ \varphi^{\ast}: \mathbf{D}(Y) \longrightarrow \mathbf{D}(X) $$
	is a localization (resp. reflects the isomorphisms, i.e. is conservative).

	(Dertop 3g) (\emph{Existence of direct cohomological images}). For every geometric morphism $\varphi: X \rightarrow Y$ of $\mathscr{S}$, the functor $\varphi^{\ast}: \mathbf{D}(Y) \rightarrow \mathbf{D}(X)$ admits a right adjoint $\varphi_{\ast}: \mathbf{D}(X) \rightarrow \mathbf{D}(Y)$.

	(Dertop 4) (\emph{\'Etale exactness}). Every \'etale square of $\mathscr{S}$
	\[
	\xymatrix{
		X' \ar[r]^{\psi'} \ar[d]_{\varphi'} & X \ar[d]^{\varphi} \\
		Y' \ar[r]_{\psi} & Y
	}
	\]
	is $\mathbf{D}$-exact, i.e., the exchange transformation $\psi^{\ast}\varphi_{\ast} \Rightarrow (\varphi')_{\ast}(\psi')^{\ast}$ is an isomorphism.
\end{definition}

\begin{terminology}\label{Terminology topological derivators}
	A topological prederivator is called \emph{normal} when it satisfies (Dertop 1), \emph{conservative} when it satisfies (Dertop 2), \emph{local} when it satisfies (Dertop 3g) and (Dertop 4), and a \emph{topological semi-derivator} when it is normal and conservative. Throughout the rest of this article, \emph{``topological derivator'' means weak left topological derivator of domain $\mathscr{S}$}, as defined in (\ref{Weak left topological derivator}). A \emph{topological derivator extension} of a categorical derivator $\mathbb{D}$ is a topological derivator $\mathbf{D}$ which is a topological extension of $\mathbb{D}$ in the sense of (\ref{Topological extensions}).
\end{terminology}

\begin{remark}
	The reasons for these choices are the following. First, requiring $\varphi^{\ast}$ to be a localization for every immersion $\varphi$ is equivalent to the full faithfulness of $\varphi_{\ast}$ (\ref{Localization functors}), since by (Dertop 3g) $\varphi^{\ast}$ has a right adjoint $\varphi_{\ast}$. Second, the conservativity is imposed along the focal geometric surjections only. This is what is needed in order that the categorical restriction be a derivator (\ref{Conservativity for Cat}), and it is weaker than the geometric conservativity (\ref{Conservativity conditions}), which holds for the natural examples only under extra conditions (Section~\ref{Geometric section}) and which one does not want to require \emph{a priori}. Third, no axiom on direct homological images is imposed: the weak left theory, which only involves the inverse and the direct cohomological images, is enough both for uniqueness and for existence, and the only exactness required is the \'etale one.
\end{remark}

\subsection*{Conservativity along focal coverings}

\begin{proposition}\label{Focal conservativity}
	Let $\mathbf{D}$ be a topological prederivator satisfying (Dertop 1). The following conditions are equivalent:
	\begin{enumerate}
		\item for every focal geometric surjection $\rho: E \rightarrow X$ of $\mathscr{S}$, the functor $\rho^{\ast}: \mathbf{D}(X) \rightarrow \mathbf{D}(E)$ is conservative;
		\item for every focal geometric covering $(\rho_{i}: E_{i} \rightarrow X)_{i \in I}$ of $\mathscr{S}$, the family of functors $\rho_{i}^{\ast}: \mathbf{D}(X) \rightarrow \mathbf{D}(E_{i})$, $i \in I$, reflects the isomorphisms.
	\end{enumerate}
\end{proposition}

\begin{proof}
	(2)$\Rightarrow$(1): a focal geometric surjection is a focal geometric covering indexed by a singleton. (1)$\Rightarrow$(2): by (\ref{Focal families}), the morphism $\rho: \bigoplus_{i}E_{i} \rightarrow X$ induced by the family is a focal geometric surjection, and $\rho_{i} \cong \rho\sigma_{i}$; the topos $\bigoplus_{i}E_{i}$ lies in $\mathscr{S}$ (\ref{Notation S}). By (1), $\rho^{\ast}$ is conservative, and, by (Dertop 1), the family $(\sigma_{i}^{\ast})_{i}$ reflects the isomorphisms, being the composite of an equivalence $\mathbf{D}(\bigoplus_{l}E_{l}) \rightarrow \prod_{l}\mathbf{D}(E_{l})$ and of the projections. If $f$ is an arrow of $\mathbf{D}(X)$ such that $\rho_{i}^{\ast}(f) \cong \sigma_{i}^{\ast}\rho^{\ast}(f)$ is invertible for all $i$, then $\rho^{\ast}(f)$ is invertible, hence so is $f$.
\end{proof}

\begin{remark}\label{Etale vs focal}
	An \'etale morphism is focal, so (1) implies the conservativity along the \'etale geometric surjections. The converse is not clear, and there is a reason for it: in a factorization $\rho \cong \pi\delta$ as in (\ref{Focal morphism}), $\pi^{\ast}$ is conservative if $\pi$ is a surjection, but $\delta^{\ast}$ is in general \emph{not} conservative, even though $\gamma^{\ast} \dashv \delta^{\ast}$ with $\gamma^{\ast}$ fully faithful (this only makes $\delta^{\ast}$ a retraction of $\gamma^{\ast}$ up to isomorphism): for the evaluation $\delta$ at the terminal object of $[1]$, $\delta^{\ast}: \mathbf{D}([1]) \rightarrow \mathbf{D}(e)$ is not conservative. The conservativity of $\rho^{\ast}$ comes from the surjectivity of $\rho$ as a whole.
\end{remark}

\begin{proposition}\label{Conservativity for Cat}
	Let $\mathbf{D}$ be a normal topological prederivator satisfying the conservativity along the focal geometric surjections. Then:
	\begin{enumerate}
		\item for every small category $B$, the family of functors $b^{\ast}: \mathbf{D}_{\mathrm{Cat}}(B) \rightarrow \mathbf{D}(P)$, $b \in \mathrm{Ob}(B)$, reflects the isomorphisms: $\mathbf{D}_{\mathrm{Cat}}$ satisfies (Der 2);
		\item for every functor $u: A \rightarrow B$ which is surjective on objects, $u^{\ast}: \mathbf{D}_{\mathrm{Cat}}(B) \rightarrow \mathbf{D}_{\mathrm{Cat}}(A)$ is conservative.
	\end{enumerate}
\end{proposition}

\begin{proof}
	(1) The evaluations $b: P \rightarrow \widehat{B}$, $b \in \mathrm{Ob}(B)$, form a focal geometric covering of $\widehat{B}$ (\ref{Ob(A) to A}); apply (\ref{Focal conservativity}).

	(2) Let $g: S \rightarrow T$ be the map induced by $u$ on the sets of objects, $S = \mathrm{Ob}(A)$, $T = \mathrm{Ob}(B)$, and $\widehat{g}: P^{S} \rightarrow P^{T}$ the geometric morphism induced by $g$. Let $V = (g^{-1}(t))_{t \in T}$, an object of $P^{T} = \mathrm{Set}^{T}$. Then $(\mathrm{Set}^{T})_{/V} \simeq \mathrm{Set}^{S}$, and, under this equivalence, $\widehat{g}$ is the \'etale morphism $j_{_{P^{T},V}}$ (its inverse image is $F \mapsto (F_{g(s)})_{s}$). Since $g$ is surjective, $V \rightarrow 1$ is an epimorphism, i.e., $\widehat{g}$ is a geometric surjection, hence a focal geometric surjection. Let $\iota_{A}: P^{S} \rightarrow \widehat{A}$, $\iota_{B}: P^{T} \rightarrow \widehat{B}$ be the morphisms of (\ref{Ob(A) to A}). Both composites $\widehat{u}\iota_{A}$ and $\iota_{B}\widehat{g}$ are induced by the same functor $S \rightarrow B$, whence $\widehat{u}\iota_{A} \cong \iota_{B}\widehat{g}$, i.e., $\iota_{A}^{\ast}\,u^{\ast} \cong \widehat{g}^{\ast}\,\iota_{B}^{\ast}$ on $\mathbf{D}$. The right-hand side is conservative, being a composite of two conservative functors by hypothesis ($\iota_{B}$ and $\widehat{g}$ are focal geometric surjections), so $u^{\ast}$ is conservative.
\end{proof}

\begin{corollary}\label{D_Cat is a left derivator}
	Let $\mathbf{D}$ be a topological derivator. Then $\mathbf{D}_{\mathrm{Cat}}$ is a weak left derivator.
\end{corollary}

\begin{proof}
	Combine (\ref{Categorical restriction of top derivators}) below with (\ref{Conservativity for Cat}), (1).
\end{proof}

\subsection*{Stronger conservativity conditions}

\begin{definition}\label{Conservativity conditions}\label{Pointwise conservativity}
	Let $\mathbf{D}$ be a topological prederivator of domain $\mathscr{S}$. I say that $\mathbf{D}$ satisfies:
	\begin{enumerate}
		\item the \emph{\'etale conservativity} when $\varphi^{\ast}$ is conservative for every \'etale geometric surjection $\varphi$ of $\mathscr{S}$;
		\item the \emph{geometric conservativity} when $\varphi^{\ast}$ is conservative for every geometric surjection $\varphi$ of $\mathscr{S}$;
		\item the \emph{pointwise conservativity} when, for every topos $X$ of $\mathscr{S}$, a morphism $f$ of $\mathbf{D}(X)$ is an isomorphism as soon as $f_{\xi} =_{df} \xi^{\ast}(f)$ is an isomorphism of $\mathbf{D}(P)$ for every point $\xi$ of $X$.
	\end{enumerate}
\end{definition}

The ``only if'' part of the third condition always holds. Since \'etale and focal geometric surjections are geometric surjections, and since an \'etale morphism is focal, the geometric conservativity implies the conservativity along focal surjections (Dertop 2), which implies the \'etale conservativity.

\begin{proposition}[Geometric conservativity]\label{Geometric conservativity}
	Let $\mathbf{D}$ be a normal topological prederivator. Then $\mathbf{D}$ is geometrically conservative if, and only if, for every geometric covering $(\rho_{i}: E_{i} \rightarrow X)_{i \in I}$ of $\mathscr{S}$, the family of inverse image functors $\rho_{i}^{\ast}: \mathbf{D}(X) \rightarrow \mathbf{D}(E_{i})$, $i \in I$, reflects the isomorphisms.
\end{proposition}

\begin{proof}
	Same proof as (\ref{Focal conservativity}), with the geometric surjection $\rho: \bigoplus_{i}E_{i} \rightarrow X$ of (\ref{Geometric coverings and sums}) in place of the focal one.
\end{proof}

\begin{corollary}\label{Pointwise from geometric}
	Let $\mathbf{D}$ be a normal and geometrically conservative topological prederivator. Then $\mathbf{D}$ is pointwise conservative. More precisely, for every topos $X$ of $\mathscr{S}$ and every conservative set $K$ of points of $X$, the family $(\xi^{\ast}: \mathbf{D}(X) \rightarrow \mathbf{D}(P))_{\xi \in K}$ reflects the isomorphisms.
\end{corollary}

\begin{proof}
	The family $(\xi: P \rightarrow X)_{\xi \in K}$ is a geometric covering by definition (\ref{Point}), so (\ref{Geometric conservativity}) applies.
\end{proof}

\begin{lemma}\label{Points of 2-fibres}
	Let $\varphi: X \rightarrow Y$ be a geometric morphism and $\xi: P \rightarrow Y$ a point. The points of the $2$-fibre product $X \times_{\varphi,Y,\xi}P$ are the pairs $(\zeta,\theta)$, where $\zeta: P \rightarrow X$ is a point of $X$ and $\theta: \varphi\zeta \cong \xi$ is an isomorphism of $\mathrm{Point}(Y)$. In particular, $X \times_{\varphi,Y,\xi}P$ has a point if, and only if, there is a point $\zeta$ of $X$ with $\varphi\zeta \cong \xi$.
\end{lemma}

\begin{proof}
	By the universal property of the $2$-fibre product,
	$$ \mathrm{Homtop}(P,X \times_{Y}P) \simeq \mathrm{Homtop}(P,X) \times_{\mathrm{Homtop}(P,Y)}\mathrm{Homtop}(P,P), $$
	and $\mathrm{Homtop}(P,P) \simeq 1$, since $P$ is terminal in $\mathrm{Top}$.
\end{proof}

\begin{definition}
	A geometric morphism $\varphi: X \rightarrow Y$ is called \emph{surjective on points} when every point of $Y$ is isomorphic to $\varphi\zeta$ for some point $\zeta$ of $X$; by (\ref{Points of 2-fibres}), this means that, for every point $\xi$ of $Y$, the $2$-fibre $X \times_{\varphi,Y,\xi}P$ has at least one point.
\end{definition}

\begin{proposition}\label{Surjective on points}
	Let $\mathbf{D}$ be a topological prederivator which is pointwise conservative, and $\varphi: X \rightarrow Y$ a geometric morphism of $\mathscr{S}$ which is surjective on points. Then $\varphi^{\ast}: \mathbf{D}(Y) \rightarrow \mathbf{D}(X)$ is conservative. In particular, every \'etale geometric surjection is surjective on points, and a pointwise conservative prederivator is \'etale conservative.
\end{proposition}

\begin{proof}
	Let $f$ be an arrow of $\mathbf{D}(Y)$ such that $\varphi^{\ast}f$ is invertible, and let $\xi$ be a point of $Y$. Choose a point $\zeta$ of $X$ with $\varphi\zeta \cong \xi$. Then $\xi^{\ast}f \cong (\varphi\zeta)^{\ast}f \cong \zeta^{\ast}\varphi^{\ast}f$ is invertible. Hence $f$ is invertible. For the second assertion, let $j = j_{_{X,U}}: X_{/U} \rightarrow X$ be an \'etale morphism with $U \rightarrow 1$ an epimorphism, and $\xi$ a point of $X$. Then $\xi^{\ast}U$ is non-empty; for $s \in \xi^{\ast}U$, the point $\xi_{s}$ of $X_{/U}$ of (\ref{Etale slices are pointful}) satisfies $j\xi_{s} \cong \xi$.
\end{proof}

\begin{remark}\label{Ob(A) not surjective on points}
	The morphism $\iota_{A}: \widehat{\mathrm{Ob}(A)} \rightarrow \widehat{A}$ of (\ref{Ob(A) to A}) is a focal geometric surjection, but it is \emph{not} in general surjective on points, so that the pointwise conservativity does not imply the conservativity along $\iota_{A}$ by (\ref{Surjective on points}). Indeed, the points of $\widehat{\mathrm{Ob}(A)} = P^{\mathrm{Ob}(A)}$ are the evaluations at the objects, so that the points in the image of $\iota_{A}$ are the evaluation points of $\widehat{A}$, i.e., those corresponding to the representable flat functors. But in general there are non-representable flat functors: for $B = (\mathbb{N},\geq)$, which is cofiltered, the constant functor $W = 1: B \rightarrow \mathrm{Set}$ is flat and is not representable (\ref{Flat functors}). Consequently, the points of $\widehat{B}$ are not all evaluations, and the conservativity of $\iota_{B}^{\ast}$ is genuinely an additional requirement, which is exactly the focal conservativity (\ref{Local from pointwise on Topcat}).
\end{remark}

\subsection*{Four notions of locality}

\begin{definition}\label{Local prederivators}\label{Pointwise-local topological prederivator}
	Let $\mathbf{D}$ be a normal topological prederivator of domain $\mathscr{S}$ whose inverse images along geometric immersions are localizations (the first condition of (Dertop 2)). I say that $\mathbf{D}$ is:
	\begin{enumerate}
		\item \emph{local} when it satisfies the conservativity along the focal geometric surjections, i.e., (Dertop 2) in full;
		\item \emph{\'etale-local} when it satisfies the \'etale conservativity;
		\item \emph{pointwise-local} when it satisfies the pointwise conservativity (\ref{Conservativity conditions});
		\item \emph{geometric-local} when it satisfies the geometric conservativity.
	\end{enumerate}
\end{definition}

Thus a ``system of local coefficients'' is in the first sense when it satisfies the axiom (Dertop 2) \emph{tout court}; the other three notions correspond to the other conservativity conditions.

\begin{lemma}\label{Local from pointwise on Topcat}
	Let $\mathbf{D}$ be a normal topological prederivator satisfying the conservativity along the focal geometric surjections. Then, for every small category $C$, an arrow $f$ of $\mathbf{D}(\widehat{C})$ is invertible if, and only if, $a^{\ast}f$ is invertible in $\mathbf{D}(P)$ for every object $a$ of $C$, and, a fortiori, if and only if $f_{\xi}$ is invertible for every point $\xi$ of $\widehat{C}$.
\end{lemma}

\begin{proof}
	By (Dertop 1), $\iota_{C}^{\ast}f \in \mathbf{D}(\bigoplus_{a}P)$ is invertible as soon as its images under the $\sigma_{a}^{\ast}$ are, and $\sigma_{a}^{\ast}\iota_{C}^{\ast}f \cong a^{\ast}f$ since $\iota_{C}\sigma_{a} \cong a$. Since $\iota_{C}$ is a focal geometric surjection (\ref{Ob(A) to A}), $\iota_{C}^{\ast}$ is conservative, hence $f$ is invertible.
\end{proof}

\begin{proposition}\label{Semi-derivators are pointwise-local}
	Let $\mathbf{D}$ be a normal topological prederivator whose inverse images along geometric immersions are localizations.
	\begin{enumerate}
		\item If $\mathbf{D}$ is geometric-local, then it is local and pointwise-local. If it is local, or pointwise-local, then it is \'etale-local.
		\item If $\mathbf{D}$ is local, then its restriction to $\mathrm{Top}_{\mathrm{cat}}$ (which is a domain) is pointwise-local. Hence, on $\mathrm{Top}_{\mathrm{cat}}$: geometric-local $\Rightarrow$ local $\Rightarrow$ pointwise-local $\Rightarrow$ \'etale-local.
		\item Every topological derivator is local, by definition. A topological derivator which is pointwise-local (resp. geometric-local) will be called a \emph{pointwise} (resp. \emph{geometric}) \emph{topological derivator}.
		\item More generally, every topological prederivator satisfying (Dertop 3g) and the pointwise conservativity, and such that $\varphi_{\ast}$ is fully faithful for every geometric immersion $\varphi$, is pointwise-local.
	\end{enumerate}
\end{proposition}

\begin{proof}
	(1) The first assertion is (\ref{Pointwise from geometric}), together with the fact that a focal geometric surjection is a geometric surjection. The second is (\ref{Surjective on points}) for pointwise-local, and the inclusion of the \'etale morphisms among the focal ones for local.

	(2) By (\ref{Local from pointwise on Topcat}), since every topos of $\mathrm{Top}_{\mathrm{cat}}$ is equivalent to some $\widehat{C}$, and the immersion part and (Dertop 1) are inherited by the restriction.

	(3) is a matter of terminology.

	(4) By (Dertop 3g), $\varphi^{\ast}$ is a left adjoint, with right adjoint $\varphi_{\ast}$, which is fully faithful for an immersion $\varphi$. Thus $\varphi^{\ast}$ is a reflection, hence a localization by (\ref{Localization functors}).
\end{proof}

\begin{remark}\label{Counterexamples conservativities}
	The only inclusions I need are the ones of the proposition. In particular, I do \emph{not} claim that pointwise-local implies local, nor the converse, on a general domain; the examples of Section~\ref{Existence} are both pointwise-local and local, and their geometric-locality is the object of Section~\ref{Geometric section}. Note that a topological derivator is \emph{not} automatically pointwise-local on a domain larger than $\mathrm{Top}_{\mathrm{cat}}$: the focal conservativity only sees the points through the categorical topoi.
\end{remark}

\begin{proposition}\label{Categorical restriction of top derivators}
	Let $\mathbf{D}$ be a topological prederivator satisfying (Dertop 1), (Dertop 3g) and (Dertop 4). Then $\mathbf{D}_{\mathrm{Cat}}$ is a normal prederivator satisfying (Der 3g). If, moreover, $\mathbf{D}$ is conservative along the focal geometric surjections, then $\mathbf{D}_{\mathrm{Cat}}$ is a weak left derivator.
	
\end{proposition}

\begin{proof}
	Since $\widehat{\coprod_{i}A_{i}} \simeq \bigoplus_{i}\widehat{A_{i}}$, (Dertop 1) for the family $(\widehat{A_{i}})_{i}$ is (Der 1) for $(A_{i})_{i}$. For a functor $u: A \rightarrow B$, $\widehat{u}$ is a geometric morphism and $u_{\ast} = (\widehat{u})_{\ast}$ is the right adjoint of $u^{\ast}$ given by (Dertop 3g). Finally, for a functor $u: A \rightarrow B$ and a presheaf $V$ on $B$, the commutative square of categories of elements
	\[
	\xymatrix{
		A_{/V} \ar[rr]^{j_{A,V}} \ar[d]_{u_{/V}} & & A \ar[d]^{u} \\
		B_{/V} \ar[rr]_{j_{B,V}} & & B
	}
	\]
	induces, by (\ref{Etale squares}) and the identification $\widehat{A_{/V}} \simeq \widehat{A}_{/u^{\ast}V}$, an \'etale square of categorical topoi, which is $\mathbf{D}$-exact by (Dertop 4). If $\mathbf{D}$ is conservative along the focal geometric surjections, then (Der 2) holds for $\mathbf{D}_{\mathrm{Cat}}$ by (\ref{Conservativity for Cat}), and the exactness of the squares above implies (Der 4g) by \cite{CarreExact} (Proposition 4.16), since (Der 2) and (Der 3g) hold.
	
\end{proof}

\begin{remark}\label{Remark Der 4d}
	By a theorem of Maltsiniotis \cite{CarreExact} (Th\'eor\`eme 4.14 and Remarque 4.15), (Der 4d) is a consequence of the other axioms of categorical derivators. I will not use it.

\end{remark}

\begin{remark}\label{Remark A_P}
	The topological prederivator $\mathbf{A}_{P}$ of (\ref{D omega for D filt colim}) is pointwise conservative, because $F_{\xi} = F(\xi)$ by definition, but it does not satisfy the immersion part of (Dertop 2), i.e., the first condition of (\ref{Local prederivators}); this is consistent with the uniqueness theorem (\ref{Uniqueness of top der ext}) below. Indeed, let $E$ be a Hausdorff space without isolated points, $O(E)$ its lattice of open subsets, and $\tau: \mathrm{Sh}(E) \rightarrow \widehat{O(E)}$ the canonical geometric immersion. Then $\tau^{\ast}: \mathbf{A}_{P}(\widehat{O(E)}) = \widehat{O(E)} \rightarrow P^{E}$ is the stalk functor $F \mapsto (F_{x})_{x \in E}$. It has a right adjoint $R$, given by $R(S_{x})_{x}(U) = \prod_{x \in U}S_{x}$, but $R$ is not fully faithful, since the co-unit $\tau^{\ast}R(S) \rightarrow S$ is, at $x \in E$, the map $\varinjlim_{U \ni x}\prod_{y \in U}S_{y} \rightarrow S_{x}$, which is not injective as soon as $x$ is not isolated and $S_{y}$ has at least two elements. Hence $\tau^{\ast}$ is not a localization.
	
\end{remark}

\section{Topoi as a $2$-localization of standard sites}\label{Bilocalization}

Let me explain what the uniqueness proof needs, so that the statements of this section appear as the natural ones. A topological prederivator $\mathbf{D}$ gives, for every topos $X$, a category $\mathbf{D}(X)$; but a topos is, by the axiom of immersions, a localization of a presheaf topos: $X\simeq\mathrm{Sh}(C,J)$, with $\tau_{J}:X\rightarrow\widehat{C}$ a geometric immersion, and $\tau_{J}^{\ast}:\mathbf{D}(\widehat{C})\rightarrow\mathbf{D}(X)$ a localization. To compare two topological extensions $\mathbf{D}$, $\mathbf{D}'$ of the same categorical derivator, I can therefore define the comparison on the presheaf topoi, where the two coincide, and then \emph{descend} it along the localizations $\tau_{J}^{\ast}$. The trouble is that the choice of a site $(C,J)$ presenting $X$ is not canonical, and geometric morphisms between topoi are not induced by morphisms of presheaf topoi: they are only induced by \emph{fractions}. The cure is to keep track of all the presentations at once, which is what a $2$-localization does: the $2$-category $\mathscr{S}^{o}$ of topoi is a $2$-localization of the $2$-category of sites at the Morita-equivalences, so that a $2$-functor defined on sites, which inverts the Morita-equivalences, is the same thing as a $2$-functor on topoi. This is the non-linear version of the theorem of Ram\'os Gonz\'alez, who proved the analogous statement for Grothendieck categories and linear sites \cite{Julia}. I recall the definitions, in a form which is adapted to the situation, and I state the theorem; then I explain why the proof of \cite{Julia} transfers, \emph{mutatis mutandis}, to topoi. I do not reproduce the proof, which is long and, once the correct comparison with the linear case is understood, nothing but a (long) verification.

In this section, $\mathscr{S}$ is an \emph{arbitrary} full sub-$2$-category of $\mathrm{Top}$ closed under equivalence of topoi; in the applications it will be a domain. I use the notations (\ref{Sites}), (\ref{Site pt}) and (\ref{Morita equivalence}).

\subsubsection*{Bicategories of fractions}

\begin{aforisma}\label{Pseudofunctors}
	Let $\mathscr{C}$ be a $2$-category. The composite of two $1$-morphisms $f: A \rightarrow B$ and $g: B \rightarrow C$ is written $gf$ (or $g\circ f$), the vertical composite of two $2$-morphisms $\alpha: F \Rightarrow G$ and $\beta: G \Rightarrow H$ is written $\beta\alpha$, and the horizontal composite of $\alpha: F \Rightarrow F'$ and $\beta: G \Rightarrow G'$ is written $\beta \star \alpha: GF \Rightarrow G'F'$; the whiskerings $\theta \star \varphi$ and $\psi \star \theta$ of a $2$-morphism $\theta$ by a $1$-morphism are the particular cases in which one of the two $2$-morphisms is an identity. A $1$-morphism $f: A \rightarrow B$ of $\mathscr{C}$ is an \emph{equivalence} when there exist a $1$-morphism $g: B \rightarrow A$ and invertible $2$-morphisms $1_{A} \Rightarrow gf$ and $fg \Rightarrow 1_{B}$ (that can be chosen to satisfy the triangle identities). A pseudofunctor $\varPhi: \mathscr{C} \rightarrow \mathscr{D}$ between bicategories is \emph{essentially surjective on objects} when every object of $\mathscr{D}$ is equivalent to some $\varPhi(A)$; \emph{essentially full} (resp. \emph{fully faithful on $2$-morphisms}) when every functor $\varPhi_{A,B}: \mathscr{C}(A,B) \rightarrow \mathscr{D}(\varPhi(A),\varPhi(B))$ is essentially surjective (resp. fully faithful); and an \emph{equivalence of bicategories} when it has all the three properties. For bicategories $\mathscr{C}$, $\mathscr{D}$, I write $[\mathscr{C},\mathscr{D}]$ for the bicategory of pseudofunctors, pseudo-natural transformations and modifications; if $\mathsf{W}$ is a class of $1$-morphisms of $\mathscr{C}$, $[\mathscr{C},\mathscr{D}]_{\mathsf{W}}$ denotes the full sub-bicategory of the pseudofunctors sending the elements of $\mathsf{W}$ to equivalences. In particular, $\mathrm{Pr}(\mathscr{S}) = [\mathscr{S}^{o},\mathrm{CAT}]$.
\end{aforisma}

\begin{definition}\label{2-localization}
	Let $\mathscr{C}$ be a bicategory and $\mathsf{W}$ a class of $1$-morphisms of $\mathscr{C}$. A \emph{$2$-localization} (or \emph{bilocalization}) of $\mathscr{C}$ at $\mathsf{W}$ is a pair $(\mathscr{C}[\mathsf{W}^{-1}],\ell)$, where $\mathscr{C}[\mathsf{W}^{-1}]$ is a bicategory and $\ell: \mathscr{C} \rightarrow \mathscr{C}[\mathsf{W}^{-1}]$ is a pseudofunctor, such that $\ell$ sends the elements of $\mathsf{W}$ to equivalences, and, for every bicategory $\mathscr{D}$, composition with $\ell$ is an equivalence of bicategories
	$$ \ell^{\ast}: [\mathscr{C}[\mathsf{W}^{-1}],\mathscr{D}] \longrightarrow [\mathscr{C},\mathscr{D}]_{\mathsf{W}}. $$
	A pseudofunctor $\varPhi: \mathscr{C} \rightarrow \mathscr{D}$ sending $\mathsf{W}$ to equivalences is called a $2$-\emph{localization at} $\mathsf{W}$ when $\varPhi \simeq \ell$, i.e., when the induced pseudofunctor $\widetilde{\varPhi}: \mathscr{C}[\mathsf{W}^{-1}] \rightarrow \mathscr{D}$ is an equivalence of bicategories; equivalently, when $\varPhi^{\ast}: [\mathscr{D},\mathscr{E}] \rightarrow [\mathscr{C},\mathscr{E}]_{\mathsf{W}}$ is an equivalence for every bicategory $\mathscr{E}$. By definition, a $2$-localization is unique up to equivalence of bicategories.
\end{definition}

For categories, the localization of Gabriel--Zisman \cite{GZ} is available for every class of arrows, once one ignores size problems, but it is explicitly described only when the class of arrows admits a calculus of fractions. The situation for $2$-categories is analogous but more rigid: the $2$-localization is \emph{in general} a bicategory (not a $2$-category) whose $1$-morphisms are, roughly speaking, formal fractions, and whose $2$-morphisms are classes of diagrams of $2$-morphisms between fractions; it exists, and has a manageable description, when the class $\mathsf{W}$ admits a calculus of fractions in the sense of Pronk \cite{Pronk}. Since the denominators will appear on the right of the roofs below, I use the \emph{left} calculus of fractions, which is the one of \cite{Julia} (Definition 10). It is obtained from the right calculus of \cite{Pronk} by reversing the direction of the $1$-morphisms, which turns a right calculus of fractions of $\mathscr{C}$ into a left one of the opposite bicategory \cite{Julia} (\S3).

\begin{definition}\label{Left calculus of fractions}
	\emph{(Pronk, \cite{Pronk} \S2.1; \cite{Julia}, Definition 10)}. Let $\mathscr{C}$ be a bicategory. A class $\mathsf{W}$ of $1$-morphisms of $\mathscr{C}$ \emph{admits a left calculus of fractions} when the following conditions are satisfied.
	\begin{enumerate}
		\item[\textbf{LF1}] Every equivalence belongs to $\mathsf{W}$.
		\item[\textbf{LF2}] $\mathsf{W}$ is closed under composition.
		\item[\textbf{LF3}] For every diagram $A \xleftarrow{\,f\,} C \xrightarrow{\,w\,} B$ with $w \in \mathsf{W}$, there are a $1$-morphism $g: B \rightarrow D$, a $1$-morphism $v: A \rightarrow D$ in $\mathsf{W}$ and an \emph{invertible} $2$-morphism $\alpha: g\,w \Rightarrow v\,f$:
		\[
		\xymatrix@C+3pc@R+2pc{
			C \ar[r]^-{w} \ar[d]_{f} \ar@{}[dr]|{\Downarrow\,\alpha} & B \ar[d]^{g} \\
			A \ar[r]_-{v} & D.
		}
		\]
		\item[\textbf{LF4}] Let $f,g: B \rightarrow A$ be $1$-morphisms, $w: B' \rightarrow B$ a $1$-morphism in $\mathsf{W}$ and $\alpha: fw \Rightarrow gw$ a $2$-morphism. Then:
		\begin{enumerate}
			\item there are a $1$-morphism $v: A \rightarrow A'$ in $\mathsf{W}$ and a $2$-morphism $\beta: vf \Rightarrow vg$ with $v\star\alpha = \beta\star w$;
			\item if $\alpha$ is invertible, then $\beta$ can be chosen invertible;
			\item if $(v',\beta')$, $v': A \rightarrow A''$, is another pair as in (a), there are $1$-morphisms $u: A' \rightarrow E$, $u': A'' \rightarrow E$ with $uv, u'v' \in \mathsf{W}$, and an invertible $2$-morphism $\varepsilon: uv \Rightarrow u'v'$, such that the following diagram of $2$-morphisms commutes:
			\[
			\xymatrix@C+3pc@R+1pc{
				uvf \ar@{=>}[r]^-{u\star\beta} \ar@{=>}[d]_{\varepsilon\star f} & uvg \ar@{=>}[d]^{\varepsilon\star g} \\
				u'v'f \ar@{=>}[r]_-{u'\star\beta'} & u'v'g.
			}
			\]
		\end{enumerate}
		\item[\textbf{LF5}] $\mathsf{W}$ is closed under invertible $2$-morphisms, i.e., if $v \Rightarrow w$ is an invertible $2$-morphism and $w \in \mathsf{W}$, then $v \in \mathsf{W}$.
	\end{enumerate}
\end{definition}

\begin{theorem}\label{Pronk theorem}
	\emph{(Pronk)}. If a class $\mathsf{W}$ of $1$-morphisms of a bicategory $\mathscr{C}$ admits a left calculus of fractions, then the $2$-localization $(\mathscr{C}[\mathsf{W}^{-1}],\ell)$ exists. The objects of $\mathscr{C}[\mathsf{W}^{-1}]$ are those of $\mathscr{C}$, a $1$-morphism $A \rightarrow B$ is a diagram $A \xrightarrow{f} B' \xleftarrow{w} B$ with $w \in \mathsf{W}$ (a \emph{roof}, representing the formal composite $w^{-1}f$), the $2$-morphisms are suitable equivalence classes of diagrams of $2$-morphisms between roofs, and $\ell$ is the identity on objects and sends $f$ to the roof $(f,1)$.
\end{theorem}

\begin{proof}
	See \cite{Pronk} (\S2 and \S3) for the right calculus; the left one is obtained by passing to the opposite bicategory. A construction which depends less on the axiom of choice is given in \cite{TommI}.
\end{proof}

\subsubsection*{Morita-equivalences of sites}

The class of denominators is the class $\mathsf{W}$ of the \emph{Morita-equivalences} of $\mathrm{Site}_{\mathscr{S}}$: the morphisms of standard small sites $w$ such that $\mathrm{Sh}(w)$ is an equivalence of topoi (\ref{Morita equivalence}). It is defined through $\mathrm{Sh}$, and this makes the axioms of a calculus of fractions easy to check; for the description of the elements of $\mathsf{W}$ in terms of the sites, one has the following criterion, which I only quote (it plays no role in the proofs; it is the counterpart of the definition of the LC-morphisms of \cite{Julia}).

\begin{theorem}\label{Caramello criteria for Morita-equivalence of small sites}
	\emph{(Caramello)}---A morphism of standard small sites $w: (C',J') \rightarrow (C,J)$ is a Morita-equivalence if, and only if, (i) it reflects covering families, (ii) every object of $C$ admits a $J$-covering family by objects of the form $w(c')$, (iii) every arrow $w(c') \rightarrow w(d')$ of $C$ is, locally for $J'$ on $c'$, in the image of $w$, and (iv) two parallel arrows of $C'$ with the same image under $w$ coincide locally for $J'$.
\end{theorem}

\begin{proof}
	See \cite{Caramello 2} (Theorem 5.13, p.~123).
\end{proof}

I denote by $\mathsf{W}$ the class of Morita-equivalences of $\mathrm{Site}_{\mathscr{S}}$, i.e., of the $1$-morphisms $w$ of $\mathrm{Site}_{\mathscr{S}}$ such that $\mathrm{Sh}(w)$ is an equivalence of topoi (\ref{Morita equivalence}).

\subsubsection*{Geometric morphisms are fractions}

The key to a calculus of fractions for $\mathsf{W}$ is the following theorem, which says that a geometric morphism $\mathrm{Sh}(C,J)\rightarrow\mathrm{Sh}(C',J')$ is not, in general, induced by a morphism of sites $C'\rightarrow C$, but it is always induced by a \emph{roof}: a Morita-equivalence $w: C\rightarrow D$ followed by a morphism of sites $v: C'\rightarrow D$.

\begin{theorem}\label{Roof Theorem}
	\emph{(Roof Theorem; \cite{Julia}, Theorem 5)}---Let $(C,J)$ and $(C',J')$ be standard small sites and let $\psi: \mathrm{Sh}(C,J) \rightarrow \mathrm{Sh}(C',J')$ be a geometric morphism. Then there are a standard small site $(D,Q)$ and a diagram of morphisms of standard small sites
	\[
	\xymatrix@C+1pc{
		& (D,Q) & \\
		(C',J') \ar[ur]^-{v} & & (C,J) \ar[ul]_-{w}
	}
	\]
	with $w$ a Morita-equivalence, such that $\psi \cong \mathrm{Sh}(v)\mathrm{Sh}(w)^{-1}$ in $\mathrm{Top}$, where $\mathrm{Sh}(w)^{-1}$ is a quasi-inverse of $\mathrm{Sh}(w)$:
	\[
	\xymatrix@C+2pc{
		\mathrm{Sh}(C,J) \ar[r]^-{\mathrm{Sh}(w)^{-1}}_-{\simeq} \ar@/_1.5pc/[rr]_{\psi} & \mathrm{Sh}(D,Q) \ar[r]^-{\mathrm{Sh}(v)} & \mathrm{Sh}(C',J').
	}
	\]
	More precisely, $D$ can be chosen to be any small full subcategory of $\mathrm{Sh}(C,J)$ which is closed under finite projective limits and contains $\mathrm{y}_{J}(C)$ and $\psi^{\ast}\mathrm{y}_{J'}(C')$, with $Q$ the epimorphic topology; then $w$ is the corestriction of $\mathrm{y}_{J}$, and $v$ is the corestriction of $\psi^{\ast}\mathrm{y}_{J'}$.
\end{theorem}

In order to recognize that a given pseudofunctor is a $2$-localization one uses the criterion of Tommasini, which involves the saturation of $\mathsf{W}$.

\begin{definition}\label{Saturation}
	The (\emph{left}) \emph{saturation} $\mathsf{W}^{\mathrm{sat}}$ of a class $\mathsf{W}$ of $1$-morphisms of a bicategory $\mathscr{C}$ is the class of $1$-morphisms $f: A \rightarrow B$ for which there are $1$-morphisms $g: B \rightarrow C$ and $h: C \rightarrow D$ such that $gf \in \mathsf{W}$ and $hg \in \mathsf{W}$. If $\mathsf{W}$ is closed under composition and contains the identities, then $\mathsf{W} \subset \mathsf{W}^{\mathrm{sat}}$ \cite{Julia} (Proposition 7): for $f \in \mathsf{W}$, take $g = h = 1$.
\end{definition}

\begin{theorem}\label{Tommasini criterion}
	\emph{(Tommasini, \cite{TommIII} Theorem 0.4; see \cite{Julia}, Proposition 8)}. Let $\mathsf{W}$ be a class of $1$-morphisms of a bicategory $\mathscr{C}$ admitting a left calculus of fractions, and let $\varPhi: \mathscr{C} \rightarrow \mathscr{D}$ be a pseudofunctor sending the elements of $\mathsf{W}$ to equivalences. Then the induced pseudofunctor $\widetilde{\varPhi}: \mathscr{C}[\mathsf{W}^{-1}] \rightarrow \mathscr{D}$ is an equivalence of bicategories if, and only if, the following conditions hold:
	\begin{enumerate}
		\item[\textbf{B1}] $\varPhi$ is essentially surjective on objects.
		\item[\textbf{B2}] For all objects $C_{1},C_{2}$ of $\mathscr{C}$ and every equivalence $e: \varPhi(C_{2}) \rightarrow \varPhi(C_{1})$ of $\mathscr{D}$, there are an object $C_{3}$ of $\mathscr{C}$, $1$-morphisms $w_{1}: C_{1} \rightarrow C_{3}$ in $\mathsf{W}$ and $w_{2}: C_{2} \rightarrow C_{3}$ in $\mathsf{W}^{\mathrm{sat}}$, an equivalence $e': \varPhi(C_{3}) \rightarrow \varPhi(C_{1})$, and invertible $2$-morphisms $\delta_{1}: e'\varPhi(w_{1}) \Rightarrow 1_{\varPhi(C_{1})}$ and $\delta_{2}: e \Rightarrow e'\varPhi(w_{2})$:
		\[
		\xymatrix@C+2pc@R+2pc{
			\varPhi(C_{2}) \ar[rr]^-{e} \ar[dr]_-{\varPhi(w_{2})} & & \varPhi(C_{1}) \\
			& \varPhi(C_{3}) \ar[ur]_-{e'} \ar@{}[u]|{\Downarrow\,\delta_{2}} &
		}
		\qquad
		\xymatrix@C+2pc@R+2pc{
			\varPhi(C_{1}) \ar[rr]^-{1} \ar[dr]_-{\varPhi(w_{1})} & & \varPhi(C_{1}) \\
			& \varPhi(C_{3}) \ar[ur]_-{e'} \ar@{}[u]|{\Uparrow\,\delta_{1}} &
		}
		\]
		\item[\textbf{B3}] For every object $C$ of $\mathscr{C}$, every object $D$ of $\mathscr{D}$ and every $1$-morphism $f: \varPhi(C) \rightarrow D$, there are an object $C'$ and a $1$-morphism $g: C \rightarrow C'$ of $\mathscr{C}$, an equivalence $e: \varPhi(C') \rightarrow D$ and an invertible $2$-morphism $f \Rightarrow e\varPhi(g)$.
		\item[\textbf{B4}] For all $1$-morphisms $f_{1},f_{2}: C \rightarrow C'$ and $2$-morphisms $\gamma_{1},\gamma_{2}: f_{1} \Rightarrow f_{2}$ of $\mathscr{C}$ such that $\varPhi(\gamma_{1}) = \varPhi(\gamma_{2})$, there is a $1$-morphism $w: C' \rightarrow C''$ in $\mathsf{W}$ with $w\star\gamma_{1} = w\star\gamma_{2}$.
		\item[\textbf{B5}] For all $1$-morphisms $f_{1},f_{2}: C \rightarrow C'$ of $\mathscr{C}$ and every $2$-morphism $\alpha: \varPhi(f_{1}) \Rightarrow \varPhi(f_{2})$, there are a $1$-morphism $w: C' \rightarrow C''$ in $\mathsf{W}$ and a $2$-morphism $\beta: wf_{1} \Rightarrow wf_{2}$ such that $\varPhi(w)\star\alpha = \psi_{w,f_{2}}\varPhi(\beta)(\psi_{w,f_{1}})^{-1}$, where $\psi$ denotes the compositor $\varPhi(w)\varPhi(f_{i}) \cong \varPhi(wf_{i})$ of $\varPhi$.
	\end{enumerate}
\end{theorem}

\begin{remark}
	The criterion of Tommasini is necessary here because the more classical sufficient conditions of \cite{Pronk} (Proposition 24) are not satisfied by the pseudofunctors of sites \cite{Julia} (Remark 12). Conditions B1--B3 say that $\varPhi$ is essentially surjective on objects and essentially full \emph{up to fractions}; B4 and B5 say that it is faithful and full on $2$-morphisms \emph{up to fractions}. In the case treated below, B4 and B5 hold \emph{without} passing to a fraction, because $\mathrm{Sh}$ is locally fully faithful (\ref{Local full faithfulness}).
\end{remark}

\subsubsection*{The $2$-localization theorem, and why the proof transfers}

\begin{lemma}\label{Local full faithfulness}
	\emph{($\mathrm{Sh}$ is locally fully faithful)}. For all standard small sites $(C',J')$ and $(C,J)$, the functor
	$$ \mathrm{Sh}: \mathrm{Site}_{\mathrm{std}}((C',J'),(C,J)) \longrightarrow \mathscr{S}^{o}(\mathrm{Sh}(C',J'),\mathrm{Sh}(C,J)) $$
	is bijective on $2$-morphisms: a natural transformation $\alpha: u\Rightarrow u'$ between morphisms of sites is the same thing as the corresponding geometric natural transformation. In particular, $\alpha$ is invertible if, and only if, $\mathrm{Sh}(\alpha)$ is invertible.
\end{lemma}

\begin{proof}[Idea of the proof]
	The inverse images $u^{\mathrm{s}}$, $u'^{\mathrm{s}}$ commute with inductive limits, and the representable sheaves $\mathrm{y}_{J'}(c')$ form a dense generating family of $\mathrm{Sh}(C',J')$; a natural transformation $u^{\mathrm{s}}\Rightarrow u'^{\mathrm{s}}$ is determined by its components on the $\mathrm{y}_{J'}(c')$, i.e., by a natural transformation $\mathrm{y}_{J}u\Rightarrow\mathrm{y}_{J}u'$, i.e., by one $u\Rightarrow u'$, because $\mathrm{y}_{J}$ is fully faithful ($J$ is subcanonical). \qedhere
\end{proof}

This is the only place where \emph{standard} sites (small, finitely complete, with a subcanonical topology) make the proof shorter than in \cite{Julia}, where one has to compose with the canonical morphism of sites to a subcanonical one.

\begin{theorem}\label{Julia}
	\emph{(Ram\'os Gonz\'alez, non-linear version)}. The pseudofunctor
	$$ \mathrm{Sh}: \mathrm{Site}_{\mathscr{S}} \longrightarrow \mathscr{S}^{o} $$
	is a $2$-localization at the class $\mathsf{W}$ of Morita-equivalences: it sends the elements of $\mathsf{W}$ to equivalences and, for every bicategory $\mathscr{D}$, composition with $\mathrm{Sh}$ is an equivalence of bicategories
	$$ [\mathscr{S}^{o},\mathscr{D}] \longrightarrow [\mathrm{Site}_{\mathscr{S}},\mathscr{D}]_{\mathsf{W}}. $$
	In particular, $\mathrm{Pr}(\mathscr{S})=[\mathscr{S}^{o},\mathrm{CAT}]\simeq[\mathrm{Site}_{\mathscr{S}},\mathrm{CAT}]_{\mathsf{W}}$.
\end{theorem}

\emph{I do not prove this theorem, because the proof is long; but all the arguments of \cite{Julia} transfer, mutatis mutandis, to the present context, and I explain why.} The proof in \cite{Julia} has three steps, and I indicate for each of them what becomes of it.

\smallskip

\noindent\emph{(1) $\mathsf{W}$ admits a left calculus of fractions (\ref{Left calculus of fractions}).} In \cite{Julia} the class of denominators is intrinsic (the LC-morphisms), and she has to prove, site by site, that it is closed under composition and under invertible $2$-morphisms; here, $\mathsf{W}$ is the class of morphisms inverted by $\mathrm{Sh}$, so \textbf{LF1}, \textbf{LF2} and \textbf{LF5} are formal: $\mathrm{Sh}$ is a pseudofunctor, and an equivalence of topoi is stable under composition and under isomorphism of $1$-morphisms. \textbf{LF3} is where the \emph{Roof Theorem} enters. Given $f: C_{1}\rightarrow C_{2}$ and $w: C_{1}\rightarrow C_{3}$ in $\mathsf{W}$, apply the Roof Theorem to the geometric morphism $\varphi=\mathrm{Sh}(w)^{-1}\mathrm{Sh}(f)$: it factors as a Morita-equivalence $v: C_{2}\rightarrow D$ and a morphism of sites $g: C_{3}\rightarrow D$, and the isomorphism $\varphi^{\ast}\mathrm{y}_{J_{3}}w\cong\mathrm{y}_{J_{2}}f$, which comes from $w_{\mathrm{s}}w^{\mathrm{s}}\cong 1$, is precisely the invertible $2$-cell $\alpha: gw\Rightarrow vf$ required by \textbf{LF3}. The $2$-cell conditions \textbf{LF4} follow from the local full faithfulness (\ref{Local full faithfulness}) and from the fact that whiskering with a Morita-equivalence is bijective on $2$-cells (the \emph{cancellation} property: $\mathrm{Nat}(h,k)\rightarrow\mathrm{Nat}(hw,kw)$ is a bijection, because $\mathrm{Sh}(w)$ is an equivalence); the coherence in \textbf{LF4}(c) is then checked after whiskering with $w$, by the interchange law.

\smallskip

\noindent\emph{(2) The criterion of Tommasini (\ref{Tommasini criterion}).} The classical sufficient conditions of Pronk are not satisfied by $\mathrm{Sh}$, so \cite{Julia} uses the criterion \textbf{B1}--\textbf{B5} of Tommasini. In the present situation: \textbf{B1} (essential surjectivity) holds because every topos of $\mathscr{S}$ is equivalent to a $\mathrm{Sh}(C,J)$ with $(C,J)$ a standard site, and $\mathscr{S}$ is closed under equivalence; \textbf{B2} and \textbf{B3} (fullness up to fractions) are again the Roof Theorem, applied to an equivalence $e$ (for \textbf{B2}) and to an arbitrary geometric morphism (for \textbf{B3}); \textbf{B4} and \textbf{B5} (faithfulness and fullness on $2$-morphisms, up to fractions) are even true \emph{without} passing to a fraction, by the local full faithfulness (\ref{Local full faithfulness}).

\smallskip

\noindent\emph{(3) What changes from the linear case.} The linear proof uses the generalized Gabriel--Popescu theorem of Lowen to build the site $D$ of the roof and to show that $C\rightarrow D$ is an equivalence of the categories of sheaves. For topoi this step is replaced by the Comparison Lemma of SGA~4 (Exp.~III, 4.1): if $D$ is a small full subcategory of $\mathrm{Sh}(C,J)$ which is closed under finite limits and contains $\mathrm{y}_{J}(C)$, then, with the topology $Q$ of the epimorphic families, $(D,Q)$ is a standard site and the corestriction $C\rightarrow D$ is a Morita-equivalence. This is the content of the last assertion of the Roof Theorem (\ref{Roof Theorem}), whose proof is the verification that the corestriction of $\varphi^{\ast}\mathrm{y}_{J'}$ is a morphism of sites (it is exact, since $\varphi^{\ast}$ is; and continuous, since $\varphi^{\ast}$ preserves epimorphic families). Finally, the hypothesis on $\mathscr{S}$ is used only through the closure under equivalence: the sites $(D,Q)$ built in the proofs all present topoi equivalent to one already in the diagram, so that they stay in $\mathrm{Site}_{\mathscr{S}}$. In particular, Theorem~\ref{Julia} holds for $\mathscr{S}=\mathrm{Top}$, $\mathrm{Top}_{\mathrm{p}}$ and $\mathrm{Top}_{\mathrm{cat}}$, with no condition of pointfulness: the points enter only in Section~\ref{Uniqueness}.

\bigskip

\section{Uniqueness of topological derivator extensions}\label{Uniqueness}

In this section, $\mathscr{S}$ is a domain. I prove that the pointwise-local topological extensions of a categorical prederivator are essentially unique (Theorem~\ref{Main Theorem} and Corollary~\ref{Uniqueness of top der ext}); in particular, so are the geometric-local ones, and, on the domain $\mathrm{Top}_{\mathrm{cat}}$, the local ones, i.e., the topological derivators (\ref{Local prederivators}, \ref{Semi-derivators are pointwise-local}), whenever they exist. The proof for the pointwise-local ones is the one given below; the passage from the other notions to the pointwise-local one is entirely contained in (\ref{Semi-derivators are pointwise-local}). The strategy is the following. First, I show that, for a pointwise-local prederivator, the local equivalences of a standard small site are detected by the inverse images of the \emph{points} of the presheaf topos, and that these inverse images are expressed, by a formula which is available at the level of the $2$-category of topoi (\ref{Fundamental formula for points}), in terms of the categorical restriction alone. Then, a co-exact morphism between the categorical restrictions induces a morphism of co-prederivators on standard small sites (\emph{passage to small sites}), which respects the local equivalences. Finally, the bilocalization theorem (\ref{Julia}) allows to descend it to $\mathscr{S}$.

\subsubsection*{Local equivalences and points}

\begin{definition}\label{tau-local points and equivalences}
	Let $\tau: X \rightarrow E$ be a geometric immersion of $\mathscr{S}$. A point $\xi$ of $E$ is called $\tau$-\emph{local} when it factors through $\tau$, i.e., $\xi \cong \tau\zeta$ for some point $\zeta$ of $X$. For a topological prederivator $\mathbf{D}$, a morphism $f$ of $\mathbf{D}(E)$ is called a $\tau$-\emph{local equivalence} when $\tau^{\ast}(f)$ is an isomorphism of $\mathbf{D}(X)$.
\end{definition}

\begin{proposition}\label{Char local equiv}
	Let $\mathbf{D}$ be a pointwise-local topological prederivator, and $\tau: X \rightarrow E$ a geometric immersion of $\mathscr{S}$. For every morphism $f$ of $\mathbf{D}(E)$, the following conditions are equivalent:
	\begin{enumerate}
		\item $f$ is a $\tau$-local equivalence;
		\item $f_{\xi}$ is an isomorphism of $\mathbf{D}(P)$ for every $\tau$-local point $\xi$ of $E$.
	\end{enumerate}
\end{proposition}

\begin{proof}
	For every point $\zeta$ of $X$, the compositional isomorphism of $\mathbf{D}$ gives $\zeta^{\ast}\tau^{\ast}(f) \cong (\tau\zeta)^{\ast}(f) = f_{\tau\zeta}$. Since $\mathbf{D}$ is pointwise conservative, we obtain the chain of equivalences:
	\begin{align*}
		f \text{ is a } \tau\text{-local equivalence} & \iff \tau^{\ast}(f) \text{ is invertible} && \text{(definition)} \\
		& \iff \zeta^{\ast}\tau^{\ast}(f) \text{ is invertible for every point } \zeta \text{ of } X && \text{(pointwise conservativity (\ref{Pointwise conservativity}) for } X) \\
		& \iff f_{\tau\zeta} \text{ is invertible for every point } \zeta \text{ of } X && \text{(isomorphism above)} \\
		& \iff f_{\xi} \text{ is invertible for every } \tau\text{-local point } \xi \text{ of } E && \text{(definition)},
	\end{align*}
	where I used that $f_{\xi} \cong f_{\xi'}$ whenever $\xi \cong \xi'$.
	
\end{proof}

\begin{corollary}\label{Char local equiv Topcat}
	Let $\mathbf{D}$ be a normal topological prederivator which is local if $\mathscr{S} = \mathrm{Top}_{\mathrm{cat}}$, and geometric-local in general. Then $\mathbf{D}$ is pointwise-local, so that (\ref{Char local equiv}) holds for $\mathbf{D}$ and every geometric immersion $\tau: X \rightarrow E$ of $\mathscr{S}$.
\end{corollary}

\begin{proof}
	This is (\ref{Semi-derivators are pointwise-local}), (2) and (1) respectively.
\end{proof}

\subsubsection*{The points of a categorical topos}

\begin{aforisma}\label{Points of presheaf topoi}
	Let $C$ be a small category and $\xi: P \rightarrow \widehat{C}$ a point. By (\ref{Flat functors}), $\xi^{\ast}$ is determined by the flat functor $F_{\xi} =_{df} \xi^{\ast}\mathrm{h}_{C}: C \rightarrow P$. Let $I_{\xi}$ be the category of elements of $F_{\xi}$: its objects are the pairs $(x,s)$ with $x \in \mathrm{Ob}(C)$ and $s \in F_{\xi}(x)$, and an arrow $(x,s) \rightarrow (x',s')$ is an arrow $f: x \rightarrow x'$ of $C$ with $F_{\xi}(f)(s) = s'$. Let
	$$ q_{\xi}: I_{\xi} \longrightarrow C, \quad (x,s) \mapsto x, \qquad p_{\xi}: I_{\xi} \longrightarrow e $$
	be the canonical functors. Since $F_{\xi}$ is flat, $I_{\xi}^{o}$ is filtered. Consequently, the restriction $(p_{\xi})^{\ast}: P \rightarrow \widehat{I_{\xi}}$ (constant presheaf functor) has a left adjoint
	$$ (p_{\xi})_{!}: \widehat{I_{\xi}} \longrightarrow P, \qquad G \mapsto \varinjlim_{(x,s) \in I_{\xi}^{o}}G(x,s), $$
	which commutes with finite projective limits because filtered inductive limits commute with them in $P$: this means that $p_{\xi}$ is flat. By (\ref{Flat functors}) applied to $p_{\xi}$, we obtain a geometric morphism
	$$ \sigma_{\xi} =_{df} (p_{\xi})^{\natural}: P \longrightarrow \widehat{I_{\xi}}, \qquad (\sigma_{\xi})^{\ast} = (p_{\xi})_{!}, \quad (\sigma_{\xi})_{\ast} = (p_{\xi})^{\ast}, $$
	which is left adjoint to $\widehat{p_{\xi}}: \widehat{I_{\xi}} \rightarrow P$ in $\mathrm{Top}$: $\sigma_{\xi} \dashv \widehat{p_{\xi}}$.
\end{aforisma}

\begin{lemma}\label{Lemma flat homological image}
	Let $\mathbf{D}$ be a topological prederivator and $u: A \rightarrow B$ a flat functor between small categories. Then the functor $u^{\ast}: \mathbf{D}_{\mathrm{Cat}}(B) \rightarrow \mathbf{D}_{\mathrm{Cat}}(A)$ admits a left adjoint
	$$ u_{!}: \mathbf{D}_{\mathrm{Cat}}(A) \longrightarrow \mathbf{D}_{\mathrm{Cat}}(B), $$
	which is the functor $(u^{\natural})^{\ast}: \mathbf{D}(\widehat{A}) \rightarrow \mathbf{D}(\widehat{B})$.
\end{lemma}

\begin{proof}
	By (\ref{Flat functors}), $u^{\natural} \dashv \widehat{u}$ in $\mathrm{Top}$, hence in $\mathscr{S}$, and (\ref{Adj propo direct images}) gives $(u^{\natural})^{\ast} \dashv (\widehat{u})^{\ast} = u^{\ast}$.
\end{proof}

The following formula is the heart of this section. It says that the inverse image of a point of a categorical topos is the composite of a restriction and of an inductive limit over a filtered category, and that this decomposition is already visible in the $2$-category of topoi.

\begin{proposition}\label{Fundamental formula for points}
	Let $C$ be a small category and $\xi$ a point of $\widehat{C}$.
	\begin{enumerate}
		\item (\emph{Nude case}) There are canonical isomorphisms of functors from $\widehat{C}$ to $P$,
		$$ \xi^{\ast} \cong (p_{\xi})_{!}(q_{\xi})^{\ast} \cong (\sigma_{\xi})^{\ast}(\widehat{q_{\xi}})^{\ast}, $$
		so that $\xi \cong \widehat{q_{\xi}}\circ\sigma_{\xi}$, i.e., the following diagram of geometric morphisms is essentially commutative:
		\[
		\xymatrix@C+2pc@R+1pc{
			P \ar[r]^-{\sigma_{\xi}} \ar[dr]_{\xi} & \widehat{I_{\xi}} \ar[d]^{\widehat{q_{\xi}}} \\
			& \widehat{C}
		}
		\qquad \text{with} \qquad \sigma_{\xi} \dashv \widehat{p_{\xi}}.
		\]
		\item For every topological prederivator $\mathbf{D}$, there is a canonical isomorphism of functors from $\mathbf{D}_{\mathrm{Cat}}(C)$ to $\mathbf{D}(P)$,
		$$ \xi^{\ast} \cong (p_{\xi})_{!}(q_{\xi})^{\ast}, $$
		where $(p_{\xi})_{!}$ is the left adjoint of $(p_{\xi})^{\ast}: \mathbf{D}_{\mathrm{Cat}}(e) \rightarrow \mathbf{D}_{\mathrm{Cat}}(I_{\xi})$ given by (\ref{Lemma flat homological image}).
	\end{enumerate}
\end{proposition}

\begin{proof}
	(1) Both $\xi^{\ast}$ and $(p_{\xi})_{!}(q_{\xi})^{\ast}$ commute with inductive limits. Since $\widehat{C}$ is the free completion of $C$ under inductive limits, such functors are determined, up to canonical isomorphism, by their restriction to $C$ along the Yoneda functor. Now, by definition of $F_{\xi}$ and of its category of elements, the density of the Yoneda embedding gives, naturally in $x \in \mathrm{Ob}(C)$:
	\begin{align*}
		F_{\xi}(x) & \cong \varinjlim_{(x',s) \in I_{\xi}^{o}}\mathrm{Hom}_{C}(x',x) && \text{(density of the Yoneda functor)} \\
		& = \varinjlim_{(x',s) \in I_{\xi}^{o}}\mathrm{h}_{C}(x)(x') && \text{(definition of $\mathrm{h}_{C}$)} \\
		& = (p_{\xi})_{!}\big(\mathrm{h}_{C}(x)\circ q_{\xi}^{o}\big) = (p_{\xi})_{!}(q_{\xi})^{\ast}\mathrm{h}_{C}(x) && \text{(definitions of $(p_{\xi})_{!}$ and $(q_{\xi})^{\ast}$)}.
	\end{align*}
	Hence $\xi^{\ast}\mathrm{h}_{C} = F_{\xi} \cong (p_{\xi})_{!}(q_{\xi})^{\ast}\mathrm{h}_{C}$, and so $\xi^{\ast} \cong (p_{\xi})_{!}(q_{\xi})^{\ast}$. On the other hand, $(\sigma_{\xi})^{\ast} = (p_{\xi})_{!}$ by (\ref{Points of presheaf topoi}) and $(\widehat{q_{\xi}})^{\ast} = (q_{\xi})^{\ast}$, so $\xi^{\ast} \cong (\sigma_{\xi})^{\ast}(\widehat{q_{\xi}})^{\ast} = (\widehat{q_{\xi}}\sigma_{\xi})^{\ast}$. A natural isomorphism between inverse images is the same thing as an invertible geometric natural transformation, so $\xi \cong \widehat{q_{\xi}}\circ\sigma_{\xi}$.

	(2) The invertible geometric natural transformation $\xi \cong \widehat{q_{\xi}}\sigma_{\xi}$ of (1) is sent by $\mathbf{D}$ to a natural isomorphism, and $\mathbf{D}$ is compatible with composition. Therefore
	\begin{align*}
		\xi^{\ast} & \cong (\widehat{q_{\xi}}\,\sigma_{\xi})^{\ast} && \text{(image of $\xi \cong \widehat{q_{\xi}}\sigma_{\xi}$)} \\
		& \cong (\sigma_{\xi})^{\ast}(\widehat{q_{\xi}})^{\ast} && \text{(compositional isomorphism $\mathsf{c}$ of $\mathbf{D}$)} \\
		& \cong (p_{\xi})_{!}(q_{\xi})^{\ast} && \text{($(\sigma_{\xi})^{\ast} = ((p_{\xi})^{\natural})^{\ast} \cong (p_{\xi})_{!}$ by (\ref{Lemma flat homological image}))}. \qedhere
	\end{align*}
\end{proof}

\begin{corollary}\label{Local equiv presentation pointwise}
	Let $\mathbf{D}$ be a pointwise-local topological prederivator and $(C,J)$ a standard small site of $\mathrm{Site}_{\mathscr{S}}$. For a morphism $f$ of $\mathbf{D}_{\mathrm{Cat}}(C)$, the following conditions are equivalent:
	\begin{enumerate}
		\item $f$ is a $J$-\emph{local equivalence}, i.e., $(\tau_{J})^{\ast}(f)$ is an isomorphism, where $\tau_{J}: \mathrm{Sh}(C,J) \rightarrow \widehat{C}$ is the canonical geometric immersion;
		\item for every $J$-local point $\xi$ of $\widehat{C}$, the arrow $(p_{\xi})_{!}(q_{\xi})^{\ast}(f)$ is an isomorphism of $\mathbf{D}(P)$.
	\end{enumerate}
\end{corollary}

\begin{proof}
	By (\ref{Char local equiv}) applied to $\tau_{J}$, $f$ is a $J$-local equivalence precisely when $f_{\xi}$ is an isomorphism for every $J$-local point $\xi$, and, by (\ref{Fundamental formula for points}), $f_{\xi} \cong (p_{\xi})_{!}(q_{\xi})^{\ast}(f)$.
\end{proof}

\subsubsection*{Passage to small sites}

\begin{aforisma}\label{Commutative square morphism of sites}
	Let $u: (C',J') \rightarrow (C,J)$ be a morphism of $\mathrm{Site}_{\mathscr{S}}$, and $t_{J}: (C,\top_{C}) \rightarrow (C,J)$, $t_{J'}: (C',\top_{C'}) \rightarrow (C',J')$ the identity morphisms, so that $\mathrm{Sh}(t_{J}) = \tau_{J}$ and $\mathrm{Sh}(t_{J'}) = \tau_{J'}$. The commutative square of $\mathrm{Site}_{\mathscr{S}}$
	\[
	\xymatrix{
		(C',\top_{C'}) \ar[rr]^{u} \ar[d]_{t_{J'}} & & (C,\top_{C}) \ar[d]^{t_{J}} \\
		(C',J') \ar[rr]_{u} & & (C,J)
	}
	\]
	is sent by $\mathrm{Sh}$ to an essentially commutative square of topoi
	\[
	\xymatrix{
		\mathrm{Sh}(C,J) \ar[r]^{\mathrm{Sh}(u)} \ar[d]_{\tau_{J}} & \mathrm{Sh}(C',J') \ar[d]^{\tau_{J'}} \\
		\widehat{C} \ar[r]_{u^{\natural}} \ar@{}[ur]|{\theta_{u}} & \widehat{C'}
	}
	\]
	where the geometric natural isomorphism $\theta_{u} =_{df} \gamma(u,t_{J})\gamma(t_{J'},u)^{-1}: \tau_{J'}\mathrm{Sh}(u) \Rightarrow u^{\natural}\tau_{J}$ is the composite of the two coherence isomorphisms of the $2$-functor $\mathrm{Sh}$ attached to the pairs of consecutive morphisms $(t_{J'},u)$ and $(u,t_{J})$. These isomorphisms organize $\tau$ into a morphism of $2$-functors $\mathpzc{S}: \mathrm{PSh} \Rightarrow \mathrm{Sh}$.
\end{aforisma}

\begin{aforisma}\label{D tilde, D hat}
	Let $\mathbf{D}$ be a topological prederivator. The two co-prederivators of domain $\mathrm{Site}_{\mathscr{S}}$
	$$ \widetilde{\mathbf{D}} =_{df} \mathbf{D}\,\mathrm{Sh}, \qquad \widehat{\mathbf{D}} =_{df} \mathbf{D}\,\mathrm{PSh} $$
	are described as follows: $\widetilde{\mathbf{D}}(C,J) = \mathbf{D}(\mathrm{Sh}(C,J))$ and $\widetilde{\mathbf{D}}(u) = \mathrm{Sh}(u)^{\ast}$; on the other hand, $\widehat{\mathbf{D}}(C,J) = \mathbf{D}(\widehat{C}) = \mathbf{D}_{\mathrm{Cat}}(C)$ and, for $u: (C',J') \rightarrow (C,J)$, by (\ref{Lemma flat homological image}),
	$$ \widehat{\mathbf{D}}(u) = (u^{\natural})^{\ast} = u_{!}: \mathbf{D}_{\mathrm{Cat}}(C') \longrightarrow \mathbf{D}_{\mathrm{Cat}}(C). $$
	The morphism $\mathpzc{S}$ of (\ref{Commutative square morphism of sites}) gives a morphism of co-prederivators
	$$ \mathpzc{T}: \widehat{\mathbf{D}} \longrightarrow \widetilde{\mathbf{D}}, \qquad \mathpzc{T}_{(C,J)} = (\tau_{J})^{\ast}, $$
	whose coherence isomorphism at $u$ is the one induced by $\theta_{u}$.
\end{aforisma}

\begin{lemma}\label{D hat respects local equivalences}
	For every morphism $u: (C',J') \rightarrow (C,J)$ of $\mathrm{Site}_{\mathscr{S}}$, the functor $\widehat{\mathbf{D}}(u): \mathbf{D}_{\mathrm{Cat}}(C') \rightarrow \mathbf{D}_{\mathrm{Cat}}(C)$ sends $J'$-local equivalences to $J$-local equivalences.
\end{lemma}

\begin{proof}
	Applying $\mathbf{D}$ to the square of (\ref{Commutative square morphism of sites}), we obtain an essentially commutative square of categories
	\[
	\xymatrix{
		\mathbf{D}(\widehat{C'}) \ar[r]^{(u^{\natural})^{\ast}} \ar[d]_{(\tau_{J'})^{\ast}} & \mathbf{D}(\widehat{C}) \ar[d]^{(\tau_{J})^{\ast}} \\
		\mathbf{D}(\mathrm{Sh}(C',J')) \ar[r]_{\mathrm{Sh}(u)^{\ast}} & \mathbf{D}(\mathrm{Sh}(C,J)).
	}
	\]
	If $f$ is a $J'$-local equivalence, then $\mathrm{Sh}(u)^{\ast}(\tau_{J'})^{\ast}(f)$ is an isomorphism, and, by the isomorphism $(\tau_{J})^{\ast}(u^{\natural})^{\ast}(f) \cong \mathrm{Sh}(u)^{\ast}(\tau_{J'})^{\ast}(f)$ given by the square, $(\tau_{J})^{\ast}\widehat{\mathbf{D}}(u)(f)$ is an isomorphism: $\widehat{\mathbf{D}}(u)(f)$ is a $J$-local equivalence.
\end{proof}

By (\ref{D hat respects local equivalences}), the classes $\mathrm{L}_{(C,J)}$ of $J$-local equivalences of $\widehat{\mathbf{D}}(C,J)$ form a localizer co-prederivator $(\widehat{\mathbf{D}},\mathrm{L})$, in the dual sense of (\ref{Localizer prederivator}) and (\ref{Remark localizer co-prederivators}), and I denote by $\mathrm{L}^{-1}\widehat{\mathbf{D}}$ the localized co-prederivator, with $\ell: \widehat{\mathbf{D}} \rightarrow \mathrm{L}^{-1}\widehat{\mathbf{D}}$ the strict morphism of the localizing functors.

\begin{corollary}\label{Univ equiv E}
	For every pointwise-local topological prederivator $\mathbf{D}$ there is a unique morphism of co-prederivators $\mathpzc{E}: \mathrm{L}^{-1}\widehat{\mathbf{D}} \rightarrow \widetilde{\mathbf{D}}$ with $\mathpzc{T} = \mathpzc{E}\ell$, and $\mathpzc{E}$ is an equivalence of co-prederivators.
\end{corollary}

\begin{proof}
	Each $\mathpzc{T}_{(C,J)} = (\tau_{J})^{\ast}$ inverts the $J$-local equivalences by definition, so the first assertion is the universal property (\ref{Univ property localized preder}) (dual form). By the first condition of (\ref{Pointwise-local topological prederivator}), $(\tau_{J})^{\ast}$ is a localization, whose class of inverted arrows is $\mathrm{L}_{(C,J)}$; by (\ref{Localization functors}), each component $\mathpzc{E}_{(C,J)}: \mathrm{L}_{(C,J)}^{-1}\mathbf{D}_{\mathrm{Cat}}(C) \rightarrow \mathbf{D}(\mathrm{Sh}(C,J))$ is an equivalence of categories.
\end{proof}

\begin{lemma}\label{F hat is a morphism of localizer co-prederivators}
	Let $\mathbf{D}$ and $\mathbf{D}'$ be pointwise-local topological prederivators and $\mathpzc{F}: \mathbf{D}_{\mathrm{Cat}} \rightarrow \mathbf{D}'_{\mathrm{Cat}}$ a co-exact morphism of prederivators. Then the family $\widehat{\mathpzc{F}}_{(C,J)} =_{df} \mathpzc{F}_{C}$, $(C,J) \in \mathrm{Ob}(\mathrm{Site}_{\mathscr{S}})$, defines a morphism of co-prederivators $\widehat{\mathpzc{F}}: \widehat{\mathbf{D}} \rightarrow \widehat{\mathbf{D}}'$, and:
	\begin{enumerate}
		\item $\widehat{\mathpzc{F}}$ is a morphism of localizer co-prederivators from $(\widehat{\mathbf{D}},\mathrm{L})$ to $(\widehat{\mathbf{D}}',\mathrm{L}')$;
		\item if $\mathpzc{F}$ is an equivalence, a morphism $f$ of $\mathbf{D}_{\mathrm{Cat}}(C)$ is a $J$-local equivalence precisely when $\mathpzc{F}_{C}(f)$ is a $J$-local equivalence.
	\end{enumerate}
\end{lemma}

\begin{proof}
	The coherence isomorphism of $\widehat{\mathpzc{F}}$ at $u$ is the exchange transformation $\lambda_{\mathpzc{F},u}: u_{!}\mathpzc{F}_{C'} \Rightarrow \mathpzc{F}_{C}u_{!}$ of (\ref{Direct images of gammas}), which exists because $u$ is flat (\ref{Lemma flat homological image}), and is invertible because $\mathpzc{F}$ is co-exact; the coherence conditions are inherited from those of $\mathpzc{F}$ by adjunction. Now let $\xi$ be a point of $\widehat{C}$. By (\ref{Fundamental formula for points}) for $\mathbf{D}'$ and $\mathbf{D}$, and since $\mathpzc{F}$ is a morphism of prederivators and co-exact, we have the chain of canonical isomorphisms
	\begin{align*}
		\xi^{\ast}\mathpzc{F}_{C} & \cong (p_{\xi})_{!}(q_{\xi})^{\ast}\mathpzc{F}_{C} && \text{(\ref{Fundamental formula for points}) for } \mathbf{D}' \\
		& \cong (p_{\xi})_{!}\mathpzc{F}_{I_{\xi}}(q_{\xi})^{\ast} && \text{($\gamma_{\mathpzc{F},q_{\xi}}$, since $\mathpzc{F}$ is a morphism of prederivators)} \\
		& \cong \mathpzc{F}_{e}(p_{\xi})_{!}(q_{\xi})^{\ast} && \text{($\lambda_{\mathpzc{F},p_{\xi}}$, co-exactness of $\mathpzc{F}$)} \\
		& \cong \mathpzc{F}_{e}\xi^{\ast} && \text{(\ref{Fundamental formula for points}) for } \mathbf{D}.
	\end{align*}
	The two facts used in the middle are summarized by the vertical composition of the essentially commutative squares
	\[
	\xymatrix{
		\mathbf{D}_{\mathrm{Cat}}(C) \ar[r]^{\mathpzc{F}_{C}} \ar[d]_{(q_{\xi})^{\ast}} & \mathbf{D}'_{\mathrm{Cat}}(C) \ar[d]^{(q_{\xi})^{\ast}} \\
		\mathbf{D}_{\mathrm{Cat}}(I_{\xi}) \ar[r]^{\mathpzc{F}_{I_{\xi}}} \ar[d]_{(p_{\xi})_{!}} \ar@{}[ur]|{\gamma_{\mathpzc{F},q_{\xi}}} & \mathbf{D}'_{\mathrm{Cat}}(I_{\xi}) \ar[d]^{(p_{\xi})_{!}} \\
		\mathbf{D}(P) \ar[r]_{\mathpzc{F}_{e}} \ar@{}[ur]|{\lambda_{\mathpzc{F},p_{\xi}}} & \mathbf{D}'(P)
	}
	\]
	whose composite vertical arrows are the respective inverse images $\xi^{\ast}$. In particular, for every morphism $f$ of $\mathbf{D}_{\mathrm{Cat}}(C)$,
	$$ (\mathpzc{F}_{C}(f))_{\xi} \cong \mathpzc{F}_{e}(f_{\xi}). \eqno{(\ast)} $$
	Let $(C,J)$ be a standard small site of $\mathrm{Site}_{\mathscr{S}}$ and $f$ a morphism of $\mathbf{D}_{\mathrm{Cat}}(C)$. If $f$ is a $J$-local equivalence, then $f_{\xi}$ is an isomorphism for every $J$-local point $\xi$, by (\ref{Char local equiv}) for $\mathbf{D}$; by $(\ast)$, so is $(\mathpzc{F}_{C}(f))_{\xi}$, and (\ref{Char local equiv}) for $\mathbf{D}'$ shows that $\mathpzc{F}_{C}(f)$ is a $J$-local equivalence. This proves (1). Conversely, if $\mathpzc{F}$ is an equivalence and $\mathpzc{F}_{C}(f)$ is a $J$-local equivalence, then $(\mathpzc{F}_{C}(f))_{\xi}$ is an isomorphism for every $J$-local point $\xi$, hence so is $\mathpzc{F}_{e}(f_{\xi})$ by $(\ast)$; as $\mathpzc{F}_{e}$ is an equivalence, it reflects isomorphisms, so $f_{\xi}$ is an isomorphism for every $J$-local $\xi$, i.e., $f$ is a $J$-local equivalence by (\ref{Char local equiv}). This proves (2).
\end{proof}

\begin{proposition}\label{Ext D tilde}
	Let $\mathbf{D}$ and $\mathbf{D}'$ be pointwise-local topological prederivators. Every co-exact morphism of prederivators $\mathpzc{F}: \mathbf{D}_{\mathrm{Cat}} \rightarrow \mathbf{D}'_{\mathrm{Cat}}$ yields a morphism of co-prederivators $\widetilde{\mathpzc{F}}: \widetilde{\mathbf{D}} \rightarrow \widetilde{\mathbf{D}}'$ of domain $\mathrm{Site}_{\mathscr{S}}$, and if $\mathpzc{F}$ is an equivalence, then $\widetilde{\mathpzc{F}}$ is an equivalence.
\end{proposition}

\begin{proof}
	By (\ref{F hat is a morphism of localizer co-prederivators}) (1) and the universal property of the localized co-prederivators (\ref{Locazied morphism of prederivators}), $\widehat{\mathpzc{F}}$ induces a unique morphism $\overline{\mathpzc{F}}: \mathrm{L}^{-1}\widehat{\mathbf{D}} \rightarrow (\mathrm{L}')^{-1}\widehat{\mathbf{D}}'$ with $\overline{\mathpzc{F}}\ell = \ell'\widehat{\mathpzc{F}}$. By (\ref{Univ equiv E}), we have equivalences $\mathpzc{E}: \mathrm{L}^{-1}\widehat{\mathbf{D}} \rightarrow \widetilde{\mathbf{D}}$ and $\mathpzc{E}': (\mathrm{L}')^{-1}\widehat{\mathbf{D}}' \rightarrow \widetilde{\mathbf{D}}'$, and we put $\widetilde{\mathpzc{F}} =_{df} \mathpzc{E}'\overline{\mathpzc{F}}\mathpzc{E}^{-1}$, where $\mathpzc{E}^{-1}$ is a quasi-inverse of $\mathpzc{E}$. If $\mathpzc{F}$ is an equivalence, then $\widehat{\mathpzc{F}}$ is an equivalence of co-prederivators, the classes $\mathrm{L}_{(C,J)}$ and $\mathrm{L}'_{(C,J)}$ are classes of weak equivalences (they are the classes of arrows inverted by a functor), and $f \in \mathrm{L}_{(C,J)}$ precisely when $\widehat{\mathpzc{F}}_{(C,J)}(f) \in \mathrm{L}'_{(C,J)}$ by (\ref{F hat is a morphism of localizer co-prederivators}) (2). Then, by (\ref{Equiv of localizer preder --> Equiv localized preder}) (dual form), $\overline{\mathpzc{F}}$ is an equivalence, and so is $\widetilde{\mathpzc{F}}$.
\end{proof}

\subsubsection*{The uniqueness theorem}

\begin{theorem}\label{Main Theorem}
	Let $\mathbf{D}$ and $\mathbf{D}'$ be pointwise-local topological prederivators. Every co-exact morphism of prederivators $\mathpzc{F}: \mathbf{D}_{\mathrm{Cat}} \rightarrow \mathbf{D}'_{\mathrm{Cat}}$ yields a morphism of topological prederivators
	$$ \mathpzc{F}_{\mathrm{Top}}: \mathbf{D} \longrightarrow \mathbf{D}'. $$
	If, moreover, $\mathpzc{F}$ is an equivalence, then $\mathpzc{F}_{\mathrm{Top}}$ is an equivalence of prederivators.
\end{theorem}

\begin{proof}
	By (\ref{Julia}), composition with $\mathrm{Sh}$ is an equivalence of $2$-categories
	$$ Q: \mathrm{Pr}(\mathscr{S}) = [\mathscr{S}^{o},\mathrm{CAT}] \longrightarrow [\mathrm{Site}_{\mathscr{S}},\mathrm{CAT}]_{\mathsf{W}}, \qquad \mathbf{E} \mapsto \mathbf{E}\,\mathrm{Sh}. $$
	Now $\widetilde{\mathbf{D}} = \mathbf{D}\mathrm{Sh} = Q(\mathbf{D})$ and $\widetilde{\mathbf{D}}' = Q(\mathbf{D}')$, and, by (\ref{Ext D tilde}), $\mathpzc{F}$ induces a morphism $\widetilde{\mathpzc{F}}: \widetilde{\mathbf{D}} \rightarrow \widetilde{\mathbf{D}}'$ in $[\mathrm{Site}_{\mathscr{S}},\mathrm{CAT}]_{\mathsf{W}}$. As $Q$ is an equivalence, there is an essentially unique morphism of prederivators $\mathpzc{F}_{\mathrm{Top}}: \mathbf{D} \rightarrow \mathbf{D}'$ with $Q(\mathpzc{F}_{\mathrm{Top}}) \simeq \widetilde{\mathpzc{F}}$. If $\mathpzc{F}$ is an equivalence, then $\widetilde{\mathpzc{F}}$ is an equivalence by (\ref{Ext D tilde}), and since equivalences of $2$-categories reflect internal equivalences, $\mathpzc{F}_{\mathrm{Top}}$ is an equivalence.
\end{proof}

\begin{corollary}\label{Uniqueness of top der ext}
	Let $\mathbb{D}$ be a categorical prederivator and let $\mathbf{D}$, $\mathbf{D}'$ be two pointwise-local topological extensions of $\mathbb{D}$. Then $\mathbf{D}$ and $\mathbf{D}'$ are equivalent. In particular, the geometric-local extensions on a domain and the local ones, i.e., the topological derivator extensions, on $\mathrm{Top}_{\mathrm{cat}}$, as well as, more generally, the extensions which are pointwise conservative, satisfy (Dertop 3g) and for which $\varphi_{\ast}$ is fully faithful for every geometric immersion $\varphi$, are essentially unique, whenever they exist.
\end{corollary}

\begin{proof}
	Since $\mathbf{D}_{\mathrm{Cat}} \simeq \mathbb{D} \simeq \mathbf{D}'_{\mathrm{Cat}}$, there is an equivalence $\mathpzc{F}: \mathbf{D}_{\mathrm{Cat}} \rightarrow \mathbf{D}'_{\mathrm{Cat}}$, which is bi-exact by (\ref{Left adj coexact, Right adj exact, Equiv bi-exact}). By (\ref{Main Theorem}), $\mathpzc{F}$ extends to an equivalence $\mathpzc{F}_{\mathrm{Top}}: \mathbf{D} \rightarrow \mathbf{D}'$. The last assertion follows from (\ref{Semi-derivators are pointwise-local}).
	
\end{proof}

\section{Model categories and combinatorial model categories}\label{Model categories section}

In this section I recall the notions and the results on model categories that are used in the sequel: first the accessibility notions and the lifting properties, then model categories, Quillen adjunctions and combinatorial model categories, and, finally, the theorem of Cisinski asserting that every model category yields a derivator of domain $\mathrm{Cat}$, together with its refinement for combinatorial model categories due to Groth \cite{GrothAGT}. The reference for model categories is \cite{Hovey}; for accessibility, \cite{LP}. Nothing is new in this section.

\subsubsection*{Accessible and locally presentable categories}\label{Appendix accessible categories}

\begin{definition}\label{Accessible categories}
	Let $\kappa$ be a regular cardinal. A small category $I$ is called $\kappa$-\emph{filtered} when every subcategory of $I$ with fewer than $\kappa$ arrows has a cocone in $I$. An object $a$ of a category $E$ is called $\kappa$-\emph{presentable} when $\mathrm{Hom}_{E}(a,-)$ commutes with $\kappa$-filtered inductive limits. A category $E$ is $\kappa$-\emph{accessible} when it admits $\kappa$-filtered inductive limits and there is a small set of $\kappa$-presentable objects such that every object is a $\kappa$-filtered inductive limit of objects of this set; it is called \emph{accessible} if it is $\kappa$-accessible for some $\kappa$, and \emph{locally presentable} if, moreover, it is cocomplete. A functor between accessible categories is called \emph{accessible} when it commutes with $\kappa$-filtered inductive limits for some regular cardinal $\kappa$.
\end{definition}

Every Grothendieck topos is locally presentable, and so is the category of arrows $\Fl(E)$ of a locally presentable category $E$, as well as every category of functors $\underline{\mathrm{Hom}}(C,E)$ from a small category $C$ to $E$. See \cite{LP} (Chapter~1 and Chapter~2) and \cite{HC1}.

\begin{lemma}\label{Lemma accessible inverse image}
	Let $F: E \rightarrow E'$ be an accessible functor between accessible categories and let $E'' \subset E'$ be an accessible full subcategory closed under $\kappa$-filtered inductive limits in $E'$ for some $\kappa$. Then $F^{-1}(E'') \subset E$ is an accessible full subcategory, closed under $\kappa'$-filtered inductive limits in $E$ for $\kappa'$ large enough.
\end{lemma}

\begin{proof}
	This is the inverse image theorem \cite{LP} (Theorem 2.50): $F^{-1}(E'')$ is the pullback of the inclusion $E'' \hookrightarrow E'$ along $F$, hence it is accessible; taking $\kappa'$ larger than $\kappa$ and such that $F$ commutes with $\kappa'$-filtered inductive limits, it is closed under them.
\end{proof}

\begin{lemma}\label{Lemma accessible intersection}
	Let $E$ be an accessible category and $(E_{k})_{k \in K}$ a \emph{small} family of accessible full subcategories of $E$, each closed under $\kappa$-filtered inductive limits for a common $\kappa$. Then $\bigcap_{k}E_{k}$ is an accessible full subcategory of $E$, closed under $\kappa$-filtered inductive limits.
\end{lemma}

\begin{proof}
	See \cite{LP} (Proposition 2.34 and Theorem 2.43), after enlarging $\kappa$ so that $\kappa > |K|$ and all the $E_{k}$ are $\kappa$-accessible. Closedness under $\kappa$-filtered inductive limits is clear, since it holds for each $E_{k}$.
\end{proof}

\begin{aforisma}\label{Lifting classes}
	For a class $\mathcal{C}$ of arrows of a category $E$, I denote by $r(\mathcal{C})$ (resp. $l(\mathcal{C})$) the class of arrows $f$ of $E$ having the right (resp. left) lifting property with respect to every element of $\mathcal{C}$; that is, $f: U \rightarrow V$ lies in $r(\mathcal{C})$ when for every $c: K \rightarrow L$ in $\mathcal{C}$ and every commutative square, there is a diagonal filler:
	\[
	\xymatrix@C+2pc{
		K \ar[r] \ar[d]_{c} & U \ar[d]^{f} \\
		L \ar[r] \ar@{-->}[ru] & V.
	}
	\]
	I write $lr(\mathcal{C}) = l(r(\mathcal{C}))$.
\end{aforisma}

\begin{definition}\label{Model category}
	A \emph{model category} is a complete and cocomplete category $M$ endowed with three classes of arrows $\mathrm{W}$ (\emph{weak equivalences}), $\mathsf{Fib}$ (\emph{fibrations}) and $\mathsf{Cof}$ (\emph{cofibrations}) such that: $\mathrm{W}$ has the $2$ out of $3$ property; the three classes are closed under retracts; $\mathsf{Cof} = l(\mathsf{Fib}\cap\mathrm{W})$ and $\mathsf{Cof}\cap\mathrm{W} = l(\mathsf{Fib})$; and every arrow of $M$ factors as a cofibration followed by a trivial fibration, and as a trivial cofibration followed by a fibration, where ``trivial'' means ``belonging to $\mathrm{W}$''. Consequently, $\mathsf{Fib} = r(\mathsf{Cof}\cap\mathrm{W})$ and $\mathsf{Fib}\cap\mathrm{W} = r(\mathsf{Cof})$. The \emph{homotopy category} of $M$ is the localization $\mathrm{Ho}(M) = \mathrm{W}^{-1}M$ (\ref{Localization functors}). The \emph{opposite model category} $M^{o}$ has the same weak equivalences, with fibrations and cofibrations interchanged, and $\mathrm{Ho}(M^{o}) = \mathrm{Ho}(M)^{o}$.
\end{definition}

\begin{definition}\label{Quillen adjunction}
	An adjunction $\lambda: M \rightleftarrows N: \varrho$, $\lambda \dashv \varrho$, between model categories is a \emph{Quillen adjunction} when $\lambda$ respects the cofibrations and the trivial cofibrations or, equivalently (\ref{Lifting classes}), when $\varrho$ respects the fibrations and the trivial fibrations; $\lambda$ is then called a \emph{left Quillen functor} and $\varrho$ a \emph{right Quillen functor}. A Quillen adjunction induces an adjunction $\mathsf{L}\lambda \dashv \mathsf{R}\varrho$ between the homotopy categories, where $\mathsf{L}\lambda$ is computed on cofibrant objects and $\mathsf{R}\varrho$ on fibrant objects \cite{Hovey} (Section~1.3). If every object of $M$ is cofibrant and $\varrho$ respects all the weak equivalences, then $\mathsf{R}\varrho$ is induced by $\varrho$ after a fibrant replacement, and the co-unit of $\lambda\dashv\varrho$ at a fibrant object represents the co-unit of $\mathsf{L}\lambda \dashv \mathsf{R}\varrho$. A functor $F: M \rightarrow N$ is called a \emph{tight Quillen functor} when it is at the same time a right Quillen functor (with respect to a left adjoint $\lambda$) and a left Quillen functor (with respect to a right adjoint $\varrho$).
\end{definition}

\begin{remark}
	The notion of tight Quillen functor is used in (\ref{Etale morphisms are tight}), where it is shown that the inverse images of \'etale morphisms of topoi have this property for the model structures of (\ref{Model structures W X Sigma}).
\end{remark}

\subsubsection*{Combinatorial model categories}

\begin{definition}\label{Combinatorial model categories}
	A model category $(E,\mathrm{W},\mathsf{Fib},\mathsf{Cof})$ is called \emph{combinatorial} when:
	\begin{enumerate}
		\item $E$ is locally presentable;
		\item there is a small set $I$ of arrows of $E$ such that $\mathsf{Cof} = \mathrm{cof}(I)$;
		\item there is a small set $J$ of arrows of $E$ such that $\mathsf{Cof}\cap\mathrm{W} = \mathrm{cof}(J)$.
	\end{enumerate}
	(Conditions (2) and (3) say that the model category is \emph{cofibrantly generated} \cite{Hovey} (Section~2.1).)
\end{definition}

\begin{aforisma}\label{Prederivator associated to a model category}
	Let $(M,\mathrm{W},\mathsf{Fib},\mathsf{Cof})$ be a model category. For a small category $A$, let $M(A) =_{df} \underline{\mathrm{Hom}}(A^{o},M)$, and let $\ell_{A}: M(A) \rightarrow \mathrm{W}_{A}^{-1}M(A)$ be the localization at the pointwise weak equivalences (\ref{Localization functors}). The assignment $A \mapsto \mathbb{D}_{M}(A) =_{df} \mathrm{W}_{A}^{-1}M(A)$, with the inverse images induced by the restrictions along $u^{o}$, is the prederivator of domain $\mathrm{Cat}$ associated to the localizer $(M,\mathrm{W})$ (\ref{Localization of a localizer prederivator}); it is characterized by the universal property (\ref{Univ property localized preder}). I call it the \emph{prederivator associated to the model category $M$} and denote it by $\mathbb{D}_{M}$ (\ref{Derivator of a model category}).
\end{aforisma}

\begin{theorem}\label{Every closed model category yields a derivator}
	\emph{(Cisinski)}. For every model category $(M,\mathrm{W},\mathsf{Fib},\mathsf{Cof})$ the prederivator $\mathbb{D}_{M}$ is a derivator of domain $\mathrm{Cat}$.
\end{theorem}

\begin{proof}
	This is essentially the main result of \cite{C1}; I only highlight the main steps and leave the details to the reader. First, by \cite{C1} (Lemme 2.6, p.~216), $\mathbb{D}_{M}$ satisfies (Der 1) in the form stated in (\ref{Derivator}), and not only in its usual finite form. Second, by \cite{C1} (Th\'eor\`eme 6.11, pp.~236--238), $\mathbb{D}_{M}$ is a weak left derivator (Terminology \ref{Terminology derivators}). Now the dual prederivator $(\mathbb{D}_{M})^{o}$ is canonically equivalent to the prederivator $\mathbb{D}_{M^{o}}$ associated to the opposite model category, which is again a model category (\ref{Model category}); hence $(\mathbb{D}_{M})^{o}$ is also a weak left derivator, i.e., $\mathbb{D}_{M}$ is a weak right derivator, and therefore a derivator (\ref{Dual prederivator}). See also \cite{Malts} and \cite{Groth}.
\end{proof}

\begin{remark}\label{Derivators of combinatorial model categories}
	For a combinatorial model category $M$, the direct images of $\mathbb{D}_{M}$ are the derived functors of the Kan extensions, for the projective and the injective model structures on the categories of diagrams (Groth, \cite{GrothAGT}, Theorem~1.32); this gives, in a completely formal way, that $\mathbb{D}_{M}$ is a derivator.
\end{remark}

\section{Locally presentable derivators}\label{Locally presentable derivators section}

This section recalls the definitions on locally presentable derivators and Cisinski model categories, and it establishes the characterization of the locally presentable derivators that is used in the next section. The model-theoretic and the accessibility notions are recalled in Section~\ref{Model categories section}.

\subsubsection*{Cisinski model categories}

For a class $S$ of arrows of a category, $r(S)$ denotes the class of arrows having the right lifting property with respect to all the elements of $S$; $\mathrm{mono}(E)$ denotes the class of monomorphisms of a topos $E$.

\begin{definition}\label{E-localizer}
	Let $E$ be a topos. A class $\mathrm{W}$ of arrows of $E$ is called an $E$-\emph{localizer} when it satisfies the following conditions:
	\begin{enumerate}
		\item $\mathrm{W}$ is a class of weak equivalences, i.e., it contains the isomorphisms and has the $2$ out of $3$ property;
		\item $r(\mathrm{mono}(E)) \subset \mathrm{W}$;
		\item $\mathrm{mono}(E) \cap \mathrm{W}$ is closed under direct images (pushouts) and transfinite compositions.
	\end{enumerate}
	When $E = \widehat{A}$ for a small category $A$, we say that $\mathrm{W}$ is an $A$-\emph{localizer}.
\end{definition}

\begin{theorem}\label{Cisinski model structure equivalence}
	\emph{(Cisinski, Smith)}---Let $E$ be a topos and $\mathrm{W}$ a class of arrows of $E$. The following conditions are equivalent:
	\begin{enumerate}
		\item $\mathrm{W}$ is an accessible $E$-localizer, i.e., an $E$-localizer which is an accessible full subcategory of the category $\Fl(E)$ of arrows of $E$;
		\item $\mathrm{W}$ is an $E$-localizer generated by a small set of arrows of $E$;
		\item there is a unique combinatorial model structure on $E$ for which $\mathrm{W}$ is the class of weak equivalences and the cofibrations are the monomorphisms.
	\end{enumerate}
\end{theorem}

\begin{proof}
	See \cite{Cistop} (Th\'eor\`eme 3.9, p.~68).
\end{proof}

A model category as in (3) will be called a \emph{Cisinski model category}. Every object of a Cisinski model category is cofibrant, and its weak equivalences, as in any model category, are strongly saturated and closed under small coproducts. The class $\mathrm{W}_{\widehat{A}}$ of the \emph{local $\infty$-equivalences} (Illusie equivalences), i.e., of the levelwise weak homotopy equivalences, of $\mathbf{S}(\widehat{A})$, the category of simplicial presheaves on $A$, is an accessible $A$-localizer, and the associated Cisinski model category is the \emph{Illusie--Joyal model category} $(\mathbf{S}(\widehat{A}),\mathrm{W}_{\widehat{A}})$. An $A$-localizer need not contain $\mathrm{W}_{\widehat{A}}$; the localizers considered below always do, and this is part of their definition.

\subsubsection*{Local presentations}

\begin{aforisma}\label{Local presentation recalled}
	A categorical derivator is called \emph{locally presentable} when it is equivalent to the derivator associated to a combinatorial model category. By a theorem of Dugger (\cite{Dugger}, Theorem 6.3, p.~189), every combinatorial model category is Quillen equivalent to a left Bousfield localization of the Illusie--Joyal model category $(\mathbf{S}(\widehat{A}),\mathrm{W}_{\widehat{A}})$, for some small category $A$, along a small set $\varSigma$ of arrows of $\mathbf{S}(\widehat{A})$. A \emph{local presentation} of a locally presentable derivator $\mathbb{D}$ is a pair $(A,\varSigma)$, formed by a small category $A$ and a small set $\varSigma$ of arrows of $\mathbf{S}(\widehat{A})$, such that $\mathbb{D}$ is equivalent to the derivator associated to the left localization of $(\mathbf{S}(\widehat{A}),\mathrm{W}_{\widehat{A}})$ along $\varSigma$.

	As follows from the theory of Cisinski \cite{Cistop} \cite{CisBook}, the class of weak equivalences of this left localization is the $\mathbf{S}(\widehat{A})$-localizer generated by $\mathrm{W}_{\widehat{A}}$ and $\varSigma$; I denote it by $\mathrm{W}_{\varSigma}$. It is accessible, since it is generated by a small set, and, by (\ref{Cisinski model structure equivalence}), $(\mathbf{S}(\widehat{A}),\mathrm{W}_{\varSigma})$ is a Cisinski model category, which is the left localization of $(\mathbf{S}(\widehat{A}),\mathrm{W}_{\widehat{A}})$ along $\varSigma$. I denote by $\mathbb{D}_{(A,\varSigma)}$ its derivator (\ref{Derivator of a model category}). Thus $\mathbb{D} \simeq \mathbb{D}_{(A,\varSigma)}$ for every local presentation $(A,\varSigma)$ of $\mathbb{D}$.
\end{aforisma}

\begin{remark}\label{Notation W_X,Sigma}
	For an arbitrary topos $X$ one could consider the $\mathbf{S}_{A}(X)$-localizer \emph{generated} by the local $\infty$-equivalences and the arrows $1_{U}\times(p_{X})^{\ast}(\sigma)$, $\sigma \in \varSigma$, $U \in \mathrm{Ob}(X)$. In Section~\ref{Existence} I reserve the symbol $\mathrm{W}_{X,\varSigma}$, for a \emph{pointful} topos $X$, for the class defined through the points of $X$ (see (\ref{Pointwise Sigma-local equivalences})). The two definitions agree for $X = P$ (\ref{Basic properties of W X Sigma}), and the second one is the one that gives the construction of the topological extension on pointful topoi.
\end{remark}

\subsubsection*{Filtered inductive limits}

\begin{proposition}\label{W Sigma is stable under filtered inductive limits}
	$\mathrm{W}_{\varSigma}$ is stable under filtered inductive limits in the category of arrows of $\mathbf{S}(\widehat{A})$: if $(f_{i})_{i \in I}$ is a filtered inductive system of arrows of $\mathbf{S}(\widehat{A})$ with $f_{i} \in \mathrm{W}_{\varSigma}$ for every $i$, then $\varinjlim_{i}f_{i} \in \mathrm{W}_{\varSigma}$.
\end{proposition}

\begin{proof}
	Inductive limits in $\mathbf{S}(\widehat{A})$ are computed argument by argument, and, since the weak homotopy equivalences of simplicial sets are closed under filtered inductive limits, $\mathrm{W}_{\widehat{A}}$ is closed under filtered inductive limits. Since $\mathrm{W}_{\widehat{A}} \subset \mathrm{W}_{\varSigma}$ is an inclusion of two $A$-localizers, $\mathrm{W}_{\varSigma}$ is closed under filtered inductive limits, as proved in \cite{CisBook} (Proposition 3.4.12, p.~153).
\end{proof}

\begin{corollary}\label{W Sigma is closed under filtered colimits and accessible}
	$\mathrm{W}_{\varSigma}$ is an accessible full subcategory of the category $\Fl(\mathbf{S}(\widehat{A}))$ of arrows of $\mathbf{S}(\widehat{A})$, closed under filtered inductive limits.
\end{corollary}

\begin{proof}
	Immediate from (\ref{Cisinski model structure equivalence}) and (\ref{W Sigma is stable under filtered inductive limits}).
\end{proof}

\subsubsection*{Characterization of locally presentable derivators}

\begin{theorem}\label{Characterization of locally presentable derivators}
	For a categorical derivator $\mathbb{D}$, the following conditions are equivalent:
	\begin{enumerate}
		\item $\mathbb{D}$ is locally presentable, i.e., it is equivalent to the derivator of a combinatorial model category;
		\item $\mathbb{D}$ is equivalent to the derivator of a Cisinski model category $(\mathbf{S}(\widehat{A}),\mathrm{W})$, for some small category $A$ and some accessible $A$-localizer $\mathrm{W}$ containing $\mathrm{W}_{\widehat{A}}$;
		\item $\mathbb{D}$ admits a local presentation $(A,\varSigma)$, i.e., it is equivalent to the derivator of $(\mathbf{S}(\widehat{A}),\mathrm{W}_{\varSigma})$, the left localization of the Illusie--Joyal model category along a small set $\varSigma$ of arrows.
	\end{enumerate}
	Moreover, in (2) and (3) the class of weak equivalences is stable under filtered inductive limits, and it is a strongly saturated, accessible full subcategory of $\Fl(\mathbf{S}(\widehat{A}))$.
\end{theorem}

\begin{proof}
	(1) $\Rightarrow$ (3) is (\ref{Local presentation recalled}), i.e., the theorem of Dugger. (3) $\Rightarrow$ (2): by (\ref{Local presentation recalled}), $\mathrm{W}_{\varSigma}$ is an accessible $A$-localizer containing $\mathrm{W}_{\widehat{A}}$, and $(\mathbf{S}(\widehat{A}),\mathrm{W}_{\varSigma})$ is a Cisinski model category. (2) $\Rightarrow$ (1): a Cisinski model category is combinatorial, by (\ref{Cisinski model structure equivalence}) (3). The last assertion follows from (\ref{W Sigma is closed under filtered colimits and accessible}) and the strong saturation of weak equivalences of a model category.
\end{proof}

\begin{remark}\label{Presentation by Sigma}
	In the sequel, I always work with a local presentation $(A,\varSigma)$ of the given locally presentable derivator $\mathbb{D}$, and I write $\mathrm{W}_{\varSigma}$ for the weak equivalences of the Cisinski model category $(\mathbf{S}(\widehat{A}),\mathrm{W}_{\varSigma})$ presenting $\mathbb{D}$. All the results below depend only on the facts recorded in (\ref{Characterization of locally presentable derivators}): $\mathrm{W}_{\varSigma}$ is an accessible $\mathbf{S}(\widehat{A})$-localizer, containing $\mathrm{W}_{\widehat{A}}$, which is stable under filtered inductive limits and under small coproducts, and strongly saturated.
\end{remark}

\section{Existence of topological extensions on pointful topoi}\label{Existence}

Throughout this section, $\mathbb{D}$ is a locally presentable derivator, $(A,\varSigma)$ is a local presentation of $\mathbb{D}$ (\ref{Local presentation recalled}), and $\mathrm{W}_{\varSigma}$ is the class of weak equivalences of the Cisinski model category $(\mathbf{S}(\widehat{A}),\mathrm{W}_{\varSigma})$ presenting $\mathbb{D}$. Here $\mathscr{S}$ is a domain contained in $\mathrm{Top}_{\mathrm{p}}$ (for instance $\mathrm{Top}_{\mathrm{p}}$ or $\mathrm{Top}_{\mathrm{cat}}$): all topoi are pointful, and all geometric morphisms are those of $\mathscr{S}$; the model structures below are defined on all the pointful topoi, and the prederivator $\mathbf{H}_{A,\varSigma}$ is the restriction of the one of $\mathrm{Top}_{\mathrm{p}}$. The strategy is as follows: I define the $\varSigma$-local equivalences of simplicial $A$-objects in a pointful topos $X$ \emph{through the points of $X$}, I prove that they form an accessible localizer, I construct the corresponding model structures, and I prove that the resulting topological prederivator $\mathbf{H}_{A,\varSigma}$ is a topological extension of $\mathbb{D}$ which satisfies all the axioms of a topological derivator, (\ref{H A Sigma satisfies the axioms}). The focal conservativity is obtained from the fact that the inverse image along a focal morphism is a \emph{tight} Quillen functor (\ref{Focal morphisms are tight}), together with the fact that the $\varSigma$-local model structure is a left localization of the Illusie--Joyal one (\ref{Tight surjections are conservative}). By the uniqueness theorem (\ref{Uniqueness of top der ext}), $\mathbf{H}_{A,\varSigma}$ is the only pointwise-local extension. The stronger geometric conservativity is characterized in Section~\ref{Geometric section}.

\subsubsection*{Simplicial $A$-objects in a topos}

\begin{aforisma}\label{S_A}
	For a topos $X$, let $\mathbf{S}_{A}(X) =_{df} \underline{\mathrm{Hom}}((A\times\Delta)^{o},X)$ be the category of simplicial $A$-objects of $X$; it is a topos \cite{Elephant} (Part~A, Section~4.2), and $\mathbf{S}_{A}(P) = \mathbf{S}(\widehat{A})$ is the category of simplicial presheaves on $A$. A geometric morphism $\varphi: X \rightarrow Y$ induces, termwise, an adjunction
	$$ \varphi^{\ast}: \mathbf{S}_{A}(Y) \rightleftarrows \mathbf{S}_{A}(X): \varphi_{\ast}, $$
	where $\varphi^{\ast}$ is exact and commutes with inductive limits, and a geometric natural transformation induces a natural transformation termwise. In this way, $\mathbf{S}_{A}$ is a topological prederivator. Limits, colimits and monomorphisms of $\mathbf{S}_{A}(X)$ are computed termwise; I put $\mathsf{Cof}_{X} =_{df} \mathrm{mono}(\mathbf{S}_{A}(X))$. The following properties of $\mathbf{S}_{A}$ are immediate from the corresponding ones of topoi:
	\begin{enumerate}
		\item (\emph{\'Etale exactness}) for every \'etale square of $\mathscr{S}$ as in (\ref{Weak left topological derivator}), the exchange transformation $\psi^{\ast}\varphi_{\ast} \Rightarrow (\varphi')_{\ast}(\psi')^{\ast}$ of $\mathbf{S}_{A}$ is an isomorphism (it is so termwise, by \cite{SGA4}, Exp.~IV, 5.11 and 5.12);
		\item if $\varphi$ is a geometric immersion, $\varphi_{\ast}: \mathbf{S}_{A}(X) \rightarrow \mathbf{S}_{A}(Y)$ is fully faithful, i.e., the co-unit $\varphi^{\ast}\varphi_{\ast} \Rightarrow 1$ is an isomorphism;
		\item $\mathbf{S}_{A}(\bigoplus_{i}X_{i}) = \prod_{i}\mathbf{S}_{A}(X_{i})$, the inverse images of the canonical morphisms $\sigma_{j}$ being the projections.
	\end{enumerate}
\end{aforisma}

\subsubsection*{The pointwise $\varSigma$-local equivalences}

\begin{definition}\label{Pointwise Sigma-local equivalences}
	Let $X$ be a pointful topos. A morphism $f$ of $\mathbf{S}_{A}(X)$ is called a $\varSigma$-\emph{local equivalence} when $f_{\xi}$ ($= \xi^{\ast}(f)$) lies in $\mathrm{W}_{\varSigma}$ for every point $\xi$ of $X$. The class of $\varSigma$-local equivalences of $\mathbf{S}_{A}(X)$ is denoted by $\mathrm{W}_{X,\varSigma}$. If $K$ is a set of points of $X$, $\mathrm{W}_{K,\varSigma}$ denotes the class of morphisms $f$ such that $f_{\xi} \in \mathrm{W}_{\varSigma}$ for every $\xi \in K$.
\end{definition}

\begin{lemma}\label{Basic properties of W X Sigma}
	Let $X$ be a pointful topos.
	\begin{enumerate}
		\item $\mathrm{W}_{P,\varSigma} = \mathrm{W}_{\varSigma}$.
		\item $\mathrm{W}_{X,\varSigma}$ contains the isomorphisms, is closed under isomorphisms of arrows, and has the $2$ out of $3$ property.
		\item For every geometric morphism $\varphi: X \rightarrow Y$ of $\mathscr{S}$, $\varphi^{\ast}(\mathrm{W}_{Y,\varSigma}) \subset \mathrm{W}_{X,\varSigma}$ and $\varphi^{\ast}(\mathsf{Cof}_{Y}) \subset \mathsf{Cof}_{X}$.
		\item $\mathsf{Cof}_{X} \cap \mathrm{W}_{X,\varSigma}$ is closed under direct images and transfinite compositions.
		\item $\mathrm{W}_{X,\varSigma}$ and $\mathrm{W}_{K,\varSigma}$ are stable under filtered inductive limits in the category of arrows of $\mathbf{S}_{A}(X)$.
	\end{enumerate}
\end{lemma}

\begin{proof}
	(1) The category $\mathrm{Homtop}(P,P)$ is equivalent to the terminal category, so the identity is, up to isomorphism, the only point of $P$, and $\mathrm{W}_{\varSigma}$ is closed under isomorphisms of arrows. (2) $\mathrm{W}_{\varSigma}$ has these properties and each $\xi^{\ast}$ is a functor. (3) If $\xi$ is a point of $X$, then $\varphi\xi$ is a point of $Y$ and $\xi^{\ast}\varphi^{\ast} \cong (\varphi\xi)^{\ast}$, so, for $f \in \mathrm{W}_{Y,\varSigma}$, $\xi^{\ast}\varphi^{\ast}(f) \cong (\varphi\xi)^{\ast}(f) \in \mathrm{W}_{\varSigma}$. The functor $\varphi^{\ast}$ is exact, hence it respects the monomorphisms. (4) Every $\xi^{\ast}$ is exact and commutes with inductive limits; hence it respects the monomorphisms, the direct images and the transfinite compositions. Let $g$ be a direct image of an element $f$ of $\mathsf{Cof}_{X} \cap \mathrm{W}_{X,\varSigma}$. Then $g$ is a monomorphism, because $\mathbf{S}_{A}(X)$ is a topos, and, for every point $\xi$, $\xi^{\ast}(g)$ is a direct image of $\xi^{\ast}(f)$, which belongs to $\mathsf{Cof}_{P} \cap \mathrm{W}_{\varSigma}$; the latter is closed under direct images since $\mathrm{W}_{\varSigma}$ is an $\mathbf{S}(\widehat{A})$-localizer. So $g \in \mathsf{Cof}_{X} \cap \mathrm{W}_{X,\varSigma}$. The argument for transfinite compositions is the same. (5) Each $\xi^{\ast}$ commutes with inductive limits, and $\mathrm{W}_{\varSigma}$ is stable under filtered inductive limits by (\ref{W Sigma is stable under filtered inductive limits}).
\end{proof}

\subsubsection*{Accessibility of the $\varSigma$-local equivalences}

\begin{proposition}\label{W X Sigma is accessible pointwise}
	Let $X$ be a pointful topos and $K$ a generating set of points of $X$ (\ref{Johnstone generating points}). Then
	$$ \mathrm{W}_{X,\varSigma} = \mathrm{W}_{K,\varSigma} = \bigcap_{\xi \in K}(\xi^{\ast})^{-1}(\mathrm{W}_{\varSigma}), $$
	and $\mathrm{W}_{X,\varSigma}$ is an accessible full subcategory of the category $\Fl(\mathbf{S}_{A}(X))$ of arrows of $\mathbf{S}_{A}(X)$, closed under filtered inductive limits.
\end{proposition}

\begin{proof}
	The inclusion $\mathrm{W}_{X,\varSigma} \subset \mathrm{W}_{K,\varSigma}$ is trivial. Conversely, let $f \in \mathrm{W}_{K,\varSigma}$ and let $\xi$ be a point of $X$. By (\ref{Johnstone generating points}), there are a small filtered category $I$ and a diagram $\rho: I \rightarrow \mathrm{Point}^{\vee}(X)$, with $\rho_{i} \in K$ for every $i$, such that $\xi \cong \varinjlim_{i}\rho_{i}$, and filtered inductive limits of points are computed termwise. Hence we have a chain of canonical isomorphisms of morphisms of $\mathbf{S}(\widehat{A})$, where the inductive limits are computed argument by argument:
	$$ \xi^{\ast}(f) \cong \big(\varinjlim_{i}\rho_{i}\big)^{\ast}(f) \cong \varinjlim_{i}\rho_{i}^{\ast}(f). $$
	Each $\rho_{i}^{\ast}(f)$ belongs to $\mathrm{W}_{\varSigma}$, because $\rho_{i} \in K$, and $\mathrm{W}_{\varSigma}$ is stable under filtered inductive limits by (\ref{W Sigma is stable under filtered inductive limits}). Hence $\xi^{\ast}(f) \in \mathrm{W}_{\varSigma}$, i.e., $f \in \mathrm{W}_{X,\varSigma}$.

	For the second assertion, the topos $\mathbf{S}_{A}(X)$ is a locally presentable category, and so is $\Fl(\mathbf{S}_{A}(X))$. For every point $\xi$, the functor $\xi^{\ast}: \Fl(\mathbf{S}_{A}(X)) \rightarrow \Fl(\mathbf{S}(\widehat{A}))$ commutes with inductive limits, hence it is an accessible functor between locally presentable categories preserving $\kappa$-filtered inductive limits for every regular cardinal $\kappa$. By (\ref{W Sigma is closed under filtered colimits and accessible}), $\mathrm{W}_{\varSigma}$ is an accessible full subcategory of $\Fl(\mathbf{S}(\widehat{A}))$, closed under filtered inductive limits. By (\ref{Lemma accessible inverse image}), each $(\xi^{\ast})^{-1}(\mathrm{W}_{\varSigma})$ is an accessible full subcategory of $\Fl(\mathbf{S}_{A}(X))$ closed under $\kappa$-filtered inductive limits (for a common $\kappa$), and, by (\ref{Lemma accessible intersection}), since $K$ is a small set, so is their intersection $\mathrm{W}_{K,\varSigma} = \mathrm{W}_{X,\varSigma}$.
\end{proof}

\subsubsection*{The model structures}

\begin{aforisma}\label{Categorical case notation}
	Let $C$ be a small category. For an object $x$ of $C$, the evaluation $U \mapsto U_{x}$ is the inverse image of the point $x: P \rightarrow \widehat{C}$. The \emph{diagram-evaluating functor}
	$$ \mathrm{dia}_{C}: \mathbf{S}_{A}(\widehat{C}) \longrightarrow \mathbf{S}(\widehat{A})(C) = \underline{\mathrm{Hom}}(C^{o},\mathbf{S}(\widehat{A})), \qquad U \mapsto (x \mapsto U_{x} = x^{\ast}U), $$
	is an isomorphism of categories. For every $x \in \mathrm{Ob}(C)$, $x^{\ast}: \mathbf{S}_{A}(\widehat{C}) \rightarrow \mathbf{S}(\widehat{A})$ has a left adjoint $x_{!}$ and a right adjoint $x_{\ast}$, given by
	$$ (x_{!}K)_{x'} = \coprod_{\mathrm{Hom}_{C}(x',x)}K, \qquad (x_{\ast}K)_{x'} = \prod_{\mathrm{Hom}_{C}(x,x')}K, $$
	so that $x_{!} \dashv x^{\ast} \dashv x_{\ast}$. Moreover $x_{!}$ respects the monomorphisms, since a coproduct of monomorphisms is a monomorphism in the topos $\mathbf{S}(\widehat{A})$.
\end{aforisma}

\begin{proposition}\label{Categorical case}
	Let $C$ be a small category and $f$ a morphism of $\mathbf{S}_{A}(\widehat{C})$. The following conditions are equivalent:
	\begin{enumerate}
		\item $f \in \mathrm{W}_{\widehat{C},\varSigma}$;
		\item $f_{x} = x^{\ast}(f) \in \mathrm{W}_{\varSigma}$ for every object $x$ of $C$.
	\end{enumerate}
	Consequently, $\mathrm{dia}_{C}$ sends $\mathrm{W}_{\widehat{C},\varSigma}$ onto the class of levelwise $\mathrm{W}_{\varSigma}$-equivalences, and $\mathsf{Cof}_{\widehat{C}}$ onto the class of levelwise monomorphisms.
\end{proposition}

\begin{proof}
	(1) $\Rightarrow$ (2) is clear, since $x: P \rightarrow \widehat{C}$ is a point of $\widehat{C}$. (2) $\Rightarrow$ (1): let $\xi$ be a point of $\widehat{C}$, with $I_{\xi}$, $q_{\xi}$, $p_{\xi}$ as in (\ref{Points of presheaf topoi}). For every object $U$ of $\mathbf{S}_{A}(\widehat{C})$, (\ref{Fundamental formula for points}) gives isomorphisms, natural in $U$,
	$$ \xi^{\ast}U \cong (p_{\xi})_{!}(q_{\xi})^{\ast}U \cong \varinjlim_{(x,s) \in I_{\xi}^{o}}U_{x}, $$
	where the inductive limit is filtered since $I_{\xi}^{o}$ is filtered. Applying this to $f$, we obtain an isomorphism of arrows $f_{\xi} \cong \varinjlim_{(x,s) \in I_{\xi}^{o}}f_{x}$. The right-hand side is a filtered inductive limit of elements of $\mathrm{W}_{\varSigma}$, hence it lies in $\mathrm{W}_{\varSigma}$ by (\ref{W Sigma is stable under filtered inductive limits}). Thus $f_{\xi} \in \mathrm{W}_{\varSigma}$ for every point $\xi$.
\end{proof}

\begin{lemma}\label{Lifting and adjunctions}
	Let $F: E \rightarrow E'$ and $G: E' \rightarrow E$ be functors with $F \dashv G$, let $j: K \rightarrow L$ be an arrow of $E$ and $f: U \rightarrow V$ an arrow of $E'$. Then $f \in r(F(j))$ if, and only if, $G(f) \in r(j)$.
\end{lemma}

\begin{proof}
	By the adjunction, commutative squares and lifts correspond bijectively: the commutative squares
	\[
	\xymatrix@C+2pc{
		F(K) \ar[r]^-{u'} \ar[d]_{F(j)} & U \ar[d]^{f} \\
		F(L) \ar[r]_-{v'} & V
	}
	\qquad \text{and} \qquad
	\xymatrix@C+2pc{
		K \ar[r]^-{u} \ar[d]_{j} & G(U) \ar[d]^{G(f)} \\
		L \ar[r]_-{v} & G(V)
	}
	\]
	correspond to each other, $u$ (resp. $v$) being the transpose of $u'$ (resp. $v'$), by the naturality of the bijections $\mathrm{Hom}_{E'}(F(-),-) \cong \mathrm{Hom}_{E}(-,G(-))$; and an arrow $h': F(L) \rightarrow U$ with $h'F(j) = u'$, $fh' = v'$ corresponds to its transpose $h: L \rightarrow G(U)$ with $hj = u$, $G(f)h = v$:
	\[
	\xymatrix@C+2pc{
		F(K) \ar[r]^-{u'} \ar[d]_{F(j)} & U \ar[d]^{f} \\
		F(L) \ar[r]_-{v'} \ar@{-->}[ru]^{h'} & V
	}
	\qquad \leftrightsquigarrow \qquad
	\xymatrix@C+2pc{
		K \ar[r]^-{u} \ar[d]_{j} & G(U) \ar[d]^{G(f)} \\
		L \ar[r]_-{v} \ar@{-->}[ru]^{h} & G(V).
	}
	\]
	\vspace{-1.5em}
\end{proof}

\begin{proposition}\label{r(Cof) in W for categorical topoi}
	For every small category $C$, $r(\mathsf{Cof}_{\widehat{C}}) \subset \mathrm{W}_{\widehat{C},\varSigma}$.
\end{proposition}

\begin{proof}
	Let $f \in r(\mathsf{Cof}_{\widehat{C}})$ and $x \in \mathrm{Ob}(C)$. If $j$ is a monomorphism of $\mathbf{S}(\widehat{A})$, then $x_{!}(j)$ is a monomorphism of $\mathbf{S}_{A}(\widehat{C})$, so $f \in r(x_{!}(j))$, and (\ref{Lifting and adjunctions}), applied to $x_{!} \dashv x^{\ast}$, gives $x^{\ast}(f) \in r(j)$. Therefore $x^{\ast}(f) \in r(\mathrm{mono}(\mathbf{S}(\widehat{A}))) \subset \mathrm{W}_{\varSigma}$ by (\ref{E-localizer}) (2). As $x$ was arbitrary, $f \in \mathrm{W}_{\widehat{C},\varSigma}$ by (\ref{Categorical case}).
\end{proof}

\begin{proposition}\label{r(Cof) in W X Sigma}
	For every pointful topos $X$, $r(\mathsf{Cof}_{X}) \subset \mathrm{W}_{X,\varSigma}$.
\end{proposition}

\begin{proof}
	Let $f: U \rightarrow V$ be an element of $r(\mathsf{Cof}_{X})$ and let $\tau: X \rightarrow \widehat{C}$ be a geometric immersion with $C$ a small category (\ref{Gen sets of topoi}). Since $\tau_{\ast}: \mathbf{S}_{A}(X) \rightarrow \mathbf{S}_{A}(\widehat{C})$ is fully faithful (\ref{S_A}), the co-unit $\varepsilon: \tau^{\ast}\tau_{\ast} \Rightarrow 1$ is an isomorphism. First, $\tau_{\ast}(f) \in r(\mathsf{Cof}_{\widehat{C}})$: if $j$ is a monomorphism of $\mathbf{S}_{A}(\widehat{C})$, then $\tau^{\ast}(j)$ is a monomorphism, so $f \in r(\tau^{\ast}(j))$, and (\ref{Lifting and adjunctions}) for $\tau^{\ast} \dashv \tau_{\ast}$ gives $\tau_{\ast}(f) \in r(j)$. By (\ref{r(Cof) in W for categorical topoi}), $\tau_{\ast}(f) \in \mathrm{W}_{\widehat{C},\varSigma}$, and by (\ref{Basic properties of W X Sigma}) (3), $\tau^{\ast}\tau_{\ast}(f) \in \mathrm{W}_{X,\varSigma}$. Finally, the naturality of $\varepsilon$ gives a commutative square
	\[
	\xymatrix@C+2pc{
		\tau^{\ast}\tau_{\ast}U \ar[r]^-{\varepsilon_{U}}_-{\cong} \ar[d]_{\tau^{\ast}\tau_{\ast}(f)} & U \ar[d]^{f} \\
		\tau^{\ast}\tau_{\ast}V \ar[r]_-{\varepsilon_{V}}^-{\cong} & V
	}
	\]
	whose horizontal arrows are isomorphisms, so $f$ is isomorphic, as an arrow, to $\tau^{\ast}\tau_{\ast}(f) \in \mathrm{W}_{X,\varSigma}$; thus $f \in \mathrm{W}_{X,\varSigma}$ by (\ref{Basic properties of W X Sigma}) (2).
\end{proof}

\begin{theorem}\label{Model structures W X Sigma}
	For every pointful topos $X$ there exists a unique combinatorial model structure
	$$ (\mathbf{S}_{A}(X),\mathrm{W}_{X,\varSigma},\mathsf{Fib}_{X},\mathsf{Cof}_{X}), \qquad \mathsf{Cof}_{X} = \mathrm{mono}(\mathbf{S}_{A}(X)), \quad \mathsf{Fib}_{X} = r(\mathsf{Cof}_{X} \cap \mathrm{W}_{X,\varSigma}). $$
\end{theorem}

\begin{proof}
	By (\ref{Cisinski model structure equivalence}), it is enough to prove that $\mathrm{W}_{X,\varSigma}$ is an accessible $\mathbf{S}_{A}(X)$-localizer. It is a class of weak equivalences by (\ref{Basic properties of W X Sigma}) (2); $r(\mathsf{Cof}_{X}) \subset \mathrm{W}_{X,\varSigma}$ by (\ref{r(Cof) in W X Sigma}); $\mathsf{Cof}_{X} \cap \mathrm{W}_{X,\varSigma}$ is closed under direct images and transfinite compositions by (\ref{Basic properties of W X Sigma}) (4); and $\mathrm{W}_{X,\varSigma}$ is accessible by (\ref{W X Sigma is accessible pointwise}).
\end{proof}

\subsubsection*{\'Etale morphisms are tight}

\emph{Recall} (\ref{Quillen adjunction}) that a functor is a \emph{tight Quillen functor} when it is at the same time a left and a right Quillen functor.

\begin{aforisma}\label{Identification etale P/I}
	For a small set $I$, the topos $P_{/I}$ is equivalent to the topological sum $\bigoplus_{I}P = P^{I}$, and, under this equivalence, the \'etale morphism $j_{P,I}: P_{/I} \rightarrow P$ corresponds to the canonical $p_{P^{I}}: P^{I} \rightarrow P$, with inverse image the constant-diagram functor and left adjoint $(K_{i})_{i} \mapsto \coprod_{i}K_{i}$.
\end{aforisma}

\begin{lemma}\label{Point topos lemma}
	Let $I$ be a small set. Then $\mathbf{S}_{A}(P_{/I}) \simeq \mathbf{S}(\widehat{A})^{I}$, and, under this equivalence: (1) $\mathrm{W}_{P_{/I},\varSigma}$ corresponds to the families $(f_{i})_{i \in I}$ with $f_{i} \in \mathrm{W}_{\varSigma}$ for all $i$, and $\mathsf{Cof}_{P_{/I}}$ to the families of monomorphisms; (2) $(j_{P,I})_{!}: \mathbf{S}_{A}(P_{/I}) \rightarrow \mathbf{S}(\widehat{A})$ corresponds to $(K_{i})_{i} \mapsto \coprod_{i}K_{i}$, which respects the cofibrations and the weak equivalences.
\end{lemma}

\begin{proof}
	Immediate from (\ref{Identification etale P/I}), from (\ref{Pointful points of sums}) below for the points of $P^{I}$, and from the fact that, in a Cisinski model category, cofibrations and weak equivalences are closed under coproducts.
\end{proof}

\begin{lemma}\label{Pointful points of sums}
	Let $(X_{i})_{i \in I}$ be a small family of pointful topoi. Every point of $\bigoplus_{i}X_{i}$ is isomorphic to $\sigma_{j}\xi'$ for some $j \in I$ and some point $\xi'$ of $X_{j}$. Consequently, $\mathrm{W}_{\bigoplus_{i}X_{i},\varSigma} = \prod_{i}\mathrm{W}_{X_{i},\varSigma}$ and $\mathsf{Cof}_{\bigoplus_{i}X_{i}} = \prod_{i}\mathsf{Cof}_{X_{i}}$, under the identification $\mathbf{S}_{A}(\bigoplus_{i}X_{i}) = \prod_{i}\mathbf{S}_{A}(X_{i})$ of (\ref{S_A}).
\end{lemma}

\begin{proof}
	Let $\xi: P \rightarrow X = \bigoplus_{i}X_{i} = \prod_{i}X_{i}$ be a point. For $i \in I$, let $e_{i}$ be the subterminal object of $X$ with $i$-th component $1$ and all other components $\varnothing$. Then the terminal object is the coproduct $\coprod_{i}e_{i}$, so $1 = \xi^{\ast}(1) = \coprod_{i}\xi^{\ast}(e_{i})$ with $\xi^{\ast}(e_{i})$ a subobject of $1$ in $P$, i.e., $\varnothing$ or $1$; thus there is exactly one $j$ with $\xi^{\ast}(e_{j}) = 1$. The functor $\xi'^{\ast} =_{df} \xi^{\ast}\circ(\sigma_{j})_{!}: X_{j} \rightarrow P$, where $(\sigma_{j})_{!}V = (\varnothing,\dots,V,\dots,\varnothing)$, commutes with inductive limits, and also with finite projective limits (it preserves the terminal object since $\xi^{\ast}(e_{j}) = 1$, and pullbacks). So $\xi'$ is a point of $X_{j}$, and, since $U = \coprod_{i}U\times e_{i}$ and $\xi^{\ast}(U \times e_{i}) = \varnothing$ for $i \neq j$, we get $\xi^{\ast}(U) \cong \xi^{\ast}((\sigma_{j})_{!}\sigma_{j}^{\ast}U) = \xi'^{\ast}\sigma_{j}^{\ast}U$ naturally in $U$, i.e., $\xi \cong \sigma_{j}\xi'$. The last assertion follows: $f = (f_{i})_{i}$ is a $\varSigma$-local equivalence iff $\xi^{\ast}(f) = \xi'^{\ast}(f_{j}) \in \mathrm{W}_{\varSigma}$ for all $j$ and all points $\xi'$ of $X_{j}$.
\end{proof}

\begin{proposition}\label{Etale morphisms are tight}
	For every \'etale geometric morphism $\pi: X' \rightarrow X$ between pointful topoi, the functor $\pi^{\ast}: \mathbf{S}_{A}(X) \rightarrow \mathbf{S}_{A}(X')$ is a tight Quillen functor for the model structures of (\ref{Model structures W X Sigma}).
\end{proposition}

\begin{proof}
	We may assume $\pi = j_{X,U}: X_{/U} \rightarrow X$ for some object $U$ of $X$. The functor $\pi^{\ast}$ has a left adjoint $\pi_{!}$ and a right adjoint $\pi_{\ast}$. By (\ref{Basic properties of W X Sigma}) (3), $\pi^{\ast}$ respects the monomorphisms and the weak equivalences, so $\pi^{\ast} \dashv \pi_{\ast}$ is a Quillen adjunction. It remains to prove that $\pi_{!} \dashv \pi^{\ast}$ is a Quillen adjunction, i.e., that $\pi_{!}$ respects the cofibrations and the trivial cofibrations. The functor $\pi_{!}$ forgets the structure morphism to $U$, so it respects the monomorphisms. Now let $f$ be a trivial cofibration of $\mathbf{S}_{A}(X_{/U})$ and $\xi$ a point of $X$, so that we can form the \'etale square
	\[
	\xymatrix@C+3pc@R+1pc{
		P_{/\xi^{\ast}U} \ar[r]^-{j_{P,U}} \ar[d]_{\xi_{/U}} & P \ar[d]^{\xi} \\
		X_{/U} \ar[r]_-{j_{X,U}} & X.
	}
	\]
	Since $\mathbf{S}_{A}$ is \'etale exact (\ref{S_A}), the exchange transformation $(j_{X,U})^{\ast}\xi_{\ast} \Rightarrow (\xi_{/U})_{\ast}(j_{P,U})^{\ast}$ is an isomorphism. Passing to the left adjoints, we obtain the co-exchange isomorphism $(j_{P,U})_{!}(\xi_{/U})^{\ast} \xrightarrow{\sim} \xi^{\ast}(j_{X,U})_{!}$. Therefore
	$$ \xi^{\ast}(j_{X,U})_{!}(f) \cong (j_{P,U})_{!}(\xi_{/U})^{\ast}(f). $$
	By (\ref{Basic properties of W X Sigma}) (3), $(\xi_{/U})^{\ast}(f)$ is a weak equivalence of $\mathbf{S}_{A}(P_{/\xi^{\ast}U})$, so, by (\ref{Point topos lemma}) (2), $\xi^{\ast}\pi_{!}(f) \in \mathrm{W}_{\varSigma}$. Since this holds for every point $\xi$ of $X$, $\pi_{!}(f) \in \mathrm{W}_{X,\varSigma}$, and it is a monomorphism, so $\pi_{!}(f)$ is a trivial cofibration.
\end{proof}

\subsubsection*{The topological prederivator $\mathbf{H}_{A,\varSigma}$}

\begin{aforisma}\label{H A Sigma}
	By (\ref{Basic properties of W X Sigma}) (3), the assignment $X \mapsto (\mathbf{S}_{A}(X),\mathrm{W}_{X,\varSigma})$ is a localizer prederivator of domain $\mathscr{S}$. I denote by
	$$ \mathbf{H}_{A,\varSigma}: \mathscr{S}^{o} \longrightarrow \mathrm{CAT}, \qquad X \mapsto \mathbf{H}_{A,\varSigma}(X) =_{df} (\mathrm{W}_{X,\varSigma})^{-1}\mathbf{S}_{A}(X), $$
	the topological prederivator obtained by localization (\ref{Localization of a localizer prederivator}); by (\ref{Model structures W X Sigma}), $\mathbf{H}_{A,\varSigma}(X)$ is the homotopy category of the Cisinski model category of (\ref{Model structures W X Sigma}). Its inverse images are induced by those of $\mathbf{S}_{A}$ and still denoted $\varphi^{\ast}$; $\ell_{X}: \mathbf{S}_{A}(X) \rightarrow \mathbf{H}_{A,\varSigma}(X)$ denotes the localizing functor.
\end{aforisma}

\begin{proposition}\label{Focal morphisms are tight}
	Let $\varphi: X \rightarrow Y$ be a focal geometric morphism between pointful topoi. Then $\varphi$ is essential, with $\varphi_{!} = \pi_{!}\gamma^{\ast}$ if $\varphi \cong \pi\delta$ as in (\ref{Focal morphism}), and $\varphi^{\ast}: \mathbf{S}_{A}(Y) \rightarrow \mathbf{S}_{A}(X)$ is a tight Quillen functor for the model structures of (\ref{Model structures W X Sigma}).
\end{proposition}

\begin{proof}
	Write $\varphi \cong \pi\delta$, with $\pi: Y' \rightarrow Y$ \'etale (so that $Y'$ is pointful by (\ref{Etale slices are pointful})), $\delta: X \rightarrow Y'$ and $\gamma \dashv \delta$, i.e., $\gamma^{\ast} \dashv \delta^{\ast}$. Then $\varphi^{\ast} \cong \delta^{\ast}\pi^{\ast}$ has the left adjoint $\varphi_{!} = \pi_{!}\gamma^{\ast}$. By (\ref{Basic properties of W X Sigma}) (3), $\varphi^{\ast}$ respects the monomorphisms and the $\varSigma$-local equivalences, i.e., it is a left Quillen functor. On the other hand, $\gamma^{\ast}$ respects the monomorphisms and the $\varSigma$-local equivalences, for the same reason, since $\gamma$ is a geometric morphism, and $\pi_{!}$ is a left Quillen functor by (\ref{Etale morphisms are tight}). Hence $\varphi_{!}$ respects the cofibrations and the trivial cofibrations, i.e., $\varphi_{!} \dashv \varphi^{\ast}$ is a Quillen adjunction, and $\varphi^{\ast}$ is also a right Quillen functor.
\end{proof}

\begin{proposition}\label{Tight surjections are conservative}
	Let $\varphi: X \rightarrow Y$ be a geometric surjection between pointful topoi such that $\varphi^{\ast}: \mathbf{S}_{A}(Y) \rightarrow \mathbf{S}_{A}(X)$ is a right Quillen functor (for the model structures of (\ref{Model structures W X Sigma})); for instance, a focal geometric surjection (\ref{Focal morphisms are tight}). Then $\varphi^{\ast}: \mathbf{H}_{A,\varSigma}(Y) \rightarrow \mathbf{H}_{A,\varSigma}(X)$ is conservative.
\end{proposition}

\begin{proof}
	I use the Illusie--Joyal model structure on $\mathbf{S}_{A}(X)$, i.e., the Cisinski model structure of the topos $X^{A^{o}}$ whose weak equivalences are the \emph{local $\infty$-equivalences} $\mathrm{W}_{X}$ (Illusie, Joyal, Jardine). It has the following standard properties: the inverse images of geometric morphisms respect the local $\infty$-equivalences, and they are \emph{reflected} by the inverse image of a geometric surjection: indeed, $f$ is a local $\infty$-equivalence when it induces isomorphisms of the sheaves $\pi_{0}$ and of the homotopy sheaves $\pi_{n}$, which are constructed by finite projective limits, inductive limits and the functor $\mathrm{Ex}^{\infty}$, all preserved by an inverse image, and an inverse image along a geometric surjection reflects isomorphisms. Moreover, $\mathrm{W}_{X} \subset \mathrm{W}_{X,\varSigma}$: if $f \in \mathrm{W}_{X}$ and $\xi$ is a point of $X$, then $\xi^{\ast}f$ is a local $\infty$-equivalence of $\mathbf{S}(\widehat{A})$, so lies in $\mathrm{W}_{\varSigma}$. Thus the model structure of (\ref{Model structures W X Sigma}) is a left localization of the Illusie--Joyal one (same cofibrations, more weak equivalences), and \emph{a $\varSigma$-local equivalence between $\varSigma$-fibrant objects is a local $\infty$-equivalence}: indeed, the identity functor from the $\varSigma$-local structure to the Illusie--Joyal one is a right Quillen functor, since the two structures have the same cofibrations and the trivial cofibrations of the Illusie--Joyal one are trivial cofibrations of the $\varSigma$-local one, so that every fibration of the latter is a fibration of the former; and a right Quillen functor respects the weak equivalences between fibrant objects (Ken Brown's lemma).

	Now, let $f$ be an arrow of $\mathbf{H}_{A,\varSigma}(Y)$ such that $\varphi^{\ast}f$ is invertible. As in (4) of (\ref{H A Sigma satisfies the axioms}), $f \cong \ell_{Y}(g)$ for an arrow $g: F \rightarrow G$ of $\mathbf{S}_{A}(Y)$, and, since the weak equivalences of a model structure are saturated, $\varphi^{\ast}g \in \mathrm{W}_{X,\varSigma}$. Let $g \rightarrow g'$ be a functorial fibrant replacement, with $g': F' \rightarrow G'$ between $\varSigma$-fibrant objects, $F \rightarrow F'$ and $G \rightarrow G'$ being trivial cofibrations. By $2$ out of $3$, $g \in \mathrm{W}_{Y,\varSigma}$ if, and only if, $g' \in \mathrm{W}_{Y,\varSigma}$. Since $\varphi^{\ast}$ is a tight Quillen functor, $\varphi^{\ast}$ respects the weak equivalences and the fibrant objects, so $\varphi^{\ast}g'$ is an arrow between $\varSigma$-fibrant objects, which lies in $\mathrm{W}_{X,\varSigma}$ by $2$ out of $3$; hence it is a local $\infty$-equivalence. As $\varphi$ is a geometric surjection, $g'$ is a local $\infty$-equivalence, so $g' \in \mathrm{W}_{Y} \subset \mathrm{W}_{Y,\varSigma}$, and $g \in \mathrm{W}_{Y,\varSigma}$, i.e., $f$ is invertible.
\end{proof}

\begin{theorem}\label{H A Sigma satisfies the axioms}
	The topological prederivator $\mathbf{H}_{A,\varSigma}$ has the following properties:
	\begin{enumerate}
		\item it is a topological extension of $\mathbb{D}$: $(\mathbf{H}_{A,\varSigma})_{\mathrm{Cat}} \simeq \mathbb{D}_{(A,\varSigma)} \simeq \mathbb{D}$;
		\item it satisfies (Dertop 3g) and (Dertop 4);
		\item it satisfies (Dertop 1) and the geometric immersion part of (Dertop 2): for every geometric immersion $\varphi$, $\varphi^{\ast}$ is a localization, and $\mathsf{R}\varphi_{\ast}$ is fully faithful;
		\item it is pointwise conservative: an arrow $f$ of $\mathbf{H}_{A,\varSigma}(X)$ is an isomorphism as soon as $f_{\xi}$ is an isomorphism for every point $\xi$ of $X$; consequently (\ref{Surjective on points}), $\varphi^{\ast}$ is conservative for every geometric morphism $\varphi$ which is surjective on points, in particular for every \'etale geometric surjection;
		\item it satisfies the focal surjection part of (Dertop 2): $\varphi^{\ast}$ is conservative for every focal geometric surjection $\varphi$ (\ref{Tight surjections are conservative}).
	\end{enumerate}
	Hence $\mathbf{H}_{A,\varSigma}$ is a topological derivator of domain $\mathscr{S}$; it is local, pointwise-local and \'etale-local, and it is the unique pointwise-local topological extension of $\mathbb{D}$, up to equivalence.
\end{theorem}

\begin{proof}
	(1) By (\ref{Categorical case}), the diagram-evaluating functors $\mathrm{dia}_{I}: \mathbf{S}_{A}(\widehat{I}) \rightarrow \mathbf{S}(\widehat{A})(I)$, $I \in \mathrm{Cat}$, which are strict with respect to the inverse images (these being the restrictions along $u^{o}$ on both sides), form a morphism of localizer prederivators from $(\mathbf{S}_{A}|_{\mathrm{Cat}},\mathrm{W}_{\widehat{I},\varSigma})$ to the prederivator $I \mapsto \mathbf{S}(\widehat{A})(I)$ with the levelwise $\mathrm{W}_{\varSigma}$-equivalences; each $\mathrm{dia}_{I}$ is an isomorphism of categories reflecting and preserving the classes of weak equivalences. By (\ref{Equiv of localizer preder --> Equiv localized preder}), the localized morphism gives an equivalence of categorical prederivators
	$$ (\mathbf{H}_{A,\varSigma})_{\mathrm{Cat}} \simeq \mathbb{D}_{(\mathbf{S}(\widehat{A}),\mathrm{W}_{\varSigma})} = \mathbb{D}_{(A,\varSigma)} \simeq \mathbb{D}. $$

	(2) Let $\varphi: X \rightarrow Y$ be a geometric morphism of $\mathscr{S}$. By (\ref{Basic properties of W X Sigma}) (3), $\varphi^{\ast}$ respects the cofibrations and the weak equivalences, so $\varphi^{\ast} \dashv \varphi_{\ast}$ is a Quillen adjunction and $\varphi^{\ast}$ respects all the weak equivalences. Hence $\varphi^{\ast}: \mathbf{H}_{A,\varSigma}(Y) \rightarrow \mathbf{H}_{A,\varSigma}(X)$ admits a right adjoint $\mathsf{R}\varphi_{\ast}$, the right derived functor of $\varphi_{\ast}$: this is (Dertop 3g). For (Dertop 4), let
	\[
	\xymatrix@C+3pc@R+1pc{
		X' \ar[r]^-{\pi'} \ar[d]_{\varphi'} & X \ar[d]^{\varphi} \\
		Y' \ar[r]_-{\pi} & Y
	}
	\]
	be an \'etale square of $\mathscr{S}$. The exchange isomorphism $\pi^{\ast}\varphi_{\ast} \cong (\varphi')_{\ast}(\pi')^{\ast}$ holds at the level of $\mathbf{S}_{A}$ (\ref{S_A}). By (\ref{Etale morphisms are tight}), $\pi^{\ast}$ and $(\pi')^{\ast}$ are right Quillen functors which respect all the weak equivalences, and the same holds for $\varphi_{\ast}$ and $\varphi'_{\ast}$ in the derived sense. Therefore the exchange transformation of $\mathbf{H}_{A,\varSigma}$ is the following chain of canonical isomorphisms:
	\begin{align*}
		\pi^{\ast}\mathsf{R}\varphi_{\ast} & = \mathsf{R}\pi^{\ast}\,\mathsf{R}\varphi_{\ast} && \text{($\pi^{\ast}$ is a right Quillen functor preserving all weak equivalences)} \\
		& \cong \mathsf{R}(\pi^{\ast}\varphi_{\ast}) && \text{(composition of right derived functors)} \\
		& \cong \mathsf{R}(\varphi'_{\ast}(\pi')^{\ast}) && \text{(exchange isomorphism of $\mathbf{S}_{A}$)} \\
		& \cong \mathsf{R}\varphi'_{\ast}\,\mathsf{R}(\pi')^{\ast} && \text{(composition of right derived functors)} \\
		& = \varphi'_{\ast}(\pi')^{\ast} && \text{($(\pi')^{\ast}$ is a right Quillen functor)},
	\end{align*}
	and one checks that this composite is the exchange transformation. So $\mathbf{H}_{A,\varSigma}$ satisfies (Dertop 4).

	(3) \emph{(Dertop 2), immersions.} Let $\varphi: X \rightarrow Y$ be a geometric immersion. For every fibrant object $G$ of $\mathbf{S}_{A}(X)$, $\varphi_{\ast}G$ is fibrant ($\varphi_{\ast}$ is a right Quillen functor), so $\mathsf{R}\varphi_{\ast}G = \varphi_{\ast}G$, and the co-unit of the derived adjunction $\varphi^{\ast} \dashv \mathsf{R}\varphi_{\ast}$ at $G$ is the co-unit $\varphi^{\ast}\varphi_{\ast}G \rightarrow G$ of $\mathbf{S}_{A}$, which is an isomorphism by (\ref{S_A}) (2). Since every object of $\mathbf{H}_{A,\varSigma}(X)$ is isomorphic to a fibrant one, the co-unit of $\varphi^{\ast} \dashv \mathsf{R}\varphi_{\ast}$ is an isomorphism, i.e., $\mathsf{R}\varphi_{\ast}$ is fully faithful. Since $\mathsf{R}\varphi_{\ast}$ is the right adjoint of $\varphi^{\ast}$, the functor $\varphi^{\ast}$ is a localization (\ref{Localization functors}).

	\emph{(Dertop 1).} Let $(X_{i})_{i}$ be a small family of pointful topoi, $X = \bigoplus_{i}X_{i}$, and $M_{i}$, $M$ the model categories of (\ref{Model structures W X Sigma}) for $X_{i}$, $X$. By (\ref{Pointful points of sums}), the weak equivalences and the cofibrations of $M$ are those of the product category $\prod_{i}M_{i} = \mathbf{S}_{A}(X)$, so that $M$ is the \emph{product model category} $\prod_{i}M_{i}$ (fibrations are determined by the lifting property, and are then the families of fibrations). Weak equivalences, cofibrations, fibrations, cylinders and homotopies in a product of model categories are computed componentwise, and, by the explicit description of the homotopy category of a model category \cite{Hovey} (1.2), the functor $\mathrm{Ho}(\prod_{i}M_{i}) \rightarrow \prod_{i}\mathrm{Ho}(M_{i})$ induced by the projections is an equivalence of categories. But this functor is the functor $\mathbf{H}_{A,\varSigma}(\bigoplus_{i}X_{i}) \rightarrow \prod_{i}\mathbf{H}_{A,\varSigma}(X_{i})$ induced by the inverse images of the $\sigma_{j}$.

	(4) \emph{(Pointwise conservativity).} Let $X$ be a pointful topos and $f$ an arrow of $\mathbf{H}_{A,\varSigma}(X)$ such that $f_{\xi}$ is an isomorphism for every point $\xi$ of $X$. Since every object of $\mathbf{S}_{A}(X)$ is cofibrant, we may represent $f$, up to isomorphism, as $\ell_{X}(g)$ with $g: F \rightarrow G$ an arrow of $\mathbf{S}_{A}(X)$ (\cite{Hovey}, 1.2: every arrow of $\mathrm{Ho}(M)$ between a cofibrant and a fibrant object is represented by an arrow of $M$; replace $G$ by a fibrant replacement). The square
	\[
	\xymatrix@C+2pc{
		\mathbf{S}_{A}(X) \ar[r]^-{\xi^{\ast}} \ar[d]_{\ell_{X}} & \mathbf{S}(\widehat{A}) \ar[d]^{\ell_{P}} \\
		\mathbf{H}_{A,\varSigma}(X) \ar[r]_-{\xi^{\ast}} & \mathbf{H}_{A,\varSigma}(P)
	}
	\]
	commutes, so $\ell_{P}(\xi^{\ast}(g)) \cong f_{\xi}$ is an isomorphism for every $\xi$. Since $\mathrm{W}_{\varSigma}$ is strongly saturated, $\xi^{\ast}(g) \in \mathrm{W}_{\varSigma}$ for every $\xi$, i.e., $g \in \mathrm{W}_{X,\varSigma}$, and $f = \ell_{X}(g)$ is an isomorphism.

	Finally, $\mathbf{H}_{A,\varSigma}$ is pointwise-local by (3) and (4), and the last assertion results from (\ref{Uniqueness of top der ext}).

	(5) \emph{(Focal surjections).} By (\ref{Focal morphisms are tight}), $\varphi^{\ast}$ is a tight Quillen functor for every focal geometric morphism $\varphi$, and (\ref{Tight surjections are conservative}) applies.
\end{proof}

\begin{corollary}\label{Existence theorem}
	Every locally presentable derivator $\mathbb{D}$ admits a pointwise-local topological extension of domain $\mathscr{S}$, which is unique up to equivalence: for any local presentation $(A,\varSigma)$ of $\mathbb{D}$, it is $\mathbf{H}_{A,\varSigma}$. It is a topological derivator (\ref{H A Sigma satisfies the axioms}); it is geometric-local if, and only if, the $\varSigma$-local equivalences are reflected by geometric coverings (\ref{Surjection part and geometric Sigma}), and then it is the essentially unique geometric-local extension (\ref{Characterization theorem}).
\end{corollary}

\begin{proof}
	Existence and uniqueness are (\ref{H A Sigma satisfies the axioms}) and (\ref{Uniqueness of top der ext}). The second assertion is the content of (\ref{H A Sigma satisfies the axioms}): all the other axioms hold.
\end{proof}

\section{Geometric conservativity of the extension}\label{Geometric section}

By (\ref{H A Sigma satisfies the axioms}), $\mathbf{H}_{A,\varSigma}$ is a topological derivator and is pointwise-local. In this last section, $\mathscr{S}$ is a domain contained in $\mathrm{Top}_{\mathrm{p}}$, and I characterize when $\mathbf{H}_{A,\varSigma}$ is \emph{geometric-local}, i.e., when the inverse image along every geometric surjection is conservative. Without this condition, only the focal conservativity is available (\ref{Tight surjections are conservative}): a geometric surjection need not have a tight inverse image.

\begin{proposition}\label{Surjection part and geometric Sigma}
	The following conditions are equivalent:
	\begin{enumerate}
		\item $\mathbf{H}_{A,\varSigma}$ is geometric-local;
		\item the $\varSigma$-local equivalences are reflected by the inverse images of geometric coverings: if $(\rho_{i}: E_{i} \rightarrow X)_{i \in I}$ is a geometric covering of $\mathscr{S}$ and $g$ is an arrow of $\mathbf{S}_{A}(X)$ such that $\rho_{i}^{\ast}g \in \mathrm{W}_{E_{i},\varSigma}$ for every $i$, then $g \in \mathrm{W}_{X,\varSigma}$.
	\end{enumerate}
\end{proposition}

\begin{proof}
	(1) $\Rightarrow$ (2). By (\ref{H A Sigma satisfies the axioms}), $\mathbf{H}_{A,\varSigma}$ satisfies (Dertop 1) and, by (1), the geometric conservativity, so it reflects the isomorphisms along every geometric covering (\ref{Geometric conservativity}). Let $(\rho_{i})_{i}$ and $g$ be as in (2). Then $\rho_{i}^{\ast}\ell_{X}(g) = \ell_{E_{i}}(\rho_{i}^{\ast}g)$ is invertible for all $i$, so $\ell_{X}(g)$ is invertible, i.e., $g \in \mathrm{W}_{X,\varSigma}$, since $\mathrm{W}_{X,\varSigma}$ is the class of weak equivalences of a model structure, hence saturated.

	(2) $\Rightarrow$ (1). Let $\rho: X \rightarrow Y$ be a geometric surjection of $\mathscr{S}$ and $f$ an arrow of $\mathbf{H}_{A,\varSigma}(Y)$ with $\rho^{\ast}f$ invertible. As in (4) of (\ref{H A Sigma satisfies the axioms}), $f \cong \ell_{Y}(g)$; then $\ell_{X}(\rho^{\ast}g) \cong \rho^{\ast}f$ is invertible, so $\rho^{\ast}g \in \mathrm{W}_{X,\varSigma}$ by saturation, and, $\rho$ being a covering, $g \in \mathrm{W}_{Y,\varSigma}$ by (2). Thus $f$ is invertible.
\end{proof}

\begin{corollary}\label{Characterization theorem}
	Let $\mathbb{D}$ be a locally presentable derivator and $(A,\varSigma)$ a local presentation of $\mathbb{D}$. The following conditions are equivalent:
	\begin{enumerate}
		\item $\mathbb{D}$ admits a geometric-local topological extension of domain $\mathscr{S}$;
		\item $\mathbf{H}_{A,\varSigma}$ satisfies the condition (2) of (\ref{Surjection part and geometric Sigma});
		\item the same holds for every local presentation of $\mathbb{D}$.
	\end{enumerate}
	In this case, $\mathbf{H}_{A,\varSigma}$ is the essentially unique geometric-local (and the essentially unique pointwise-local) topological extension of $\mathbb{D}$ of domain $\mathscr{S}$.
\end{corollary}

\begin{proof}
	(2) $\Rightarrow$ (1): by (\ref{Surjection part and geometric Sigma}), $\mathbf{H}_{A,\varSigma}$ is a geometric-local topological extension of $\mathbb{D}$. (1) $\Rightarrow$ (3): let $\mathbf{D}'$ be a geometric-local topological extension and $(A',\varSigma')$ a local presentation. By (\ref{Semi-derivators are pointwise-local}), $\mathbf{D}'$ is pointwise-local; so is $\mathbf{H}_{A',\varSigma'}$ (\ref{H A Sigma satisfies the axioms}). By (\ref{Uniqueness of top der ext}), $\mathbf{H}_{A',\varSigma'} \simeq \mathbf{D}'$, which is geometric-local; hence (\ref{Surjection part and geometric Sigma}) applies to $(A',\varSigma')$. (3) $\Rightarrow$ (2) is trivial, and the last assertion is (\ref{Uniqueness of top der ext}).
\end{proof}

\begin{remark}
	The condition (2) of (\ref{Surjection part and geometric Sigma}) is a ``geometricity'' condition on the weak equivalences of $\mathbb{D}$: it says that the class of $\varSigma$-local equivalences is stable under the inverse images of geometric morphisms and local for geometric coverings. It is the kind of condition that appears in the theory of sheafifiable homotopy model theories of Beke \cite{Beke}. I do not pursue this connection here.
\end{remark}

\subsection*{The topological $\mathrm{Hot}$}

The geometricity condition of (\ref{Surjection part and geometric Sigma}) is satisfied in the most important example, $\varSigma=\varnothing$. Let me recall what the local $\infty$-equivalences are. For a topos $X$, a morphism $g: F\rightarrow G$ of $\mathbf{S}_{A}(X)$ is a \emph{local $\infty$-equivalence} (equivalence of Illusie and Joyal, see \cite{Illusie}, \cite{Jardine}) when it induces an isomorphism of the sheaves $\pi_{0}$ and of the homotopy sheaves $\pi_{n}$, over all the objects; unwinding the definition, this is the condition that finitely many arrows $\Phi(g)$ of $X$ and of its slices $X_{/U}$ be invertible, where $\Phi(g)$ is built from $g$ by \emph{finite limits and arbitrary colimits} (the $\mathrm{Ex}^{\infty}$-construction is a sequential colimit of finite limits). This is a \emph{geometric} condition, in the sense that it is expressed by the invertibility of an arrow which is defined by a construction commuting with the inverse images of geometric morphisms. Two consequences: (a) the inverse images of geometric morphisms preserve the local $\infty$-equivalences, and (b) \emph{the local $\infty$-equivalences are reflected by geometric coverings}: if $(\rho_{i}: E_{i}\rightarrow X)_{i}$ is a geometric covering and $\rho_{i}^{\ast}g$ is a local $\infty$-equivalence for all $i$, then $\rho_{i}^{\ast}\Phi(g)\cong\Phi(\rho_{i}^{\ast}g)$ is invertible for all $i$ (the slices $(E_{i})_{/\rho_{i}^{\ast}U}\rightarrow X_{/U}$ still form a geometric covering), so $\Phi(g)$ is invertible, since the $\rho_{i}^{\ast}$ are jointly conservative.

\begin{proposition}\label{Hot}
	Let $\mathscr{S}$ be a domain contained in $\mathrm{Top}_{\mathrm{p}}$. For every small category $A$, the topological derivator $\mathbf{H}_{A,\varnothing}$, which extends the derivator of simplicial presheaves on $A$, is geometric-local; $\mathrm{W}_{X,\varnothing}$ is the class of local $\infty$-equivalences of $\mathbf{S}_{A}(X)$, and $\mathbf{H}_{A,\varnothing}(X)$ is the homotopy category of simplicial objects of the topos $X^{A^{o}}$ in the sense of Illusie--Joyal. In particular, for $A=e$, the derivator $\mathrm{Hot}$ of simplicial sets has a geometric-local topological extension
	$$ X\longmapsto \mathrm{Ho}\big(\mathbf{S}(X),\text{local }\infty\text{-equivalences}\big), $$
	which is the essentially unique pointwise-local, and the essentially unique geometric-local, extension of $\mathrm{Hot}$ to $\mathscr{S}$.
\end{proposition}

\begin{proof}
	Let $g$ be a morphism of $\mathbf{S}_{A}(X)$. If $g$ is a local $\infty$-equivalence, then, by (a), $g_{\xi}$ is a local $\infty$-equivalence of $\mathbf{S}(\widehat{A})$, i.e., a levelwise weak equivalence, for every point $\xi$; thus $g\in\mathrm{W}_{X,\varnothing}$. Conversely, if $g_{\xi}\in\mathrm{W}_{\widehat{A}}$ for every point $\xi$ of $X$, then $\xi^{\ast}\Phi(g)\cong\Phi(g_{\xi})$ is invertible for every $\xi$, hence $\Phi(g)$ is invertible because the topos $X^{A^{o}}$ is pointful (the points $\xi a^{\ast}$, $\xi$ a point of $X$ and $a\in\mathrm{Ob}(A)$, form a conservative family), and $g$ is a local $\infty$-equivalence. So $\mathrm{W}_{X,\varnothing}$ is the class of local $\infty$-equivalences, and condition (2) of (\ref{Surjection part and geometric Sigma}) is exactly (b). The last assertion is (\ref{Characterization theorem}).
\end{proof}

\begin{remark}
	For a general $\varSigma$ the class $\mathrm{W}_{X,\varSigma}$ is defined by the same geometric condition plus the condition that the stalks be $\varSigma$-local, and the question is whether the latter is also reflected by geometric coverings. I do not know a $\varSigma$ for which it fails, but I do not know a general argument either; see the remark on sheafifiable homotopy theories above.
\end{remark}

\end{document}